\documentclass[11pt,letterpaper]{article}
\usepackage[T1]{fontenc}
\usepackage{lmodern}
\usepackage[letterpaper,textwidth=6.23in,textheight=9.05in,headheight=14pt,headsep=17pt]{geometry}
\usepackage{amsmath,amssymb,amsthm,mathtools}
\usepackage{array,longtable,booktabs,enumitem,microtype,xcolor,tikz,fancyhdr}
\usetikzlibrary{arrows.meta,calc,positioning}
\definecolor{ink}{HTML}{143C56}
\definecolor{blue}{HTML}{005B82}
\definecolor{rust}{HTML}{A53E1B}
\usepackage[unicode,colorlinks=true,linkcolor=ink,citecolor=blue,urlcolor=blue,
            pdfauthor={Bowen Liu},pdftitle={A linear threshold for graceful leaf extensions of trees}]{hyperref}
\setlist[enumerate]{leftmargin=*,itemsep=3pt,topsep=5pt}
\setlist[itemize]{leftmargin=*,itemsep=2pt,topsep=4pt}
\newtheorem{theorem}{Theorem}[section]
\numberwithin{equation}{section}

\newtheorem{lemma}[theorem]{Lemma}
\newtheorem{proposition}[theorem]{Proposition}
\newtheorem{corollary}[theorem]{Corollary}
\theoremstyle{definition}
\newtheorem{definition}[theorem]{Definition}
\newtheorem{example}[theorem]{Example}
\theoremstyle{remark}

\newcommand{\Z}{\mathbb Z}
\newcommand{\N}{\mathbb N}
\newcommand{\HH}{\mathcal H}

\newcommand{\abs}[1]{\lvert#1\rvert}
\newcommand{\lab}{\mathsf X}
\newcommand{\dif}{\mathsf D}
\newcommand{\req}{\mathsf R}
\newcommand{\supp}{\operatorname{supp}}
\newcommand{\code}[1]{\textnormal{\texttt{#1}}}
\newcommand{\leanmodule}[1]{module \texttt{#1}}
\newcommand{\two}{\mathcal T}
\newcommand{\spanb}{\mathcal P}
\newcommand{\sweight}{\mathcal S}
\newcommand{\Rsv}{\mathcal R}
\newcommand{\Bgt}{\mathcal B}
\newcommand{\cost}{\mathcal C}

\newcommand{\floor}[1]{\lfloor #1\rfloor}

\newcommand{\ceil}[1]{\lceil #1\rceil}

\newcommand{\Pay}{\mathsf{Pay}}

\newcommand{\pfref}[1]{\par\smallskip{\footnotesize\color{ink}\raggedright\noindent\textsf{Lean.}\enspace #1\par}\smallskip}
\newcommand{\lead}[1]{\par\medskip\noindent\textbf{#1}\enspace}
\newcommand{\blockpart}[2]{\clearpage\part{#1}\label{#2}}
\hypersetup{pdfsubject={Combinatorics, graph labeling and hypergraph matching},
            pdfkeywords={graceful tree conjecture, pendant vertices, Lean, hypergraphs},
            bookmarksnumbered=true,bookmarksdepth=2}
\title{\vspace{-2em}\bfseries\LARGE A linear threshold for graceful\\[4pt] leaf extensions of trees}
\author{Bowen Liu\\[3pt]\normalsize Hunan University\\[2pt]
  \small\href{mailto:mofusigil@hnu.edu.cn}{\texttt{mofusigil@hnu.edu.cn}}}
\date{\normalsize December 2026}
\begin{document}
\maketitle
\begin{abstract}
Let $H$ be any tree on $n\ge1$ vertices. At each vertex $v$ attach
exactly $a_v$ new leaves, where the nonnegative integers $a_v$ are
prescribed in advance. We prove that the resulting tree is graceful
whenever its number of edges $N=n-1+\sum_v a_v$ satisfies
$N\ge10^{1500}n$. The same explicit constant works for every order
and every distribution, including those with zero entries.
Equivalently, every tree with $N$ edges and at most $10^{-1500}N$
vertices of degree at least two is graceful.

We match each leaf to an unused label and the difference it makes
at its prescribed parent. The main difficulty arises when the leaves
are spread over many multiplicity scales. We compress the tree
joining selected parents and restore the omitted vertices by signed
path substitutions. Sharing the cost of restoration across scales
avoids a logarithmic loss. A permutation network matches the boundary
slots, and cyclic permutations with prescribed displacements use
the exact remaining multiplicity at every parent. The proof is
self-contained and formalized in Lean~4.
\end{abstract}
\noindent{\small\textit{2020 Mathematics Subject Classification.}
05C78, 05C05, 05C65.\par
}\par
\vspace{23pt}
\noindent\textbf{\color{ink}Reading the proof}\par\smallskip
\noindent The reduction on pages~\pageref{th:linear}--\pageref{th:dispersed}
starts at a vertex with the largest number of new leaves.
Section~\ref{sec:match} explains the common matching problem.
The three cases then have different sources of flexibility.
\begin{center}
\small
\renewcommand{\arraystretch}{1.15}
\begin{tabular}{@{}p{.26\linewidth}>{\raggedright\arraybackslash}p{.575\linewidth}r@{}}
\toprule
Location of the leaves & Key step & Start\\
\midrule
Two large sites & Order the remaining pairs by displacement. &
 p.~\pageref{sec:two}\\[4pt]
One dominant site & Make the unused labels and differences coincide. & p.~\pageref{sec:schedule}\\[4pt]
Dispersed supply & Share the cost of restoring paths across scales. & p.~\pageref{sec:selection}\\
\bottomrule
\end{tabular}
\end{center}
\noindent{\small For the role of the hypergraph, follow the two
cycles on page~\pageref{fig:columns}. For the longest case,
Section~\ref{sec:map} gives the four lemmas and composes them before
their proofs. Section~\ref{sec:lean} lists the formal statements.}
\clearpage
\tableofcontents
\par\bigskip
\noindent{\large\bfseries\color{ink}How the dispersed proof fits together}\par
\smallskip
\noindent{\small The boxes are in the order in which the constructions are
used. An arrow indicates data needed at the next step. The four
statements are on page~\pageref{lem:boundary}.}
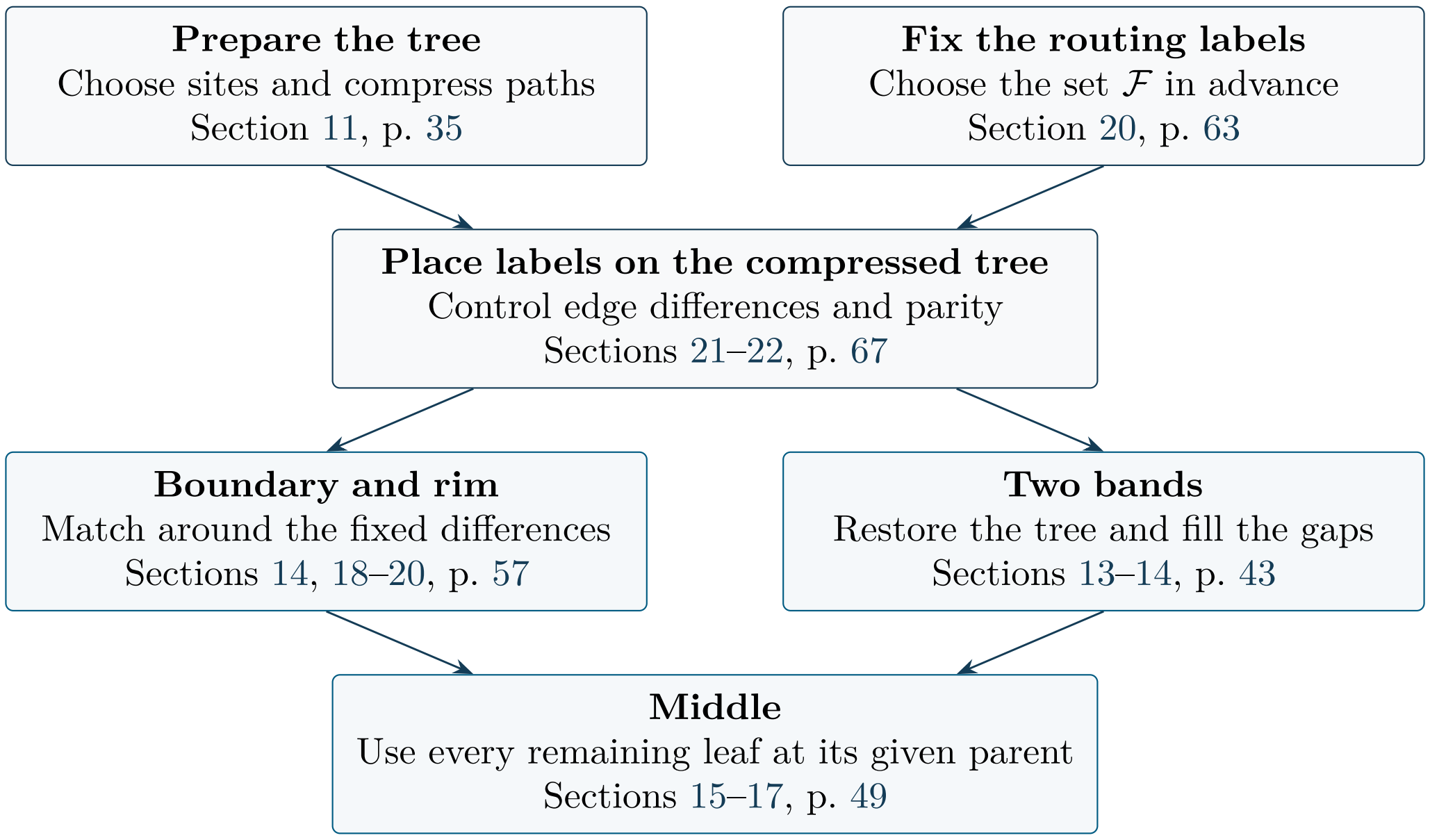
\par
\begin{center}
\begin{tikzpicture}[>=Stealth, every node/.style={font=\small,align=center},
 box/.style={draw=ink,rounded corners=2pt,text width=5.82cm,
   inner xsep=4pt,inner ysep=5pt,minimum height=1.35cm,fill=ink!3},
 pay/.style={box,draw=blue,fill=blue!4},
 arr/.style={draw=ink,->,line width=.55pt}]
\node[box] (a) at (0,0) {\textbf{Prepare the tree}\\Choose sites and compress paths\\Section~\ref{sec:selection}, p.~\pageref{sec:selection}};
\node[box] (b) at (7.4,0) {\textbf{Fix the routing labels}\\Choose the set $\mathcal F$ in advance\\Section~\ref{sec:router}, p.~\pageref{sec:router}};
\node[box,text width=7cm] (c) at (3.7,-2.12)
 {\textbf{Place labels on the compressed tree}\\Control edge differences and parity\\Sections~\ref{sec:place}--\ref{sec:label}, p.~\pageref{sec:place}};
\node[pay] (d) at (0,-4.24) {\textbf{Boundary and rim}\\Match around the fixed differences\\Sections~\ref{sec:share}, \ref{sec:bound}--\ref{sec:router}, p.~\pageref{sec:bound}};
\node[pay] (e) at (7.4,-4.24) {\textbf{Two bands}\\Restore the tree and fill the gaps\\Sections~\ref{sec:restoring}--\ref{sec:share}, p.~\pageref{sec:restoring}};
\node[pay,text width=7cm] (f) at (3.7,-6.36) {\textbf{Middle}\\Use every remaining leaf at its given parent\\Sections~\ref{sec:cyclic}--\ref{sec:slide}, p.~\pageref{sec:cyclic}};
\draw[arr] (a.south) -- ([xshift=-2.3cm]c.north);
\draw[arr] (b.south) -- ([xshift=2.3cm]c.north);
\draw[arr] ([xshift=-2.3cm]c.south) -- (d.north);
\draw[arr] ([xshift=2.3cm]c.south) -- (e.north);
\draw[arr] (d.south) -- ([xshift=-2.3cm]f.north);
\draw[arr] (e.south) -- ([xshift=2.3cm]f.north);
\end{tikzpicture}
\end{center}
\noindent{\small The middle is the only region where we must know the
exact multiplicity left at every site. For the other regions it
suffices to bound the number of requests used at each site. The
inequality after Lemma~\ref{lem:middle} is what allows these two
kinds of matching to be combined.}

\clearpage
\section{The threshold and its three cases}\label{sec:intro}

A graceful labeling of a tree with $N$ edges is a bijection from its
vertices onto $\{0,\ldots,N\}$ in which the absolute differences at the
edges are $1,\ldots,N$, each once. The graceful tree conjecture asks
whether every finite tree admits such a labeling \cite{Gallian,Rosa}.
We ask how many leaves suffice when their parents have already been
specified. In this problem a bound on the total must work both when
all leaves have the same parent and when they are spread unevenly over
the tree.

Let $H$ be an arbitrary tree on $n\ge1$ vertices. Choose a vector
$\mathbf a=(a_v:v\in V(H))$ of nonnegative integers.
The tree $H(\mathbf a)$ has all the old vertices and edges of $H$
and exactly $a_v$ new pendant neighbors at each $v$. Put
\[
 N=n-1+\sum_v a_v,\qquad
 L_u=\sum_{v\ne u}a_v .
\]
The vector $\mathbf a$ is part of the input. We may choose the labels
of $H$, but must realize every entry of $\mathbf a$ exactly. Zero
entries are allowed. We assume no initial labeling of $H$.

\begin{theorem}[Linear threshold]\label{th:linear}
For every $n\ge1$, every tree $H$ of order $n$ and every
$\mathbf a\in\Z_{\ge0}^{V(H)}$, if $N\ge10^{1500}n$, then
$H(\mathbf a)$ is graceful.
\end{theorem}
\begin{corollary}\label{cor:h}
Every nongraceful tree with $N$ edges would have more than
$10^{-1500}N$ vertices of degree at least two.
\end{corollary}
\begin{proof}
The one- and two-vertex trees have the evident labelings. In any
larger tree the internal vertices form a nonempty induced tree.
Indeed, all intermediate vertices on a path between two of them
have degree at least two. Each remaining vertex is a leaf with
an internal neighbor, since two adjacent leaves would form a
whole component. Take this induced tree as $H$.
Conversely, every nonleaf of $H(\mathbf a)$ belongs to $H$.
Thus the two formulations give the same guarantee.
\end{proof}

The point of Theorem~\ref{th:linear} is a single explicit constant
valid at every order. It is very large. For comparison, the
positive leaf density assertion in~\cite[Theorem~16]{Large}
would already imply the existence of some such constant
(Section~\ref{sec:related}). Our proof gives the numerical bound
directly. Its main step is to handle dispersed demands without
losing a factor for the number of different scales on which they occur.

\subsection{Reduction to three distributions}

\begin{theorem}[Two sites]\label{th:two}
If two distinct vertices $u,v$ satisfy
$\min(a_u,a_v)\ge\two(n)=1680n+2549$, then $H(\mathbf a)$ is
graceful. Their distance and all other counts are unrestricted.
\end{theorem}

Wu's Proposition~3.2 gives a smaller sufficient bound for this case
\cite{Wu}. We include the proof of Theorem~\ref{th:two} to keep the
reduction self-contained, including its Lean formalization.

A \emph{positive consistent labeling}, also called a positive seed
below, assigns zero to the root of a rooted tree and distinct
positive integers to all other vertices. The multiset of the
positive labels must equal the multiset of the edge differences.
One can leave gaps in the label interval. The largest label
is called the span.

\begin{theorem}[Linear positive span]\label{th:positive}
Every rooted tree with $m$ edges has a positive consistent labeling
of span at most $10^{106}m$.
\end{theorem}
\begin{corollary}[Prescribing zero]\label{cor:dominant}
If $N\ge10^{106}(n-1+L_u)$, one can put zero at $u$ in a graceful
labeling of $H(\mathbf a)$. Every vertex except possibly the new
leaves at $u$ has label at most $10^{106}(n-1+L_u)$.
\end{corollary}
\begin{proof}
Attach all leaves off $u$ first and apply Theorem~\ref{th:positive}
to this tree, rooted at $u$, with $m=n-1+L_u$.
Its positive labels form a subset of $[1,N]$ of size $m$ and
already give all differences in that subset. Each of the
$N-m=a_u$ remaining labels, when given to a leaf at $u$, produces
itself as a difference. This includes $m=0$ with the empty set
of positive labels.
\end{proof}

\begin{theorem}[Dispersed supply]\label{th:dispersed}
Choose a vertex $o$ with $a_v\le5000n$ for every $v\ne o$.
If $L_o\ge10^{1380}n$, then $H(\mathbf a)$ is graceful.
\end{theorem}

\begin{proof}[Proof of Theorem~\ref{th:linear} from the three results]
Choose $o$ maximizing $a_o$. If some $v\ne o$ has $a_v\ge5000n$,
then both counts reach $\two(n)$, since
$5000n-(1680n+2549)=3320n-2549>0$. Apply Theorem~\ref{th:two}.
Otherwise the individual bounds of Theorem~\ref{th:dispersed} hold.
Apply it if its total bound also holds. In the remaining case
\[
  10^{106}(n-1+L_o)
  < 10^{106}(1+10^{1380})n
  \le 2\cdot10^{1486}n <10^{1500}n\le N .
\]
Corollary~\ref{cor:dominant} finishes the proof.
\end{proof}
\pfref{\code{Core.linear\_total}, \code{linear\_extension},
\code{exact\_linear\_extension}, \code{exact\_linear\_internal}.}

\subsection{Matching the prescribed multiplicities}

Once the old labels are fixed, a leaf requested at a parent labeled
$p$ can use a vacant label $x$ only together with the difference
$|x-p|$. The requests, unused labels and missing differences form
the three parts of a hypergraph (Section~\ref{sec:match}). The task
is to choose the old labels so that this hypergraph admits a perfect
matching. We keep track of how often each parent label occurs.

\lead{Two large sites.}
The labels $0$ and $P$ can supply the identity and the reflection
$x\mapsto P-x$ on the same interval. A signed consistent labeling
of a contracted tree controls the cost of the two ends of the
interval. Between the ends we place all pairs requested at other
vertices in order of their displacements. The unfilled margin
is independent of the number of sites.

\lead{One dominant site.}
The consistent-labeling problem is more restrictive than finding
distinct differences. For example, even a path can force a
logarithmic loss if all positive labels are kept above a linear
lower bound. We first give a construction with that bound and
prove the obstruction. To obtain linear span we schedule the free
choices on different scales. Small labels may have many children.
We match these children in groups, using one large complementary
pair for an entire column of smaller requests.

\lead{Dispersed demands.}
To see why a single cutoff can be wasteful, take $2^j$ sites of
demand $2^{k-j}$ for each $1\le j\le k$ away from $o$. Then
\[
 L_o=k2^k,\qquad
 \max_{t\ge1} t\,|\{v\ne o:a_v\ge t\}|<2^{k+1}.
\]
Indeed, if the last group reaching $t$ has index $j$, the count
is $2^{j+1}-2$ and $t\le2^{k-j}$. Even the best common lower
bound can therefore lose a factor of order $\log n$ when these
are all the vertices except $o$.

We select parents by both their number and their total demand.
For a set $S$ of retained sites, the subtree joining them is
compressed to at most $360|S|$ vertices. Signed path substitutions
and a labeling of the omitted branches restore the tree in two
bands of labels while preserving the differences already realized.
The resulting vacancies in these bands can be very irregular.

\newpage
\lead{Sharing the cost of restoration.}
Suppose a set of vacant labels would produce precisely the required
differences if they could all be used at a single parent labeled $z$.
We may have very few requests there. Let $x<y$ be the two extreme
vacancies and put $\Delta=y-x$. Using $x$ at $z-\Delta$ and $y$
at $z+\Delta$ exchanges the two differences, since
\[
       |x-(z-\Delta)|=|y-z|,\qquad |y-(z+\Delta)|=|x-z|.
\]
Successive pairs have strictly decreasing diameters. Thus for
vacancies in an interval of width $r$, we use at most one request
per parent label in $[z-r,z+r]$, with $z$ used only for a possible
singleton. The issue is to exploit many such intervals of different
widths and capacities without exhausting their common center.

We reserve parent labels in separated rings of increasing radii $r_i$
and decreasing capacities $d_i$. The relevant width is
$H_*=\sum_i r_i d_i$. Lemma~\ref{lem:collect} makes this sum large
enough for restoration. Lemma~\ref{lem:share} shows that when the
extreme pairs on one ring run out, the smaller rings can handle
the residue. The cost at each parent is bounded by a constant
times its own capacity, independently of the number of scales.

\lead{Completing the matching.}
Near the ends of the label interval we reserve parent labels for a
permutation network before we know which slots the tree will occupy.
Here and in the two bands it suffices to bound the demand used at
each parent. The middle must use \emph{exactly} what remains.
We arrange the required parity of the sum of the remaining parent labels,
then use cyclic permutations with prescribed displacements and
move the reference points as the interval shrinks. This keeps
the cost at a given parent bounded through successive reductions.
Section~\ref{sec:map} assembles the four lemmas that implement
this construction.

\subsection{A quadratic bound and the cost of a prescribed gap}

The next estimate gives a smaller threshold when $37\,000\,000n<10^{1500}$.
\begin{theorem}[Quadratic bound]\label{th:quadratic}
If $N\ge37\,000\,000n^2$, then $H(\mathbf a)$ is graceful.
\end{theorem}

For a different refinement, require the old labels other than zero
to stay above a given lower bound. Write
$\ell(t)=\floor{\log_2 t}$ for $t>0$, set $\ell(0)=0$, and put
\[
       \spanb(m,d)=4097d\bigl(64\ell(m)+83\bigr).
\]
\begin{theorem}[Prescribed gap]\label{th:near}
Fix $u\in V(H)$ and abbreviate $L=L_u$. Suppose integers $m,d$ satisfy
\begin{equation}\label{eq:near}
 m\ge n-1+\min(n-1,L),\qquad
 d\ge\max\{400(m+4),\,2(n-1+L)+1\}.
\end{equation}
If $N\ge\spanb(m,d)$, there is a graceful labeling $f$ with
$f(u)=0$ and $d\le f(v)\le\spanb(m,d)$ at every other old vertex.
\end{theorem}
\begin{corollary}\label{cor:one}
If $L_u=0$, then $N\ge\spanb(n-1,400(n+3))$ suffices with zero at $u$.
\end{corollary}
\begin{proof}Substitute $m=n-1$ and $d=400(n+3)$ in \eqref{eq:near}.\end{proof}

If $H$ is a path of order $n\ge2$ rooted at an endpoint $u$ and
$L_u=0$, any labeling as in Theorem~\ref{th:near} must use an old
label at least $d(1+\ceil{\log_2(n-1)})$.
Section~\ref{sec:growth} proves this by counting the old vertices
in successive layers. This explains why Theorem~\ref{th:positive}
allows small positive labels.

\clearpage
\subsection{Related work}\label{sec:related}

\lead{Uniformity and explicitness.}
Younso~\cite[Appendix~P, Theorem~16]{Large} states that for every
fixed $\eta>0$ every $N$-edge tree with at least $\eta N$ leaves
is graceful for $N\ge N_0(\eta)$.
The main theorem of that preprint makes the stronger assertion for
all sufficiently large trees. Already the leaf density statement
would imply a linear bound here. Set
$C=\max\{2,N_0(1/2)\}$. If $N\ge Cn$, then $N\ge N_0(1/2)$ and
the new leaves alone number $N-n+1>N/2$. Neither statement
specifies a numerical cutoff. Theorem~\ref{th:linear} gives
$C=10^{1500}$ with no further size assumption. We make no claim
of priority for the existence of a linear bound.

Compression of long chains and the distribution of corrections
among several parents also occur in~\cite[Appendices L and P]{Large}.
Our main technical contribution is the combination of a finite
estimate for the sum of the capacities in~\eqref{eq:charge} with
a matching construction that respects the individual multiplicities.
The bound at each parent survives both the restoration of the tree
and the routing of the boundary, leaving enough requests for the
exact matching in Lemma~\ref{lem:middle}.

\lead{Prescribed vectors.}
The following comparison uses the original order $n\ge2$ throughout.
It suffices to meet either threshold in a row. In the last column
the sites are arbitrary and distinct, with all other entries unrestricted.
\begin{center}
\small\renewcommand{\arraystretch}{1.24}
\begin{tabular*}{.94\linewidth}{@{\extracolsep{\fill}}lcc@{}}
\toprule
Source & Sufficient $N$ & Sufficient $\min(a_u,a_v)$\\
\midrule
Younso~\cite{Quadratic} &
$n^2\min\{2^{35},2^{25}\floor{\log_2(2n)}\}$ & $16\,000n$\\
Wu~\cite{Wu} & $2^{44}n^2$ & $1568n+2$\\
This paper & $\min\{10^{1500}n,37\,000\,000n^2\}$ & $1680n+2549$\\
\bottomrule
\end{tabular*}
\end{center}

\lead{Two large demands.}
Wu~\cite[Proposition~3.2, pp.~6--7]{Wu} gives a stronger test.
Let $h$ be the number of internal vertices of the \emph{final} tree,
and let $r(x)$ count all leaf neighbors of an internal vertex $x$.
For $h\ge2$, write $r_{(2)}$ for the second largest such count,
including ties. Wu's condition is $r_{(2)}\ge1568h+2$.
There is no restriction on the distance between the sites and
no quadratic hypothesis on $N$. If the final tree has no vertex
of degree two, Wu also allows zero at a chosen maximizer of $r$.

In our notation, if $a_u,a_v\ge1568n+2$ at distinct vertices,
both are internal and each new leaf is a leaf neighbor. Thus
\[
 r_{(2)}\ge\min\{r(u),r(v)\}\ge\min\{a_u,a_v\}
             \ge1568n+2\ge1568h+2 .
\]
Here $h\le n$, and $r(x)$ can include old neighbors that remain
leaves. In particular the sufficient bounds per site satisfy
\[
            1568n+2 < 1680n+2549 < 16\,000n \qquad(n\ge2).
\]
Thus Wu improves on the per-site bound of Theorem~\ref{th:two}.
Our reduction uses only the case of two demands at least $5000n$.
The distinction between a large second demand and a single dominant
one also occurs in Younso~\cite[Lemma~2]{Younso}. When exactly
two entries are positive, that lemma gives $1236n-1364$ at each.
The $16\,000n$ bound in~\cite[Theorem~2]{Quadratic} holds with
arbitrary counts elsewhere.

\newpage
\lead{Bounds on the total.}
Younso's earlier bound was $3\,955\,201n^7$ final edges
\cite[Theorem~1]{Younso}. Wu~\cite[Theorem~1.1]{Wu} gives
$2^{44}h^2$, or $2^{30}h^2$ with the above choice of zero if
there are no degree-two vertices. Taking the internal tree as
the core in Theorem~\ref{th:quadratic} gives $37\,000\,000h^2$
for gracefulness alone. For $n\ge2$ the quadratic coefficient
in~\cite[Theorem~1]{Quadratic} is at least $2^{26}>37\,000\,000$.
At $n=1$ it is $2^{25}<37\,000\,000$, and the extension is a star
or a singleton.
Our quadratic proof uses two separated intervals and a movable pair
(Section~\ref{sec:bands}). Younso~\cite[Sections~5--7]{Quadratic}
groups small subtrees and packs transfers in parallel. Wu
\cite[Section~4]{Wu} chains the requests for pairs at low labels
and closes each chain with a pair at the second site.

\lead{Prescribing zero.}
Superdock~\cite[Theorem~5.9 and Corollary~5.10]{Superdock} used
consistent labelings to prove eventual gracefulness for attachment
at one prescribed vertex. For the same positive consistency
condition, Younso~\cite[Appendix~K, Theorem~11]{Large} states a
linear span bound at every prescribed root. For $m\ge1$ edges it is
$2^{312}(m+1)\le2^{313}m<10^{106}m$. A singleton has span zero.
Theorem~\ref{th:positive} provides a different construction with
a larger constant, using a schedule based on subtree sizes and
a matching of the remaining children in columns. The logarithmic
lower bound in Corollary~\ref{cor:lower} requires a prescribed gap.

\lead{Other attachment conditions.}
The criteria with $90n$ leaves at each of four connected sites
\cite{Four} and $17n$ at each of two adjacent sites \cite{Adjacent}
require $a_x\ge\deg_H(x)-1$ elsewhere. The latter characterizes
when the endpoints can receive the two extreme labels, with a
parity exception. Lapierre and
McGuinness~\cite{Lapierre} start with a bipartite graceful labeling.
For paths, see~\cite{Paths} on subdivisions and
\cite[Theorems~1.2 and~6.1]{Wu} on attaching pendant paths while
preserving given coordinates up to translation. Our substitutions
restore paths already present in the input.

\lead{Choosing the parents.}
Younso~\cite[Theorem~1]{Sublinear} gives a common $r=o(m)$ for all
$m$-edge trees at each sufficiently large $m$. Exactly $r$ new
leaves suffice with any prescribed oriented edge carrying $0,m+r$.
Theorem~4 of~\cite{Sublinear} allows a range of exact budgets and
some forbidden parents.
Both constructions choose the distribution. Theorem~\ref{th:linear}
must accommodate every prescribed distribution meeting its bound.
Okechukwu~\cite{Okechukwu} allows a choice of supertree, as does
Younso~\cite[Theorem~1]{Fixed} with the old labels fixed.
Starting with a gracefully labeled tree of order $s$,
Younso~\cite[Theorem~2]{Exchange} permits $b$ new vertices with
prescribed earlier parents for $54b\le s$, allowing the loss of
up to $9b$ old edges. We retain every old edge.

\lead{Relaxations and typical trees.}
Letzter, Pokrovskiy and Williams~\cite[Theorem~1.3]{LPW} obtain
$(1-o(1))n$ distinct differences in a bijective labeling of any
$n$-vertex tree. For trees with $m$ edges, Toosi gives distinct
differences in an enlarged label interval, with upper endpoint
$m+o(m)$ asymptotically \cite[Theorem~1]{Range} and at most
$\floor{(3m-1)/2}$ for every $m\ge1$ \cite[Corollary~2]{Half}.
These relaxations allow missing differences or unused labels.
Dumas~\cite[Theorem~1.1]{Dumas} gives an exponentially small
exceptional proportion for gracefulness with any prescribed zero
among unrooted isomorphism classes. Hypergraph matching is also
used in~\cite[Sections~6--7]{Dumas}, there for the simultaneous
completion of paths of length two.

These comparisons concern the cited versions of the preprints.
We have not independently verified their proofs. Wu reports Lean
verification of an arithmetic input for paths \cite[Section~7]{Wu}.
Our Lean proofs of the three cases and their combination assume
none of the cited preprints.

\blockpart{From prescribed leaves to matching problems}{part:basic}
\section{A matching lemma for unequal demands}\label{sec:match}

We take $\N=\{0,1,\ldots\}$. Counts, widths and radii are nonnegative
integers unless specified otherwise. Intervals contain the integers
between their endpoints, with both endpoints included unless marked open.
A \emph{site} is an old vertex with a request for new leaves. Some
requested leaves can be incorporated into $H$ first. The enlarged tree
is the \emph{prepared core}, denoted by $S$.

\subsection{The completion hypergraph}

Fix an injective labeling $f$ of $S$ in $[0,N]$ with distinct edge
differences. Let $\req$ be the set of remaining requested leaves, with
each leaf individually named and its prescribed parent denoted by $p(r)$.
Let $\lab$ be the unused labels in $[0,N]$ and $\dif$ the unused
differences in $[1,N]$. Since the tree $S$ already uses $|S|$
labels and $|S|-1$ differences, the three sizes agree,
\[
     |\lab|=N+1-|S|=N-(|S|-1)=|\dif|=|\req|.
\]
In the tripartite $3$-uniform hypergraph $\HH(f)$ take one edge
\[
     \bigl(r,x,\abs{x-f(p(r))}\bigr)
     \quad\text{for }r\in\req,\ x\in\lab,\ \abs{x-f(p(r))}\in\dif .
\]
The three parts are disjoint copies. A perfect matching is equivalent
to a graceful completion with the fixed core labels. Indeed the edge
through a request specifies its label and difference, and disjointness
is exactly the pair of injectivity conditions. Conversely, the labels
of the leaves in a completion give the matching.

\begin{proposition}\label{prop:exact}
The equivalence with perfect matching holds for \emph{any} map
$f\colon V(S)\to\N$, dropping the initial validity assumptions.
Take unused slots by set difference in the same two intervals.
\end{proposition}
\begin{proof}
One direction follows by restriction of a completion. In the other,
a perfect matching forces $|\lab|=|\dif|=|\req|=N+1-|S|$.
Thus the old vertices have occupied $|S|$ different valid slots
and the old edges have occupied $|S|-1$ different valid slots.
This forces validity and gives the completion as above.
\end{proof}

For a small example, let $S$ be an edge with endpoint labels
$0$ and $4$. Suppose there is one request at zero and two at
four. Both unused sets are $\{1,2,3\}$. The two leaves at
four can take $1,3$, producing $3,1$. The leaf at zero then
takes $2$ and produces $2$. Giving the first two leaves
$1,2$ instead would leave the label $3$ and the difference
$1$, which cannot be paired at zero. In particular, choosing
distinct labels and distinct differences for a few requests
can still prevent completion.

We will specify matchings by parent and label. Occurrences at a parent
can be put in any bijection with its named leaves. An equivalent
verification for a complete construction is to check the request
counts and coverage of every required label and difference. The
cardinalities then imply that no slot was used twice.

\begin{lemma}[Coverage and named requests]\label{lem:pay}
Write $\Pay(D;X,Y)$ for the following relation on finite multisets of
integers. There is a list of triples $(p,x,d)$ with projections
$D,X,Y$, respectively, and $d=|x-p|$ in each triple.
The order of each projection is ignored. Then
\begin{enumerate}[label=\textnormal{(\roman*)}]
\item The three cardinalities are equal. The sum of all entries
in $D,X,Y$ is even.
\item Solutions add componentwise. If inputs and outputs form
subsets of the free slots and the multiset of used parent labels
is at most the multiset of requests, the solution can be assigned
to actual leaves, including with repeated parents.
\item Suppose the old values cover a multiset of slots $X_0$ in
the sense that each member is attained there, and old edges likewise
cover $Y_0$. If
\[
  X_0+X=[0,N],\quad Y_0+Y=[1,N],\quad
  \Pay(D;X,Y)
\]
as multisets, with $D$ the full multiset of labels of the
requested parents, we have a graceful completion.
\end{enumerate}
\end{lemma}
\begin{proof}
Every triple contributes one entry to each projection. It
contributes $2\max(x,p)$ to the sum, proving (i).
Concatenation proves additivity. To realize the first triple,
choose a currently unassigned leaf whose parent has label $p$.
One exists because of the multiplicity bound. Give it $x$ and
remove that triple and leaf. All multiplicity comparisons still
hold after subtracting one occurrence at $p$. Continue by induction.
For (iii) this uses every requested leaf and covers the entire
vertex and edge intervals. The target has $N+1$ vertices and $N$
edges. A surjection between finite sets of the same size is a
bijection. This argument also rules out any extraneous label
or any duplicated difference.
\end{proof}

We use multiset sums on the two sides independently. The same
integer may be a label and a length, even in one triple.
When $D'\le D$ the unused parent multiplicities are determined by
$D-D'$. For a matching whose demands are chosen during the proof
we will bound the multiplicity used at each possible parent. This
keeps all the comparisons local even when $|D|$ is large.

When the two unused sets coincide we project a triple to an arc
$x\longrightarrow |x-f(p(r))|$ colored by the request. A collection
of vertex-disjoint directed cycles with distinct requests covers the
same slots on both sides. This projection is useful because all slots
left over can be covered by loops at a site of label zero, provided
that the number of unused requests there is correct.

\subsection{Reflected columns}

Suppose there is a distinguished site $z$ of label $H_*$ with $K$
requested pairs of leaves. Other sites $v_1,\ldots,v_t$ have labels
$p_1,\ldots,p_t$ and require $k_1,\ldots,k_t$ pairs, respectively.
The following lemma is independent of the tree. Its cycles
are related to the transfer runs in~\cite[Lemma 7]{Quadratic}
and the paths of indices closed by a pair at a single site
in~\cite[Section~4.4]{Wu}.

\begin{lemma}[Reflected columns]\label{lem:columns}
Let $B$ be a finite set of forbidden integers on both slot sides.
Suppose
\begin{equation}\label{eq:column}
 K\ge k_1\ge\cdots\ge k_t\ge1,\qquad
 |B|+K<d,\qquad p_i\ge d,\qquad
 2\left(d+\sum_{i=1}^t p_i\right)\le H_*.
\end{equation}
The requests at $z,v_1,\ldots,v_t$ admit a matching using the same
set of labels and differences in $[1,H_*-1]\setminus B$.
When $t=0$ the first chain of inequalities is vacuous and $K\ge0$
is arbitrary.
\end{lemma}
\begin{proof}
Put $T_0=0$ and $T_i=\sum_{j=1}^i p_j$. For a start $x\in[1,d-1]$
write
\[
     X_i=x+T_i,\qquad Y_i=H_*-X_i \qquad(0\le i\le t).
\]
For each $b\in[1,K]$ let $s_b$ count the sites with $k_i\ge b$.
These are the first $s_b$ sites. Thus the $b$th column of the
Ferrers diagram of the $k_i$ uses a prefix of a common word.

For a column of length $s=s_b$ use the cycle
\begin{equation}\label{eq:cycle}
 X_0 \xrightarrow{z} Y_0 \xrightarrow{v_1} Y_1
 \longrightarrow \cdots \xrightarrow{v_s} Y_s
 \xrightarrow{z} X_s \xrightarrow{v_s} X_{s-1}
 \longrightarrow \cdots \xrightarrow{v_1} X_0 .
\end{equation}
An empty column means $X_0\to Y_0\to X_0$ at $z$.
The two arcs at $z$ are reflections in $H_*/2$. At $v_i$ both
arcs subtract $p_i$. Thus each arc is an allowed hyperedge, and
there are two requests at $z$ and two at each site of the prefix.

For different starts the \emph{full} sets
$\{X_i,Y_i:0\le i\le t\}$ are disjoint. Indeed the intervals
$[1+T_i,d-1+T_i]$ are disjoint by the lower bound on $p_i$, and
all lie strictly below $H_*/2$. Their reflections lie strictly above it.
Thus in the auxiliary hypergraph whose edges are the full slot sets
of the starts, each slot has degree at most one. Every forbidden integer
eliminates at most one start, independently of $t$. At least
$d-1-|B|\ge K$ starts survive. Assign a different one to each column
and truncate to its prescribed prefix. The full sets were disjoint, so
the truncated cycles form the required matching.
\end{proof}

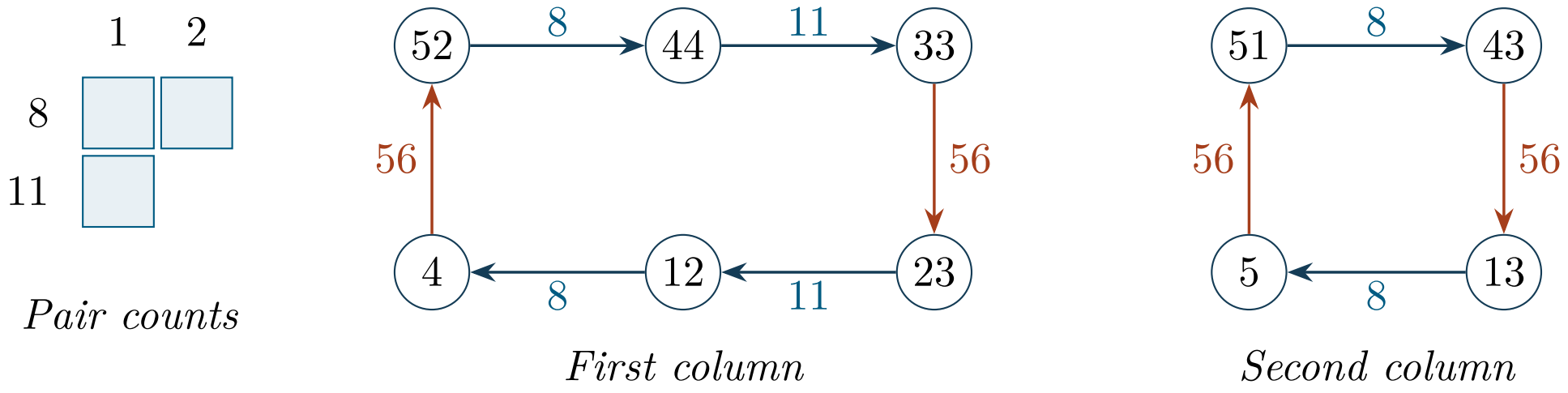
\begin{figure}[tb]
\centering
\begin{tikzpicture}[x=1cm,y=1cm,>=Stealth,
  slot/.style={circle,draw=ink,minimum size=6.1mm,inner sep=0pt,font=\small},
  arr/.style={->,line width=.65pt,draw=ink},
  fc/.style={font=\small,inner sep=1pt,text=blue},
  captext/.style={font=\small\itshape}]
\foreach \i/\k in {0/1,1/2}{
  \node[font=\small] at (.79+\i*.64,1.96) {$\k$};
}
\foreach \y/\v in {1.30/8,.66/11}{
  \node[font=\small,anchor=east] at (.36,\y) {$\v$};
}
\foreach \x/\y in {.79/1.30,1.43/1.30,.79/.66}{
  \draw[fill=blue!9,draw=blue] (\x-.29,\y-.29) rectangle (\x+.29,\y+.29);
}
\node[captext] at (.88,-.34) {Pair counts};
\foreach \n/\x/\y/\val in {a/3.35/0/4,b/3.35/1.85/52,c/5.40/1.85/44,d/7.45/1.85/33,
  e/7.45/0/23,f/5.40/0/12,g/10.02/0/5,h/10.02/1.85/51,i/12.1/1.85/43,j/12.1/0/13}{
 \node[slot] (\n) at (\x,\y) {\val};
}
\foreach \l/\r/\val in {b/c/8,c/d/11,h/i/8}
  \draw[arr] (\l) -- node[fc,above=1pt]{\val} (\r);
\foreach \l/\r/\val in {e/f/11,f/a/8,j/g/8}
  \draw[arr] (\l) -- node[fc,below=1pt]{\val} (\r);
\foreach \l/\r in {a/b,g/h}
  \draw[arr,draw=rust] (\l) -- node[fc,left=2pt,text=rust]{56} (\r);
\foreach \l/\r in {d/e,i/j}
  \draw[arr,draw=rust] (\l) -- node[fc,right=2pt,text=rust]{56} (\r);
\node[captext] at (5.40,-.76) {First column};
\node[captext] at (11.06,-.76) {Second column};
\end{tikzpicture}
\caption{Two columns with starts $4$ and $5$. Each arrow is labeled
by the label of the parent. The source is a leaf label and the target
is its edge difference.}\label{fig:columns}
\end{figure}

\begin{example}\label{ex:columns}
Take $d=8$, $H_*=56$, $(p_1,p_2)=(8,11)$, $(k_1,k_2)=(2,1)$,
$K=2$ and $B=\{1,2,8,11,56\}$. At label $8$ the only available
pair of distinct positive integers summing to $8$ is $\{3,5\}$.
Two such pairs are needed. Figure~\ref{fig:columns} shows how
the two reflected cycles supply all ten leaves despite this local
shortage.
\end{example}

\subsection{Consistency and completion}

The positive seed in Theorem~\ref{th:positive}
is a consistent range-relaxed labeling in the sense of~\cite{Superdock}. In a seed with maximum at most $N$,
the forbidden set $B$ of nonzero labels is also the set of used
differences.

\begin{lemma}[Direct pairs]\label{lem:pairs}
Let $B$ be a set of $b$ forbidden slots. Suppose $J$ pairs are requested
at sites with labels at least $2(b+2J)+1$ and at most $N$.
All pairs can be matched on identical sets of labels and differences
in $[1,N]\setminus B$.
\end{lemma}
\begin{proof}
A site of label $p$ has $\floor{(p-1)/2}$ disjoint pairs
$\{x,p-x\}$ with $0<x<p-x$. Each occupied slot destroys at most one.
If $J=0$ there is nothing to place. Otherwise at most $b+2J-2$
slots are occupied before any choice. Use a free
pair and mark its two slots. Its two differences are the labels
exchanged.
\end{proof}

\begin{proposition}[Two intervals]\label{prop:mixed}
Let a prepared core have a positive seed with $b\ge1$ nonzero labels,
all in $[d,F]\cup[R,N]$, where $0<d\le F<R$.
Away from the root write the remaining requests as $k_v$ pairs per
site, with $J=\sum k_v$ and $K=\max k_v$. Suppose a nonroot vertex
$z$ with $k_z=K$ has label at least $R$. If
\begin{equation}\label{eq:mixed}
   b+K<d,\qquad 2(d+bF)\le R,\qquad 2(b+2J)+1\le R ,
\end{equation}
the target tree is graceful with zero at the root.
\end{proposition}
\begin{proof}
Apply Lemma~\ref{lem:columns} with $H_*=f(z)$ and with all positive
demands at labels at most $F$. Their \emph{distinct} labels sum to
at most $bF$, regardless of their multiplicities. The columns consume
all $K$ pairs at $z$. If $J'$ pairs remain, the forbidden set has
size $b+2(J-J')$, so Lemma~\ref{lem:pairs} applies. Finally give all
unused positive labels to leaves at the root. They realize exactly
the missing differences. The number of such labels is $N-b-2J$,
which is the prescribed remaining count there.
\end{proof}

The distinction between $K$ and $J$ in \eqref{eq:mixed} is important.
Direct pairs alone would require every low label to be of order $J$.
In the column matching it suffices that their minimum exceed $b+K$,
and the label span needed for a column is paid only once per
distinct site.

\pfref{\code{completion\_iff}, \code{Cyclic.Pay.plan}, \code{realize\_plan},
\code{Covers.realize}, \code{carrier\_columns}, \code{mixed\_trades}.}

\section{Consistent labelings with two local divisibility conditions}\label{sec:seed}

We use a rooted tree with $b$ nonroot vertices. Equivalently we may
have several rooted components with their roots identified at a common
zero. The parent of $x$ is denoted by $p(x)$. A \emph{signed seed}
assigns integers $g(x)$, with $g(\text{root})=0$, so that the
nonroot absolute values are nonzero and distinct, and
\begin{equation}\label{eq:seed}
 \bigl\{\!\bigl\{\abs{g(x)}:x\ne\text{root}\bigr\}\!\bigr\}
 =
 \bigl\{\!\bigl\{\abs{g(x)-g(p(x))}:x\ne\text{root}\bigr\}\!\bigr\}.
\end{equation}
A partial seed satisfies the same condition on an ancestor-closed set
of assigned vertices containing the root. An unassigned vertex is
called pending. All children, grandchildren and paths below are taken
in the rooted direction. In particular, a pending grandchild for
the reservation rule means a two-edge path on which both the
child and the grandchild are pending. If the child is already
assigned, its own reservations govern the next step.

\subsection{Free and forced choices}

We use the local operations of~\cite{Younso}.
For a tree with $b$ edges, \cite[Appendix~J, Lemma 10]{Large}
and~\cite[Lemma 4]{Quadratic} give signed span $512(b+1)$.
Wu~\cite[Lemma~3.1]{Wu} reserves the forced halvings of each
block together and obtains $56b$. Our proof uses two local
reservations, also needed for the positive construction below.
At the root, a child can be
given any fresh label. At a nonzero parent of label $P$ we can use
the following lists.
\begin{center}
\begin{tabular}{@{}lll@{}}
\toprule
New vertices & Labels & Differences, up to sign\\
\midrule
Two children & $y,\ P-y$ & $P-y,\ y$\\
A descending path of length three & $y,\ P-y,\ P-2y$ & $P-y,\ P-2y,\ y$\\
One child & $P/2$ & $P/2$\\
\bottomrule
\end{tabular}
\end{center}
The issue with the last operation is to ensure divisibility and
availability with no choice left. We call two integers \emph{separated}
if their absolute values are unequal and neither absolute value
is twice or four times the other.

\begin{lemma}[Local reservations]\label{lem:guards}
Suppose the following conditions hold at every assigned nonroot
vertex of label $P$.
\begin{enumerate}[label=\textnormal{(\roman*)}]
\item If it has a pending child, $P$ is even and $|P|/2$ is unused.
\item If it has a pending grandchild, $4\mid P$ and $|P|/4$ is unused.
\end{enumerate}
Here unused means absent from the assigned absolute values.
A free operation at the root, a sibling pair or a path of length
three preserves these conditions if each new label with a pending
child is a multiple of four, and the new labels are separated from
each other and from every old label including zero.
If the sole pending child $a$ of a nonzero parent has no pending
grandchild of its own, it can be given $P/2$, preserving both
conditions.
\end{lemma}
\begin{proof}
Separation gives exactly the required exclusions in a free operation.
In the forced case the half is integral, nonzero and unused by (i).
The old parent has no pending child after the operation.
If $a$ still needs a half, the old parent's quarter was reserved
by (ii) and $P/2$ is even. The vertex $a$ needs no quarter.
A different old vertex cannot have reserved $|P|/2$ as its own
half, by injectivity in absolute value. If it had reserved $|P|/2$
as its quarter, its half would be $|P|$, contrary to (i) before
the operation. The displayed difference identities give
\eqref{eq:seed} after each step.
\end{proof}

We record the counting argument with the constants that will be used.
The candidates $y=4t$ give at most three forms
\[
              4t,\qquad P-4t,\qquad P-8t.
\]
For any form $A$ and fixed integer $z$, failure of separation is
contained in the ten equations $\alpha A=\beta z$ with
\[
   (\alpha,\beta)\in
     \{(1,\pm1),(1,\pm2),(1,\pm4),(2,\pm1),(4,\pm1)\}.
\]
Each costs at most one value of $t$. For two different new forms the
same count applies if $P\ne0$. Indeed proportional forms with
nonzero constant term would have to have equal slopes, and only
one form has zero constant term. At $P=0$ we use just $4t$.
With at most $m$ old values including zero, more than $30m+90$
trials suffice. Indeed each of the three forms is compared with at most $m$ old
values, including zero, and there are only three unordered pairs
of distinct forms. Thus even $30m+30$ bounds the number of
isolated forbidden trials. The larger allowance will also cover
shorter lists of forms.

\begin{lemma}[Signed linear span]\label{lem:signed}
For $b\le m$, a signed seed exists with every absolute value at most
\[
                   W(m)=120m+364 .
\]
A specified nonroot label can be required to be positive.
\end{lemma}
\begin{proof}
Start with the root. Take any pending child of an assigned parent.
At zero use a free choice. Otherwise use a sibling pair if possible,
then a path of length three through the chosen child if possible,
and otherwise the forced half. Lemma~\ref{lem:guards} applies.
At a path step the input has a pending grandchild, so all outputs
are multiples of four. At a sibling step this same fact holds if
either child will have a pending child. With the notation $W=W(m)$,
take all integers $t$ satisfying $|P-8t|\le W$. There are at least
$W/4>30m+90$ of them. The three forms have absolute value at most
$W$, since $P-4t$ is the midpoint of $P$ and $P-8t$, and $4t$ is
half their difference. More explicitly,
$P-W\le8t\le P+W$ gives an interval of length $W/4$ for $t$.
It contains at least $\floor{W/4}=30m+91$ integers.
Before a step there are at most $m$ old
values, including zero. The count above supplies a free choice,
and halving cannot enlarge the span. The process ends because
each step assigns a vertex. Negate all labels if needed.
\end{proof}

\subsection{Positive labels on short remaining branches}

We will stop several constructions with branches of bounded
height still pending. The following common argument finishes them.
The height at an assigned vertex refers only to paths from it all
of whose subsequent vertices are pending.
\begin{lemma}[Terminal completion]\label{lem:short}
Suppose that $b\le m$, that $d\ge400(m+4)$, and that a positive
partial seed satisfies Lemma~\ref{lem:guards}. Assume every child
of the root has been assigned. Give each assigned nonroot vertex
$v$ a lower bound $d_v\ge d$ and an upper bound $F_v$.
If at each vertex with $h>0$ its label $P$ and remaining height $h$ satisfy
\[
                   4^h d_v\le P\le F_v ,
\]
then every pending branch at $v$ can be completed within $[d_v,F_v]$.
All these completions can be made simultaneously.
\end{lemma}
\begin{proof}
Use the same priority among sibling pairs, paths and forced halves.
At a free step with input $P$, choose $y=4t$ with
$P/4\le y\le P/3$. The input is at least $4d$ whenever a child remains.
The interval for $t$ has length $P/48\ge d/12$, and
$\floor{d/12}>30m+90$. Thus separation can be enforced.
Each new label is between $P/4$ and $P$, also for a forced half.
Each new vertex inherits the bounds of the input and has remaining
height at most $h-1$. These bounds therefore persist, as do the
two reservations. Induct on the number of pending vertices.
\end{proof}

For later use, to prepare a core with one or two designated vertices
called \emph{anchors}, include one new leaf at every site of odd demand
outside the anchors. Then all remaining demands off the anchors
are even. In the two-anchor argument only, if all those demands were
even and some were positive, include a single pair at one such site.
This last provision ensures that whenever requests off the anchors
remain, the enlarged core contains an edge joining two nonanchors.
In either version, when $n\ge2$ the prepared core has at most $2n$
vertices.

The bookkeeping also works if the leaves have names.
A submultiset $J$ of the requests can be moved into the core
by choosing one unused leaf with the prescribed parent for every
successive occurrence in $J$. No old edge is lost and the resulting
tree has the enlarged core plus exactly the remaining requests.
\pfref{\code{signed\_seed}, \code{Built.tail\_step}, \code{odd\_split},
\code{subfamily}, \code{move\_to\_core}.}

\section{Two arbitrary attachment sites}\label{sec:two}

We prove Theorem~\ref{th:two}. Prepare $S$ with anchors $u,v$ as
above. Write $a,b$ for their two demands, and let $J$ count the
remaining pairs off the anchors. Thus
$N+1=|S|+a+b+2J$. Throughout this section put
\[
     W=W(2n),\qquad
     P=2\floor{(N-W)/2}.
\]
The demands $a,b$ are at least $7W+1$. In particular $P>2W+2$ and
$N=P+W+\delta$ with $\delta\in\{0,1\}$.

\subsection{Contraction and restoration}

The anchor geometries occur in~\cite[Section 2.1]{Younso}.
For related signed lifts see~\cite[Appendix~J]{Large}
and~\cite[Section 2]{Quadratic}. Wu~\cite[Proposition~3.2]{Wu}
also contracts the two sites, fills triples at the boundary and
orders the remaining pairs by displacement. In that proof the
quotient has at most $4h-8$ edges for $h$ internal vertices.
The signed bound $56$ per edge gives $7\cdot56(4h-8)+2\le1568h+2$.
Here the preparation and Lemma~\ref{lem:signed} give
$7W(2n)+1=1680n+2549$.

In cases (a)--(c) take $f(u)=0$ and $f(v)=P$ after any
indicated interchange. In the following
reductions a root created by identifying the anchors is labeled zero.
Use Lemma~\ref{lem:signed} on the reduced tree. Each ordinary
nonzero signed label $s$ is lifted to
\begin{equation}\label{eq:lift}
          \lambda(s)=\begin{cases}
            s & s>0,\\
            P+s & s<0 .
          \end{cases}
\end{equation}

\begin{enumerate}[label=\textnormal{(\alph*)}]
\item If $u,v$ are adjacent, contract $uv$. Restoring it realizes
difference $P$.

\item If the path from $u$ to $v$ starts $u,e,z,\ldots,v$ and has
length at least three, delete $ue$, identify $u$ with $v$, and
contract $ez$. The same reduction works if the path is $u,e,v$
and $e$ has another neighbor $z$. In both cases deleting $ue$
separates $u$ and $v$, so the identification joins two trees at one
vertex. Call the signed label of the contraction of $ez$ $t$ and
make it positive. Set
\[
             f(z)=t,\qquad f(e)=P+t .
\]
The edges $ue,ez$ give $P+t,P$, respectively.

\item Suppose the path is $u,w,v$ and $w$ has degree two in $S$.
If there is a side path $u,e,z$ with $e\ne w$, remove $w$ and its
two edges, identify $u,v$, and contract $ez$, keeping $ue$.
Interchange $u,v$ first if the side path is at $v$.
The reduced tree has an edge from the root to the contraction
whose signed label is again taken as $t>0$. Restore with
\[
       f(e)=P+t,\qquad f(z)=t,\qquad f(w)=P-t .
\]
The reduced difference $t$ on the retained edge is now supplied by
$wv$. The edges $ue,ez,uw$ supply $P+t,P,P-t$.

\item In the remaining case every vertex other than $u,w,v$ in $S$
is a leaf at $u$ or $v$. By the preparation rule there are no remaining
requests off the anchors. In the full target let $a',b'$ be the
numbers of leaves at $u,v$ other than $w$. Use labels $0,1,b'+2$
at $u,v,w$, respectively. Give $[2,b'+1]$ to the leaves at $v$ and
$[b'+3,N]$ to the leaves at $u$. The differences are $[1,b']$,
$b'+1,b'+2$ and $[b'+3,N]$. This case is complete.
\end{enumerate}

In cases (a)--(c), group the boundary slots into triples
\[
                \{j,\ P-j,\ P+j\},\qquad 1\le j\le W.
\]
All are disjoint. For each absolute nonzero value $j$ in the reduced
seed, one label among $j,P-j$ is used. The corresponding reduced
difference $j$ gives one length in this triple. Indeed the two
restored endpoints equal their signed coordinates plus either
zero or $P$. Thus the length is $j$, $P-j$ or $P+j$.
The exception of the retained edge in (c) was accounted for by $wv$.

A length $P+j>P$ from one of these reduced differences can only
involve $e$, since all other labels are at most $P$. Its other
endpoint has positive label, as $ue$ was accounted for separately.
Hence $j<t$. In particular the special length $P+t$ cannot occur
twice. Case (b) uses in addition label and difference $P+t$.
In case (c) all three slots at $t$ are occupied on both sides.
To check the multiplicities, in (a) the reduced tree has $|S|-2$
nonroot vertices and we add the label and length $P$. In (b) it has
$|S|-3$, and we add $P$ and $P+t$ on both sides. In (c) it has
$|S|-4$, and we add $P,P-t,P+t$ on both sides, with the original
length $t$ now on $wv$. The nonroot labels represented by
\eqref{eq:lift} and the corresponding lengths lie in disjoint triples
for distinct absolute values. At the triple for $t$ in (b) the
original represented length cannot be $P+t$ by the preceding
strict inequality. Thus the counts and disjointness hold together.

\subsection{Boundary and interval matching}

First fill unused boundary slots. At an empty triple assign all
three labels to leaves at zero. In an ordinary occupied triple,
if the represented length is $P+j$, put the still free label $P+j$
at the anchor $P$ to obtain difference $j$. Otherwise fill $P+j$
at zero if it is free. Among $j,P-j$ one label and one difference
remain, except in the already complete triple in (c). Assign the
label at zero to keep its value, or at $P$ to exchange it with its
reflection. The excess label $N$ when $\delta=1$ goes to a leaf at
zero. This uses at most $3W+1$ leaves in total. Each anchor retains
at least $4W$ leaves, since $7W+1-(3W+1)=4W$, and the unused labels and differences now
coincide with
\[
                      [W+1,P-W-1].
\]

We describe the interval step as a matching. A reflection block of
depth $q$ at the ends of $[L,P-L]$ consists of $L+i,P-(L+i)$ for
$0\le i<q$. We use the classical transfer identity
\cite{HH,Superdock}. Two labels $x,y$ originally placed at an anchor
of label $A$ can both be placed at a site of label $p$ if
$x+y=p+A$, since $|x-p|=|y-A|$ and $|y-p|=|x-A|$.

\begin{lemma}[Ordered displacements]\label{lem:displace}
Take $k$ requests for pairs at sites of labels $p_i$, and an anchor
of label $A\in\{0,P\}$. If $-W\le p_i+A-P\le W$ for each $i$, a
reflection block of depth $k+2W$ can be filled by the $k$ pairs and
exactly $4W$ leaves at $A$, provided $2(L+k+2W)\le P$ and $L\ge1$.
\end{lemma}
\begin{proof}
Order the pairs so that $d_i=p_i+A-P$ is nondecreasing,
$0\le i<k$. Set
\[
       x_i=L+W+i+d_i,\qquad y_i=P-(L+W+i).
\]
The $x_i$ increase strictly and the $y_i$ decrease strictly, on
opposite sides of the block. In fact
$L\le x_i\le L+k+2W-1$, while $P-y_i=L+W+i$ is in that same
range. The last allowed lower coordinate is strictly below $P/2$.
The pairs are disjoint and
$x_i+y_i=p_i+A$. If provisionally placed entirely at $A$, the block
covers its own differences, by identity or reflection. Transfer the
displayed pairs to their sites. The remaining $4W$ labels stay at
$A$. This proves the matching claim.
\end{proof}

Apply the lemma first to low sites $p_i\in[0,W]$ using $A=P$, then
to the high sites in $[P-W,P+W]$ using $A=0$. These blocks fit.
The interval has odd size, contains $2J$ slots for the remaining
pairs and at least $8W$ further slots for the anchors. Thus at least
one slot remains after both blocks, whose total depth is $J+4W$.
The remaining interval is still symmetric about $P/2$.
Exactly one of the remaining anchor counts is odd. Give its anchor
the center and distribute all other positions in mirror pairs
according to the two counts. Either anchor covers both differences
of a mirror pair. This proves Theorem~\ref{th:two}.
\qed

\pfref{\code{Core.two\_cover}, \code{two\_anchors}, \code{rail\_match}.
For the graph reductions see the \leanmodule{Geometry}, the
\leanmodule{Quotient} and the \leanmodule{Restore}.}

\section{Two separated intervals and the uniform bound}\label{sec:bands}

For the column matching we must place a specified vertex in the high
interval. We also need to keep the low labels small even when the gap
between the two intervals is arbitrarily wide. A change to a pair of
already assigned vertices will let us process a branch at any low parent.

\begin{theorem}[Two intervals with a marked vertex]\label{th:band}
Consider a rooted tree with $b$ nonroot vertices, one of them marked
$z$. Let $b\le m$, $d\ge400(m+4)$ and $R\ge66d$ be integers. Put
\[
 F=65d,\qquad G(k)=16R+3Fk,\qquad M_*=5G(m)+d .
\]
There is a positive seed taking its nonzero values in
\[
                 [d,F]\ \cup\ [R,M_*]
\]
with the label at $z$ in $[R,M_*]$.
\end{theorem}

\subsection{The construction before terminal completion}

Color the ancestors of $z$, including $z$, red. A vertex has at most
one red child. During this stage all assigned nonroot labels are
multiples of four, pairwise separated and at most $M_*$. Write $k$
for the number of pending vertices. The low and high ranges at this
stage are respectively
\begin{equation}\label{eq:floor}
 [64d,F],\qquad [\,G(k)+4G(m)\,\mathbf 1_{\{z\text{ pending}\}},\,M_*\,].
\end{equation}
A low vertex is never $z$ and has no pending red child.
We maintain \eqref{eq:seed}. An ordinary step adding any positive
number of vertices decreases the required high lower bound by at
least $3F$. The additional term in \eqref{eq:floor} is spent at most
once.

Give the children of the root fresh high labels. The interval in
\eqref{eq:floor} has width at least $d$, and separation from all old
values costs at most $10m$ trials per new label. Say that the low
vertices are \emph{settled} if no path of four pending vertices starts
immediately below any of them. Initially this holds vacuously.

When the low vertices are settled, choose a high parent of label $P$
with a path through three pending vertices $a,b',c'$ in that order.
If $a=z$, use a triple $y,P-y,P-2y$ with $P/4\le y\le P/3$ as in
Lemma~\ref{lem:short}. All three labels are at least $P/4\ge G(m)$.
The additional term in \eqref{eq:floor} has disappeared, so all
three are high. No low vertex has acquired a new pending path.

Suppose $a\ne z$. Set $f(a)=y$ in the low range. If $a$ has a red
child different from $b'$, include that child as an extra vertex
and give it $P-y$. Write
\[
  C=\begin{cases}
     P-y &\text{without the extra vertex},\\
     P-2y &\text{with the extra vertex}.
  \end{cases}
  \qquad
  f(b')=C,\quad f(c')=C-y .
\]
The new differences are the new labels in cyclic order, since
each edge from $a$ to a child subtracts $y$ from the child's label,
and the last edge gives $y$. For each of at most four forms
$y,P-y,P-2y,P-3y$ the old-value exclusions and internal comparisons
cost at most $10m+40$ trials. There are at least $\floor{d/4}$
multiples of four in the low range, more than enough. All new high
labels have lost at most $3F$. The vertex $a$ has no pending red
child, and the last two vertices form the movable pair below.

\subsection{Moving a pair}\label{sec:relay}

Call vertices $b',c'$ a \emph{movable pair} under $a$ if their
labels are $C,C-y$ with $f(a)=y$ low, the only assigned child of
$b'$ is $c'$, and $c'$ has no assigned child. Both labels must be
high. The purpose of the second vertex is to keep difference $y$
unchanged when the pair moves.

While some low vertex of label $\lambda$ has a pending path
$x,r,q,e$ below it, perform the following change. The low parent
need not be $a$. Choose a fresh low multiple $t$ of four and put
\begin{equation}\label{eq:relay}
\begin{array}{c|cccc|cc}
 \text{vertex} & x&r&q&e& b'&c'\\ \hline
 \text{new label} & C-2t & C-t & t & C & D & D-y
\end{array}
       \qquad D=C-2t-\lambda .
\end{equation}
On the new path, including its first edge at the low parent, the
differences in order are
\[
                        D,\ t,\ C-2t,\ C-t .
\]
On the old pair the two differences $C-y,y$ are replaced by $D-y,y$.
No other assigned edge changes. The label $C$ moves to $e$.
After cancellation of $C$ and $y$ the changes on the two sides of
\eqref{eq:seed} are identical. In particular a single movable pair can
serve different low parents in succession.

For example, take $C=400$, $y=20$, $\lambda=12$ and $t=16$,
ignoring the size requirements on the windows. The old pair
$400,380$ gave lengths $380,20$. After the change it reads
$356,336$ and gives lengths $336,20$. The new path reads
$368,384,16,400$ and gives lengths $356,16,368,384$.
On each side we have removed $380$ and added precisely
$16,336,356,368,384$. Neither side has lost the contribution of
a slot used elsewhere.

For clarity, the four new high forms other than the carried value
are ordered as
\[
             C>C-t>C-2t>D>D-y.
\]
They are all at least the new high lower bound, since
$D-y=(C-y)-(2t+\lambda)$. The loss from the smaller old label is
at most $3F$. They lie in an interval of width at most $4F$ with
lower endpoint at least $16R$, so are mutually separated. Each is
more than four times $t$. The five moving forms, including $t$,
are affine with nonzero slope in the trial parameter. At most
$50m$ trials are excluded by all old values, including the pair
before its change. The carried $C$ was already separated from the
unchanged labels. This proves that the step is possible.
The path is in a pending branch at a low parent, so it contains no
red vertex. Thus the new low vertex $q$ respects the red condition.
The old pair is still movable, because the new path starts at a
low vertex and neither of the high vertices of the pair has gained
an assigned child.

Each repetition reduces the number of pending vertices by four.
Once all low vertices are settled, return to the high-parent step.
Every step assigns at least one vertex, so this procedure stops.
At termination every high parent has remaining height at most two
and every low parent has remaining height at most three. All current
labels satisfy the hypotheses of Lemma~\ref{lem:guards} by
divisibility and separation. Use Lemma~\ref{lem:short} with
bounds $[R,M_*]$ for the high parents and $[d,F]$ for the low parents.
Indeed the respective lower bounds before completion are at least
$16R$ and $64d$. If the mark is still pending, its nearest assigned
ancestor is high by the red condition. It therefore ends high in
all cases. This proves Theorem~\ref{th:band}.
\qed

\subsection{Proof of Theorem~\ref{th:quadratic}}\label{sec:uniform}

For $n=1$ the target is a star, with the singleton allowed. For
$n\ge2$ take a site $u$ of largest demand.
If another site reaches $\two(n)$, use Theorem~\ref{th:two}.
Otherwise prepare a core with sole anchor $u$. Denote its number
of nonroot vertices by $b\le 2n$. Write $J$ for the number of
remaining pairs away from $u$, and let $z$ be a nonroot vertex
at which their multiplicity $K$ is maximal, chosen arbitrarily if
$J=0$. We have
\[
   K\le840n+1274,\qquad J\le 2n(840n+1274).
\]
Use Theorem~\ref{th:band} with
\[
    m=2n,\quad d=1600n,\quad F=104\,000n,\quad R=420\,000n^2.
\]
For $n\ge2$, $d\ge400(m+4)$ and $R\ge66d$. The three inequalities
of Proposition~\ref{prop:mixed} follow from
\begin{align*}
     b+K &\le 842n+1274 < 1600n,\\
     2(d+bF)&\le 3200n+416\,000n^2\le R,\\
     2(b+2J)+1&\le 6720n^2+10\,196n+1\le R .
\end{align*}
The upper endpoint of the seed satisfies
\[
       M_*=36\,720\,000n^2+1600n\le37\,000\,000n^2\le N .
\]
Proposition~\ref{prop:mixed} now supplies the matching, with all
remaining slots assigned at $u$.
\qed

\pfref{\code{banded\_seed}, \code{Core.quadratic}, \code{quadratic\_extension}.}

\section{Near-linear positive consistent labelings}\label{sec:near}

The estimate in Theorem~\ref{th:band} allows a loss proportional
to the entire number of vertices. When the gap between the bands
and the position of a mark are not prescribed, we can do better.
We give a positive labeling with a lower bound on all its nonzero
labels.

\begin{theorem}[Positive span]\label{th:span}
For a rooted tree with at most $m$ nonroot vertices and any integer
$d\ge400(m+4)$ there is a positive seed with every nonzero label
in $[d,\spanb(m,d)]$.
\end{theorem}

There are two sources of loss to control. A long path can require many
steps in succession, and a low vertex can have many long branches.
A weighted subdivision bounds the cost of the first. A change that
turns one movable pair into two bounds the cost of the second.
We keep the two accounts separate, since a long branch can start at
a low vertex created inside another long branch.

\subsection{Ranges and fresh choices}

For this section only put
\begin{equation}\label{eq:win}
\begin{aligned}
   W&=4097d, & A&=(40\ell(m)+50)W,\\
   M&=(64\ell(m)+83)W=\spanb(m,d),&
   \Bgt(s)&= A+(16\ell(s)+16)W .
\end{aligned}
\end{equation}
During the main stage the low window is $[4096d,W]$ and the high
window is $[A,M]$. Every label in either window will be a multiple
of four. Distinct values in these windows are separated in the
sense of Lemma~\ref{lem:guards}, since each window has ratio of
endpoints less than two and $A\ge50W$.

All fresh low choices below can be made by the same rule. Given a
set $Z$ of at most $m+20$ forbidden integers and at most seven
forms, each of type $t$, $c-t$ or $c-2t$ with fixed $c$, avoid $Z$
simultaneously on all the forms. Each forbidden value rules out at
most one choice per form. There are at least $\floor{d/4}$ multiples
of four in the low window, and
$\floor{d/4}>7(m+20)$. Old labels, labels already chosen for a
step, and fixed endpoints can all be included in $Z$. We check
inequalities between new values separately. In particular, whenever
a triple $t,P-t,P-2t$ is used below, the last two are high, distinct
and separated from the first.

\subsection{A weighted path substitution}\label{sec:subdivision}

For two different high endpoints $U,V$, the following seven-edge
word is useful.
\begin{equation}\label{eq:seven}
  U,\quad x,\quad V-y,\quad V-y-x,\quad U-x-y,\quad U-x,\quad y,\quad V .
\end{equation}
Here $x,y$ are low. The seven lengths, in order, are
\[
   U-x,\quad V-y-x,\quad x,\quad |U-V|,\quad y,\quad
   U-x-y,\quad V-y .
\]
Thus it retains the old length and adds the six inserted labels as
lengths. The high values decrease by at most $2W$ relative to the
smaller input. Provided this leaves them high, distinctness and
avoidance can be achieved by first choosing $x,U-x$ avoiding the old
set and $V$. Then choose $y,V-y,V-x-y,U-x-y$ avoiding the old set
and the first choices. The last three forms are mutually distinct,
since $x>0$, $U\ne V$ and $V\ne U-x$.

\begin{figure}[tb]
\centering
\begin{tikzpicture}[>=Stealth,
 hi/.style={draw=ink,circle,minimum size=6.6mm,inner sep=0pt,font=\small},
 lo/.style={hi,draw=rust,text=rust,fill=rust!6},
 len/.style={font=\small,inner sep=2pt,text=ink}]
\foreach \name/\xx/\yy/\val/\st in {
 a/0/0/120/hi,b/1.87/-1.1/5/lo,c/3.74/0/105/hi,d/5.61/0/100/hi,
 e/7.48/0/108/hi,f/9.35/0/115/hi,g/11.22/-1.1/7/lo,h/13.09/0/112/hi}
 \node[\st] (\name) at (\xx,\yy) {\val};
\foreach \i/\j/\v in {a/b/115,b/c/100,c/d/5,e/f/7,f/g/108,g/h/105}
 \draw[ink] (\i)--node[len,above=1pt]{\v}(\j);
\draw[blue,line width=1.1pt] (d)--node[len,above=1pt,text=blue]{$8$}(e);
\draw[blue,->,thin] (6.545,-1.02)--(6.545,-.14);
\node[below,font=\small\itshape,text=blue] at (6.545,-1.04) {Preserved difference};
\end{tikzpicture}
\caption{The arithmetic of \eqref{eq:seven} for $U=120,V=112,x=5,y=7$.
The three middle edges have high endpoints. Each can be expanded
again. The example illustrates the identity without the window
constraints.}\label{fig:seven}
\end{figure}
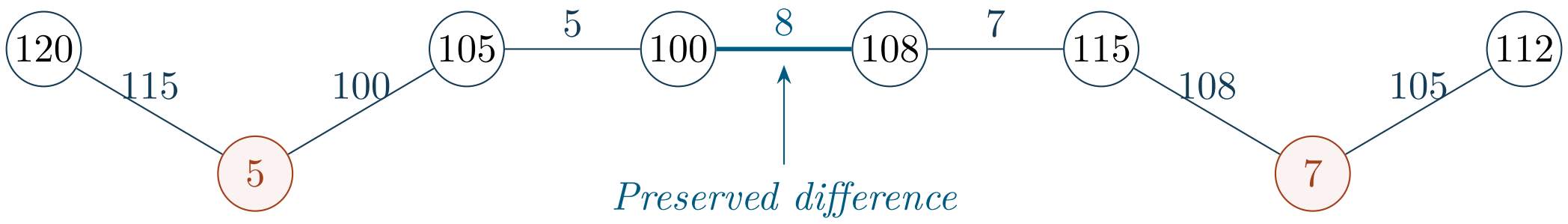

An edge expanded by \eqref{eq:seven} is a temporary edge between
two positions of a prescribed path. Its intermediate vertices are
precisely those positions skipped when the two endpoints were
chosen. The following version allows arbitrarily uneven weights at
these positions. For a branch of size $s$ and a segment of weight
$t$ define
\[
    \sweight(s,t)=A+\bigl(10\ell(s)+6\ell(t)+8\bigr)W .
\]

\begin{lemma}[Weighted substitution]\label{lem:bridge}
Let a path between $U,V$ have $6k$ internal positions of positive
integer weights with sum $t$. Suppose the endpoints are distinct
high multiples of four. For $k>0$ assume
\[
                  \min(U,V)\ge\sweight(s,t)+4W.
\]
Given a forbidden set $Z$ with $|Z|+6k\le m+10$, the internal
positions can be assigned distinct new multiples of four outside
$Z$, avoiding the endpoints, so that the differences are
$|U-V|$ together with all the new labels as a multiset.
A position of weight $w$ is either low or has a high label at least
$\sweight(s,w)$.
\end{lemma}
\begin{proof}
Include $U,V$ in the forbidden set if necessary. In the recursion
below the total of forbidden and yet-to-be-assigned positions is
then at most $m+12$, since endpoints for recursive calls have already
been chosen. The fresh-choice rule still applies, including when
one or two extra values must be protected within a step.

For $k=0$ keep the edge. For $k=1$ use \eqref{eq:seven}. Suppose
$k\ge2$. Use \eqref{eq:seven} and immediately expand its middle
edge by the same rule. This gives twelve fixed internal positions.
All newly introduced high labels are at least $\sweight(s,t)$,
since the two substitutions lose at most $4W$. The other two
high-high edges of the first substitution are available for further
expansion.

In the original word of weights this prescription gives the pattern
\[
 \underbrace{\bullet\ \bullet}_{2}\quad
 \underbrace{\vphantom{\bullet}\cdots}_{6i}\quad
 \underbrace{\bullet\ \bullet\ \bullet\ \bullet\
             \bullet\ \bullet\ \bullet\ \bullet}_{8}\quad
 \underbrace{\vphantom{\bullet}\cdots}_{6j}\quad
 \underbrace{\bullet\ \bullet}_{2},
 \qquad i+j=k-2 .
\]
The dots in the two variable intervals represent the internal
positions for the two recursive calls. Choose $i$ so that each
of these intervals has weight at most $t/2$. To see that this is
possible, move the middle eight positions in steps of six.
Their possible locations cover all positions except the first and
last two. Put a weighted median into those eight positions, or
use the extreme location if the median is among the first or last
two. A weighted median is a position with at most half the total
weight strictly to either side.

For a nonempty variable interval of weight $t'\le t/2$,
$\ell(t')\le\ell(t)-1$. Its endpoints therefore exceed or equal
$\sweight(s,t')+4W$. Apply induction in the two intervals in
succession, forbidding every value already used. The fixed positions
satisfy the asserted bound by monotonicity in $t$. The difference
identity composes because every substituted edge retains its own
difference. This proves the lemma.
\end{proof}

\subsection{Paths through large subtrees}

For a vertex $v$, let $s(v)$ be its subtree size including $v$
in the original rooted tree. Call $v$ \emph{active} if there is a
downward path of length six starting at $v$. This property is
independent of which vertices have been assigned. Call $v$
\emph{quiet} if it has no active child.

\begin{lemma}\label{lem:spine}
Suppose $v$ is an active pending child of an assigned vertex.
For either choice of residue $0$ or $1$ modulo six there is a
descending path of pending vertices starting at $v$ whose number
of vertices has that residue and is at least two. Its last two
vertices are quiet. Every active child off the path of a vertex on
the path has size at most $s(v)/2$.
\end{lemma}
\begin{proof}
Starting at $v$, follow a largest active child while one exists.
At a step every active child omitted has subtree size less than
half the size of its parent, by comparison with the chosen child.
The last active vertex has height exactly six. Continue by one
to six edges to obtain the required residue. From that last active
vertex on, all vertices are quiet. Ancestor closure makes the
whole path pending.
\end{proof}

Write $s=s(v)$ and at each position $i$ on the chosen path put
\[
       w_i=1+\sum_{\substack{q\text{ a child at }i\\
                             q\text{ off the path}}}s(q).
\]
The weights sum to $s$. For every active child of size $j$ left at
position $i$ we have $j\le w_i$ and $2j\le s$. In particular
\begin{equation}\label{eq:pay}
  \sweight(s,w_i)\ge\Bgt(j),\qquad
  \Bgt(s)-4W\ge\Bgt(j),\qquad
  \Bgt(s)-4W\ge\sweight(s,t)+4W\quad(0\le t\le s).
\end{equation}
The first two estimates use $\ell(s)\ge\ell(j)+1$.
For completeness, subtract $\Bgt(j)$ from the first two
left sides and divide by $W$. The results are
\[
 10(\ell(s)-\ell(j))+6(\ell(w_i)-\ell(j))-8\ \ge 2,\qquad
 16(\ell(s)-\ell(j))-4\ \ge 12.
\]
In the third inequality the excess divided by $W$ is
$6(\ell(s)-\ell(t))\ge0$.
These inequalities allow a high position, even one created deep
inside a subdivision, to pay for each active branch left there.

\subsection{The two path operations}

Maintain a positive partial seed with labels in the two windows,
all multiples of four. For each pending active child of size $s$
at a high parent $P$, maintain $P\ge\Bgt(s)$. Choose distinct
multiples of four in $[M-W,M]$ for all children of the root.
There are enough since $W\ge4m+4$, and $M-W\ge\Bgt(m)$.
Whenever a pending active child of an assigned vertex exists,
choose one and use Lemma~\ref{lem:spine}.

\paragraph{High parent.}
Use residue zero, so the path consists of $6+6k$ new vertices.
For parent label $P$, use the word
\begin{equation}\label{eq:H}
     y,\quad P-y,\quad
     \underbrace{\cdots}_{6k},\quad
     C=P-2y,\quad u,\quad C-u,\quad C-2u .
\end{equation}
Choose low $y,u$ by the fresh-choice rule, first for the triple
at $P$ and then for the one at $C$. Before the indicated gap is
expanded, this is just two consecutive triples. The fixed high
values are at least $P-4W$. Use Lemma~\ref{lem:bridge} in the gap
with its inherited weights. The last inequality in \eqref{eq:pay}
gives the required input bound. The other two give the invariant for
all new active children. The last two vertices constitute a movable
pair under the low vertex of label $u$ and are quiet.

\paragraph{Low parent.}
Let the parent label be $\lambda$. Use residue one and a path of
$7+6k$ new vertices. We shall have a movable pair of high labels
$C,C-y$ under a low vertex of label $y$, with
$C\ge\Bgt(m)+5W$. This pair is chosen from a queue described below.
Assign the new path
\begin{equation}\label{eq:L}
  C-2t,\quad \underbrace{\cdots}_{6k},\quad C-t,\quad
  t,\quad C,\quad u,\quad C-u,\quad C-2u .
\end{equation}
Change the old pair to
\begin{equation}\label{eq:D}
             D,\ D-y,\qquad D=C-2t-\lambda .
\end{equation}
Ignoring the gap, the first four positions give exactly the change
in \eqref{eq:relay}. The last three are a triple at $C$.
To choose $t$, avoid the old labels on
$t,C-t,C-2t,D,D-y$. The high forms strictly decrease in the order
$C-t,C-2t,D,D-y$ and lose at most $4W$ from $C$. The old occurrence
of $C$ is transferred to the fourth fixed position. Choose $u$ for
the last triple after these choices. Fill the gap by
Lemma~\ref{lem:bridge} as before. All hypotheses in \eqref{eq:pay}
hold since $C\ge\Bgt(s)$. We obtain two movable pairs, the changed
one and the last two vertices in \eqref{eq:L}. Their first labels
are at least $C-3W$.

In both operations, every gap position belongs to the prescribed
tree. When the gap is filled, the forbidden set is contained in the
labels of the assigned vertices, the newly chosen fixed positions
and at most two displaced old labels. Consequently the cardinality
condition of Lemma~\ref{lem:bridge} holds. The root is always
excluded by positivity. Only a movable pair can change its old
labels, and its two vertices are quiet. Neither is the parent of
an active pending child.

\subsection{The queue and the span bound}

If there is any first operation, it has a high parent with label
at least $M-W$. Put the pair at the end of this first path in a
queue with index $1$. Further high-parent operations leave the
queue unchanged. With front index $i$, the indices present are
$i,i+1,\ldots,2i-1$. For a low-parent operation take the pair of
index $i$ and give the two output pairs indices $2i,2i+1$. Indeed, deleting $i$ from
$[i,2i-1]$ and appending $2i,2i+1$ gives the indices
$[i+1,2(i+1)-1]$. This makes $i+1$ the new front. The pairs are disjoint, and a path
operation cannot add children at any of their vertices, since
these are quiet and each such operation starts with an active
child. Their low parents stay fixed.

For a pair of index $j$, its first label is required to be at least
\[
          \cost(j)=A+\bigl(20\ell(m)+24-3\ell(j)\bigr)W .
\]
The initial first label is at least $M-5W\ge\cost(1)$.
Since $\ell(2i)=\ell(2i+1)=\ell(i)+1$, the loss of at most $3W$
on each output in \eqref{eq:L}--\eqref{eq:D} preserves the requirement.
There are $i$ disjoint pairs when the front is $i$, so $i\le m$.
Thus $20\ell(m)+24-3\ell(i)\ge17\ell(m)+24\ge16\ell(m)+21$.
In particular $\cost(i)\ge\Bgt(m)+5W$ whenever the front is used.
This justifies the assumed supply in every low-parent operation.

Each operation assigns more vertices. At the end every pending
child of an assigned vertex has height at most five. Thus all
remaining heights are at most six. The assigned labels are separated
multiples of four and are at least $4096d=4^6d$. Apply
Lemma~\ref{lem:short} with bounds $[d,M]$. This proves
Theorem~\ref{th:span}.
\qed

\subsection{Proof of Theorem~\ref{th:near}}

Prepare a core rooted at $u$ by reserving one leaf at each odd
site off $u$. If $o$ leaves are reserved, there are $b=n-1+o$
nonroot vertices in the core and $J=(L-o)/2$ pairs left off the
root. In particular
\[
            b\le m,\qquad b+2J=n-1+L .
\]
Apply Theorem~\ref{th:span} with $m,d$ from \eqref{eq:near}.
By Lemma~\ref{lem:pairs} all $J$ pairs can be assigned while avoiding
the $b$ seed values. Complete at zero with the unused labels.
Every old nonroot vertex retains its seed label, giving the
interval asserted in the theorem.
\qed

\pfref{\code{PathSeed.seven\_cover}, \code{PathSeed.weighted\_bridge},
\code{PathSeed.primary}, \code{logarithmic\_seed}, \code{prescribed\_zero}.}

\section{A growth obstruction for prescribed zero}\label{sec:growth}

The lower bound on the nonzero core labels in Theorem~\ref{th:near}
has a cost. In this section $M$ bounds only the old labels. Even a
large supply of new leaves at zero cannot remove this cost.

\begin{theorem}[Growth of the upper layers]\label{th:growth}
Suppose a graceful labeling $f$ of $H(\mathbf a)$ has $f(u)=0$ and
$d\le f(v)\le M$ for all $v\in V(H)\setminus\{u\}$, with $d>0$.
Put $L=L_u$, $r=\deg_H(u)$, and let $\Delta\ge0$ bound
the degrees in $H$ of all vertices other than $u$. For every
integer $k\ge0$ with $M<(k+2)d$,
\begin{equation}\label{eq:growth}
           n-1\ \le\ r\Delta^k+L\sum_{j=0}^{k}\Delta^j .
\end{equation}
\end{theorem}
\begin{proof}
A new leaf at $u$ realizes its own label, so it cannot realize the
label of an old nonroot vertex. Let $E$ be the set of differences
on the $L$ new edges away from $u$. Every positive old label outside
$E$ occurs on an old edge. If that edge meets $u$, its other endpoint
must be the vertex carrying this label. In every other case, if
$f(v)$ is the difference, the larger endpoint has label at least
$f(v)+d$.

Let $\Gamma_H(u)$ be the old neighbor set and define, for $i\ge0$,
\[
    X_i=\Gamma_H(u)\ \cup\
     \{v\in V(H)\setminus\{u\}: f(v)> M-(i+1)d\}.
\]
Then $|X_0|\le r+L$, since a difference larger than $M-d$ cannot
come from two positive old labels. Each label of $X_{i+1}$ outside
$E$ is realized by an old edge incident with $X_i$. For a neighbor
of $u$ we can take its edge to $u$. Otherwise the larger endpoint is
in the previous layer by the increase of at least $d$ just proved.
Distinct labels require distinct edges. Consequently
\begin{equation}\label{eq:incidence}
  |X_{i+1}|\le L+\sum_{w\in X_i}\deg_H(w)
                  \le L+\Delta |X_i| .
\end{equation}
Iterating gives the right side of \eqref{eq:growth} as an upper
bound on $|X_k|$. All $n-1$ positive old labels exceed $M-(k+1)d$.
\end{proof}

\begin{corollary}[Sharp order for a protected interval]\label{cor:lower}
Let $H$ be a path on $n\ge2$ vertices, with new leaves allowed only
at one endpoint $u$. Let $d>0$. Every graceful labeling $f$ with
$f(u)=0$ and all other old labels in $[d,M]$ satisfies
\[
                   M\ge d\bigl(1+\lceil\log_2(n-1)\rceil\bigr).
\]
For $d\ge400(n+3)$, the worst-case order $d\log(2n)$ in the
one-site version of Theorem~\ref{th:near} is therefore optimal up
to an absolute factor.
\end{corollary}
\begin{proof}
Since $n\ge2$, we have $M\ge d$. Take $r=1$, $\Delta=2$,
$L=0$ and $k=\floor{M/d}-1\ge0$ in
Theorem~\ref{th:growth}. The result is $n-1\le2^k$.
For the upper bound use $m=n-1$ in Theorem~\ref{th:near}.
\end{proof}

The same lower bound applies to a positive seed on the rooted path,
since any such seed can be completed by adding leaves at zero.
It concerns a prescribed gap below the old nonzero labels.
It gives no superlinear lower bound for ordinary unprotected
one-site extensions.

\pfref{\code{protected\_growth}, \code{logarithmic\_lower}.}

\blockpart{Linear positive span at a prescribed root}{part:positive}
\section{Scheduling the positive labeling}\label{sec:schedule}

We now prove Theorem~\ref{th:positive}.
In~\cite[Appendix~K]{Large}, unmatched labels and lengths are
resolved across paths. Here we schedule the choices by subtree size
and match the remaining children in columns.
Throughout this part $m$ is
the number of nonroot vertices and $m\ge1$. For $m=0$ the labeling
consists of the single zero. The height of a vertex is the maximum
number of edges in a descending path from it. Subtree sizes include
the vertex itself.

\subsection{What has to change}

In \eqref{eq:win} the cost of a low choice is of order $m$. Along a
chain of substitutions we may have to subtract an amount of this
order at each of $\ell(m)$ stages. The obstruction in
Section~\ref{sec:growth} explains why the common lower bound
on the low choices cannot simply be retained.

We will prepare a list of operations, called \emph{jobs}, specifying
which positions are low and which are high before choosing any
numbers. Each job has at most twelve new numbers. A job early in
the dependency order can have a small interval of choices, since
it needs to avoid relatively few old numbers. The important order
here is the order of choosing numbers, which can differ from the
order of constructing the list.

There is a second problem. A vertex with a small number may
have many short pending branches, too many to assign its children
in complementary pairs below its label. We will be allowed to
\emph{promote} the low choices of selected jobs of a single grade
to a distant interval. The choice of the grade is deferred until
we can count the pending pairs. They will be served by variants
of the cycles in \eqref{eq:cycle}. We prove that
\begin{enumerate}
\item the list of jobs, their dependencies and the low positions
are independent of the selection of jobs to promote,
\item for every such selection the numbers can be chosen with
linear span and with room for ten successive halvings, and
\item there is a selection that pays for the pending branches.
\end{enumerate}
In particular the decision about promotion will never require a
new count of the low positions.

\subsection{The primary positions}

The root has label zero. Declare its children primary and high,
with a separate initial job at each child. Later we declare
all new positions in the following paths primary. Relative to
Section~\ref{sec:near} we change the activation height to ten.
A vertex is now \emph{active} when it has height at least ten,
and \emph{quiet} when it has no active child. A position is called
low or high according to its role in the word. A promoted low
position still has the low role.

As long as a pending active child of a primary vertex exists,
choose such a child $v$ with largest subtree size $s$. Start a
path at $v$ and follow largest active children while possible.
The last active vertex has height exactly ten. Extend by $5$ to
$10$ more edges to achieve the prescribed residue of the number
of new positions modulo six. Thus an instruction requiring residue
$0$ has $6+6k$ positions and one requiring residue $4$ has
$10+6k$ positions, for some $k\ge0$. All new positions are
pending by ancestor closure, and the last two are quiet.
As in Lemma~\ref{lem:spine}, an omitted active child has size at
most $s/2$. In particular the successive starting sizes $s$ are
nonincreasing. Indeed the previous eligible children had sizes
at most $s$ and the newly eligible ones have sizes at most $s/2$.

Use the same positive position weights $w_i$ as in
Section~\ref{sec:near}. We call the job specifying the fixed
positions of a path its \emph{opening}. A gap of $6k$ positions
uses the recursive pattern in Lemma~\ref{lem:bridge}, splitting
by weight. Each nonempty gap contributes one job, for six positions
if $k=1$ and twelve if $k\ge2$, before dealing with its two
subgaps. Its endpoints are high, fixed in the same preceding job.
The low positions in a single substitution are the first and
last new positions of \eqref{eq:seven}. A double substitution
uses this rule both for the outer word and for the word in its
middle edge. Thus no numerical comparison enters the splitting
of gaps.

\lead{Opening at a high position.}
For the parent label $P$ use residue zero and the word
\begin{equation}\label{eq:highlinear}
 x,\quad P-x,\quad [6k],\quad P-2x,\quad
 y,\quad P-2x-y,\quad P-2x-2y .
\end{equation}
Here and below $[6k]$ denotes the gap, and the letters $x,y,z$
are low. The arithmetic is that of \eqref{eq:H}.
The final two labels form a movable pair under $y$.
Put the first such pair in a queue with index $1$.
Later high openings leave the queue unchanged.

\lead{Opening at a low position.}
Use residue four. Take the front pair $U,V$ with $V=U-b$,
under the fixed low parent $b$, and denote the label of the
parent of the new path by $\lambda$. For an unpromoted
$\lambda$ use
\begin{equation}\label{eq:linearshift}
\begin{aligned}
 &U-2x,\quad [6k],\quad U-x,\quad x,\quad U,\quad
 y,\quad U-y,\quad U-2y,\quad z,\\[-2pt]
 &\hspace{37mm} U-2y-z,\quad U-2y-2z .
\end{aligned}
\end{equation}
Replace $U,V$ at the two old positions by
$U-2x-\lambda,V-2x-\lambda$.
The first four fixed positions are the transfer
\eqref{eq:relay} with $C=U$ and $t=x$. The next six are two
triples. To check the transfer directly, the old edges used to
give $V,b$. The new values on these edges are $V-2x-\lambda,b$.
The four added lengths are $U-2x-\lambda,x,U-2x,U-x$.
On the label side $U$ is moved, $V$ is removed, and exactly
the other five displayed new numbers are added. Only the two
edges at the old pair change.

If $\lambda$ is promoted we cannot afford to subtract it from
a pair every time it has an active child. Instead keep both old
labels and put
\[
  A=(\lambda+2x+y+z)/2,\qquad X=A-2x-y-z,\quad Y'=A-x-y-z .
\]
Use the following word with the same gap and the same low positions.
\begin{equation}\label{eq:linearturn}
 X,\quad [6k],\quad Y',\quad x,\quad A,\quad y,\quad A-x,\quad
 A-x-y,\quad z,\quad A-y,\quad A-y-z .
\end{equation}
Before expanding the gap its differences from $\lambda$ onwards
are
\[
     A,\ x,\ X,\ A-x,\ A-y,\ A-x-y,\ y,\ Y',\ A-y-z,\ z.
\]
For example $\lambda-X=A$, $Y'-x=X$ and $A-x-y-z=Y'$.
The signs used in this computation follow from the ranges proved
in Section~\ref{sec:numbers}. Both this word and
\eqref{eq:linearshift} end with a movable pair under $z$.
In either case give the retained or modified old pair index $2i$
and the new one index $2i+1$ when the front index was $i$.

The first opening, if any, must be at a high position. The queue
therefore exists whenever needed and its indices before a low
opening are $i,\ldots,2i-1$ as before. The last two positions of
any opening are quiet. No subsequent opening adds a child at
either of them, so their transfer changes no additional edges.
Their low parent cannot itself be moved, since the only positions
ever moved are high. The gap substitutions preserve the difference
of the edge they replace. These verifications prove the multiset
identity whenever the numerical choices can be made. They also
show why both versions of the low opening can be specified in a
single list. At termination every remaining branch below the
primary set has height at most ten measured from its primary
parent.

\subsection{Two kinds of dependency}\label{sec:grades}

There is a forest of ordinary dependencies. An opening depends on
the job which created its parent position. A gap job depends on
the job giving its two endpoints. These are ordinary dependencies
even when the parent is low. The two endpoints can always be read
from one job, since we left both variable gaps on edges between
positions of the double substitution. Queue pairs are read by a
separate dependency. Each time a pair is retained it is recorded
as an output of that operation, even if its values do not change.

Assign a mass and an integer level $h$ to each job as follows.
For a gap the parameter $s$ is the starting size of the path
containing the gap and $t$ is the total position weight of the gap.
\[
\begin{array}{@{}lcl@{}}
 \toprule
 \text{job}&\text{mass}&h\\
 \midrule
 \text{child of the root with subtree size }s&s&3\ell(s)+2\\
 \text{opening of a path of size }s&s&3\ell(s)+1\\
 \text{gap of weight }t\text{ with }\ell(t)=\ell(s)&t&3\ell(t)\\
 \text{other gap of weight }t&t&3\ell(t)+2\\
 \bottomrule
\end{array}
\]
\begin{lemma}\label{lem:ordinaryjobs}
Levels strictly decrease along ordinary dependencies, going from
an input job to a job using that input. The number of jobs at
level $h$ is at most $\floor{m/2^{\floor{h/3}}}$.
\end{lemma}
\begin{proof}
An opening below a root child has starting size no greater than
that child's size. Any first gap has weight $t\le s$, so its
level is at most $3\ell(s)$, and a subgap has at most half the
weight of its parent gap. For an opening from a fixed position
of an earlier path, the new starting size $j$ has $2j\le s$.
If the fixed position was in a gap of weight $t$, we also have
$j\le t$. When $\ell(t)=\ell(s)$ the bound
$3\ell(j)+1\le3\ell(s)-2$ suffices. Otherwise
$3\ell(j)+1\le3\ell(t)+1<3\ell(t)+2$. This accounts for every
ordinary dependency.

Associate with each job the actual vertex set counted by its
mass. At an initial job or opening this is the entire starting
subtree. For a gap it consists of the interior positions and
all their off-path subtrees. The sets of the ordinary children
of a job are disjoint subsets of its own set. To see this, a
child gap takes its whole interval with the subtrees there.
An opening that is an immediate child of the job must start
off a \emph{fixed} position of the job, hence outside those
intervals. The sets for two such openings start in different
child subtrees. The initial subtrees are disjoint as well.
Jobs at the same level cannot be ordinary ancestors of one
another, so the sum of their masses is at most $m$. Each
mass is at least $2^{\floor{h/3}}$ by the table.
\end{proof}

Give the first high opening ticket $1$ and give the low opening
using pair $i$ ticket $2i$. Every other job has ticket zero.
Positive tickets occur in strictly increasing order and are at
most $2m$ since there are $i$ disjoint pairs at front index $i$.
For a low opening the job recording its input pair is the first
high opening if $i=1$, and the low opening at front
$\floor{i/2}$ otherwise. Its positive ticket is at most half the
current one. Its level is no smaller, by the nonincrease of
starting sizes. This last comparison need not be strict.

Put
\[
 e(0)=0,\qquad e(t)=\ell(m)+2-\ell(t)\quad(1\le t\le2m).
\]
For job $J$ let $\beta(J)$ be the maximum of $e(t)$ over tickets
of its ordinary descendants, including its own ticket. Define
its grade $g(J)=h(J)+\beta(J)$.
Along an ordinary dependency $\beta$ cannot increase, so the
grade strictly decreases. At a positive-ticket job the maximum
is attained by its own ticket, since its descendants are later
in the original list. A doubling of the ticket decreases $e$
by one. Thus the grade strictly decreases along every queue
dependency as well.

\begin{lemma}[Size of a grade tail]\label{lem:few}
For $g\ge0$ put
\[
        b_g=2^{\floor{g/32}},\qquad R_g=\floor{m/b_g^2}.
\]
There are at most $18R_g$ jobs of grade at least $g$.
\end{lemma}
\begin{proof}
Let $k=\floor{g/32}$. By Lemma~\ref{lem:ordinaryjobs} the
number with level at least $12k$ is bounded by
\[
 3\sum_{j\ge4k}\floor{m/2^j}
 \ \le\ 6\floor{m/2^{4k}}
 \ \le\ 6R_g .
\]
The first inequality on the sum uses
$\floor{m/2^{4k+r}}\le2^{-r}\floor{m/2^{4k}}$.
When $k=0$ this already counts everything.

A remaining job of grade at least $g$ has level below $12k$
and $\beta\ge20k$. Choose an ordinary descendant witnessing that
maximum. Its ticket $t$ is positive and satisfies
$\ell(t)+1+3k\le\ell(m)$ since $k\ge1$. It follows that
$t\,2^{3k}\le2^{\ell(m)}\le m$. Record the pair formed by the
level of the original job and $t$. This is injective. The ticket
identifies the witnessing job, and its ordinary ancestral path
contains at most one vertex of a given level. The remaining count
is at most
\[
  12k\floor{m/2^{3k}}\le 12R_g,
\]
where $k\le 2^k$. Adding both bounds proves the claim.
\end{proof}

\begin{example}
At front index $3$ the live queue is $3,4,5$.
The new pairs have indices $6,7$. The job supplying pair $3$
has ticket $2$, and the job using it has ticket $6$.
The two opening levels could agree. Their positive tickets
still give different grades. A gap job containing an ancestor
of that later opening also inherits its urgency. This is why
the maximum defining $\beta$ is taken over descendants.
\end{example}
\pfref{\code{Linear.run\_paths}, \code{Linear.Part.wrap},
\code{Linear.first\_grade}, \code{Linear.extra\_grade},
\code{Linear.Loaded.few} and \code{Linear.template}.}

\section{Choosing the primary labels}\label{sec:numbers}

\subsection{The precise freedom to promote}

Fix an integer grade $k\ge0$. Select any subset of the jobs of
grade $k$ and give the selected jobs distinct indices $j\in[1,m]$.
An unselected job has index $j=0$. The indices can have gaps.
A selected job is said to be promoted. A low position is promoted
exactly when its job is promoted. This includes the low choices in a
gap, independently of the jobs at the two endpoints.

Use the scales of Lemma~\ref{lem:few}, and define
\begin{equation}\label{eq:scales}
 \begin{aligned}
 T&=10^{100}m, &Y&=10^{60}m,\\
 D_g&=10^{32}R_g, &
 B_g&=10^{34}(64-(g\bmod32))R_g .
 \end{aligned}
\end{equation}
The $B_g$ bound accumulated decreases in high numbers. If a
job has grade $g$, then $R_g\ge1$ by Lemma~\ref{lem:few}.
The inequalities used in choosing numbers are
\begin{equation}\label{eq:budgetdec}
   B_g\le10^{36}m,\qquad B_{g+1}+100D_g\le B_g,
   \qquad D_{g+1}\le D_g .
\end{equation}
Indeed $R_g$ is nonincreasing. Within a block of $32$ grades
the coefficient of $10^{34}R_g$ drops by one each time.
At its last grade the coefficient is $33$ and
$64R_{g+1}\le16R_g$, since $R_{g+1}=\floor{R_g/4}$.
In particular, for $g'>g$ we have $B_{g'}+100D_g\le B_g$.
The scales also give two useful summations
\begin{equation}\label{eq:sumscales}
  \sum_{i\ge g}R_i\le64R_g,\qquad
  \sum_{g\ge0}10^5 b_g R_g \le 6\,400\,000m .
\end{equation}
For the first bound, group the terms starting at $g$ into
successive groups of $32$. In group $j$, beginning with $j=0$,
each term is at most $R_{g+32j}=\floor{R_g/4^j}$. Thus the sum
is at most $32R_g(1-1/4)^{-1}<64R_g$ if $R_g>0$, and vanishes
otherwise. For the second, the block with $\floor{g/32}=j$ has contribution
at most $32\cdot10^5m/2^j$, and the geometric sum is $2$.

\begin{lemma}[Simultaneous choice]\label{lem:pricing}
For every selection just described the primary positions have a
positive consistent labeling with the following properties.
\begin{enumerate}[label=\textnormal{(\roman*)}]
\item Every label is at most $T$. For distinct nonroot vertices
the ratio of their labels in either order is never an integer in $[1,1024]$.
\item At an unpromoted low position of grade $g$ the label is even
and lies in $[D_g,2D_g]$. A promoted low position of index $j$
has an even label in $[Y,Y+2\cdot10^{11}j]$.
\item All high labels are at least $Y/3$.
\end{enumerate}
\end{lemma}

\subsection{Ranges of the high labels}

To prove the lemma, evaluate jobs in order of decreasing grade.
At a given grade evaluate promoted jobs first, in order of increasing
index, and the others in any order. By the two strict decreases
proved in Section~\ref{sec:grades}, all inputs will already be known.
The evaluation determines the parameters of every operation.
The operations themselves may then be applied in their original
order to verify the labeling identities.

For a job at grade $g$ and index $j$ put
\[
 (S,Q)=
 \begin{cases}
 (D_g,10^{10}R_g)&j=0,\\
 (Y,10^{10}j)&j>0 .
 \end{cases}
\]
Choose each low variable in $[S,S+20Q]$, always even. This interval
is contained in $[S,6S/5]$ by the definitions. A child of the
root is assigned $T-x$ for one such choice $x$. An unpromoted
low parent $\lambda$ used at grade $g$ has
$\lambda\le2D_g$, since the job that created it has greater grade.
For a promoted parent we have $g<k$ and
$Y\le\lambda\le Y+10^{28}m$.

We keep the following invariant for the high values output by
the job, including any queue entries returned to the queue.
\begin{equation}\label{eq:zones}
 \begin{array}{ll}
  g>k: & T-B_g\le H\le T,\\[2pt]
  g\le k: & T-B_g-20Y\le H\le T
             \quad\text{or}\quad
             |H-Y/2|\le B_g+10^{28}m .
 \end{array}
\end{equation}
Both intervals guarantee $H\ge Y/3$. To justify the invariant,
assume it holds at all prerequisites.

\lead{Ordinary decreases.}
If the job is unpromoted, each high output except those in
\eqref{eq:linearturn} is an old high input, or $T$, decreased
by at most $50D_g$. In \eqref{eq:highlinear} the maximum
decrease is $2x+2y$. In \eqref{eq:linearshift} the two old
entries lose $2x+\lambda$, and the other high values lose at
most $\max(2x,2y+2z)$ from $U$. In a double substitution the
loss from one endpoint is a sum of at most four low variables.
These bounds are all below $50D_g$. By \eqref{eq:budgetdec}
the interval for the corresponding input has at least $100D_g$
of new room below it. This also covers a carried value that
does not decrease.

\lead{An opening below a promoted low label.}
The job using \eqref{eq:linearturn} is unpromoted, since $g<k$.
The integer $A=(\lambda+2x+y+z)/2$ exists by evenness.
All seven high values lie between
$(\lambda-2x-y-z)/2$ and $(\lambda+2x+y+z)/2$.
As $2x+y+z\le 8D_g$, their distances to $Y/2$ are at most
$10^{28}m/2+4D_g$, as required by \eqref{eq:zones}.
The two old queue entries are unchanged. This verifies the signs
in the difference calculation of \eqref{eq:linearturn}, since
$\lambda>X$ and every high entry exceeds each of $x,y,z$.

\lead{The promoted job itself.}
All its inputs have grade above $k$. Its high inputs are between
$T-10^{36}m$ and $T$, and any low input is at most $2D_k$.
In particular a low opening here uses \eqref{eq:linearshift}.
Every \emph{newly issued} high value, meaning a value other
than one carried unchanged, subtracts at least $Y$ and at most
$10Y$ from a high input or from $T$. This follows from the same
lists of decreases, now with each low variable between $Y$ and
$6Y/5$. Thus all newly issued high values belong to
\begin{equation}\label{eq:raisedhigh}
                 [T-20Y,T-Y] .
\end{equation}
A carried value also satisfies \eqref{eq:zones}. This completes
the range induction. The inequalities leave all relevant high
inputs larger than $1024$ times the new low variables. In the
promoted job this uses the interval near $T$ for the inputs.
In all other jobs it uses $Y/3>2048\cdot10^{32}m$.

\subsection{A finite list of affine exclusions}

The word identities require distinct values. We verify that the
trial interval supplies this and the stronger separation in
Lemma~\ref{lem:pricing}. We forbid all previously issued numbers,
even if an operation later removes one from the tree.
A number carried to a new position is never issued a second time.

For $t=1,\ldots,Q$ use the low variables $S+c_i t$, in their
order in the following table. In a double substitution choose
the two variables of the outer word first in this list, followed
by the two variables of the inner word. The right column gives
the slopes in $t$ of all newly issued high numbers. Repetitions
of slopes are included.
\begin{center}
\small
\begin{tabular}{@{}lll@{}}
\toprule
Job & $c_i$ & Slopes of high numbers\\
\midrule
Child of the root & $2$ & $-2$\\
High opening & $2,4$ & $-2,-4,-8,-12$\\
Low opening \eqref{eq:linearshift} & $2,6,14$
 & $-4,-4,-4,-2,-6,-12,-26,-40$\\
Low opening \eqref{eq:linearturn} & $2,4,10$
 & $-9,-7,9,7,3,5,-5$\\
One substitution & $2,4$ & $-4,-6,-6,-2$\\
Double substitution & $2,4,8,16$
 & $-4,-6,-22,-30,-30,-14,-6,-2$\\
\bottomrule
\end{tabular}
\end{center}
All slopes are nonzero. To derive the third row, the shifted
old entries and the new $U-2x$ have slope $-4$. The other
five moving high entries are $U-x,U-y,U-2y,U-2y-z,U-2y-2z$.
The three parallel forms are distinct by $U>V$ and
$\lambda>0$. In \eqref{eq:linearturn}, the slope of $A$ is
$(2\cdot2+4+10)/2=9$, giving the fourth row by subtraction.
Parallel forms in the gap rows have different endpoint constants
$U,V$. This checks that an equality between two new entries
eliminates at most one trial.

Here it suffices to check equality between the new entries of
a single job. Its low entries belong to an interval of ratio at
most $6/5$. Its newly issued high entries are either all near
$T$ or all near $Y/2$, again with ratio less than two by
\eqref{eq:zones}. Indeed a gap has both endpoints from one
preceding word, a high opening has just one high input, and the
two entries of each movable pair come from a common interval.
A transfer changes the two entries together. An unchanged pair
in \eqref{eq:linearturn} is excluded from the new entries.
The low and high ranges within the job are separated by a
factor exceeding $1024$.

For a previously issued value $z$ and one of the at most twelve
new affine functions $F(t)$, the equalities
$F(t)=qz$ and $qF(t)=z$, $1\le q\le1024$, exclude at most
$2048$ trials. With $Z$ the set of old values to be checked, the
bad trials number at most
\[
                   12(2048|Z|+12).
\]
At an ordinary job there are at most $18R_g$ earlier jobs by
Lemma~\ref{lem:few}, so $|Z|\le216R_g$. Then
$12(2048\cdot216R_g+12)<10^{10}R_g=Q$.

For a promoted job of index $j$, only earlier promotions need
to be checked. In fact any greater-grade value is at most
$2\cdot10^{32}m$ or between $T-10^{36}m$ and $T$.
The promoted low interval lies above $1024$ times the small
range and below $1/1024$ times the large range. The high
interval \eqref{eq:raisedhigh} is disjoint from the latter
range and the union has ratio less than two. Thus
$|Z|\le12(j-1)$ suffices and
$12(2048\cdot12(j-1)+12)<10^{10}j=Q$. This is the reason for
doing the promoted jobs first within a grade.

Choose a surviving trial each time. A transfer removes the
old pair before putting the carried entry back on the new
path. All other new values avoid every previously issued one.
Reading the resulting words in the original construction order
now gives distinct labels and all the identities of
Section~\ref{sec:schedule}. The final values on the primary
set inherit the global separation. This proves
Lemma~\ref{lem:pricing}.
\qed
\pfref{See \code{Linear.Paint}, \code{Linear.trial},
\code{Linear.draw\_double}, \code{Linear.queue\_step},
\code{Linear.turn\_spectrum} and \code{Linear.evaluate\_all}.}

\section{Matching the first pending layer}\label{sec:terminal}

The choices in the previous section were uniform in the selected
jobs. We now choose those jobs. All sets of vertices defined before
the choice depend only on the tree and the list of jobs.

\subsection{Halving chains and pair counts}

At each primary position with an odd number of pending children
choose one such child. At the chosen child repeat the rule, and
continue until the child count is even. Each primary position has
at most one such chain, of length at most ten. Let $B$ consist
of all primary positions and all vertices of these chains, with
the root understood to be included. A vertex of $B$ other than
the root has a primary origin $v$ and a chain depth $i\in[0,10]$,
with $i=0$ at the primary vertex itself. At every member of $B$
the number of children still pending is even. At the root it is zero.

For any choice from Lemma~\ref{lem:pricing}, write $F(v)$ for the
primary label and set
\[
         c_i=64\cdot 2^{10-i},\qquad
         f(w)=c_i F(v)
        \quad\text{at depth }i\text{ with origin }v .
\]
Set $f(\text{root})=0$. The primary spectrum has been multiplied
by $c_0$. Each subsequent halving adds one label which is also its
edge length. If two labels coincide, cancel the smaller of their
factors $c_i$. This gives an integer ratio $2^j$ with $0\le j\le10$
between the two primary labels. By Lemma~\ref{lem:pricing} the
origins agree, and positivity then forces the depths to agree.
The chain has at most one vertex at each depth. Thus $f$ is a
positive seed on $B$, in multiples of $64$, with maximum at most
$65536T\le10^{106}m$.

A request in this section means a \emph{pair} of pending children
of a member of $B$. Two such requests at the same vertex remain
distinguishable. Associate with the request the job, grade and
low or high role of the primary origin of its parent. Before
promotion, let $k_g$ be the number of requests with low role at
grade $g$, and put $K=\max_g k_g$. If $K=0$, use no promotions
and pass directly to the large pairs below.

When $K>0$ choose a maximizing grade $k$. At least $K/11$ of
its low requests have the same depth $i$, by the eleven possible
depths. List all of these in any order as $a_1,\ldots,a_q$.
Promote the jobs represented in this list. The index of a job is
the first position where it occurs, starting at $1$. It is at
most $q\le m$, and distinct jobs receive distinct indices.
Apply Lemma~\ref{lem:pricing} with these data, and carry out the
halvings. Put $H_0=c_iY$ and write $H_j$ for the label of the
parent for $a_j$. Its job index is at most $j$, so
\begin{equation}\label{eq:carrierband}
  Y\le H_0\le10^{106}m,\qquad
  H_0\le H_j\le H_0+10^{18}j .
\end{equation}
Indeed $65536\cdot2\cdot10^{11}<10^{18}$. These $q$ pairs
are available as the distinguished pair at the start and finish
of a reflected column, called its \emph{carrier pair}.

All high-role requests and all promoted requests now have
parent labels at least $Y$, since $c_i\ge64$ and the high
labels before multiplication are at least $Y/3$.
For the remaining low requests at grade $g$ the parent labels
$p$ satisfy
\begin{equation}\label{eq:lowband}
     d_g=10^{32}R_g\ \le p\le 10^{38}R_g,\qquad p\equiv0\pmod{64}.
\end{equation}
For the upper bound use $p\le65536\cdot2D_g$.
Let $w_g$ be the number of these remaining requests. We have
$w_g\le k_g\le K$ and $\sum w_g\le m$. Promotion might remove
additional requests from these counts, since it affects every
low position of a selected job.

\subsection{Interlacing the columns}

We use the cycle in \eqref{eq:cycle} with a separate carrier
height for each column. A column is now a list of positive numbers
$p_1,\ldots,p_t$ with repetitions allowed. Its offsets are
$0,p_1,p_1+p_2,\ldots,\sum p_i$. For start $x$ and carrier
height $H$ the slots in the column are precisely
\begin{equation}\label{eq:offsetcol}
     x+u,\qquad H-x-u\qquad(u\text{ an offset}).
\end{equation}
If $x>0$ and $2(x+\sum p_i)<H$ all these slots are distinct.
The two children in the carrier pair and the two in each listed
request use these slots on both sides of the matching, by
the arrow calculation in \eqref{eq:cycle}.

\begin{lemma}[An ordered array of columns]\label{lem:array}
Sort a multiset of entries at least $d>0$ in nondecreasing order
and write it into $r\ge1$ columns row by row, from left to right.
The last row may be incomplete. For an earlier column with offset
$u$ and a later column with offset $v$ one has
\[
                         u\le v\quad\text{or}\quad u\ge v+d .
\]
Give the columns strictly increasing starts with total spread
at most $d/4$, and nonincreasing carrier heights with total
spread at most $d/4$. Suppose the largest direct slot in all
columns is less than half the smallest carrier height. Then all
the sets \eqref{eq:offsetcol} are disjoint.
\end{lemma}
\begin{proof}
Let the offsets use the first $i,j$ entries respectively. If
$i\le j$, compare in the same rows. If $i>j$, the first entry
on the left is at least $d$, and each of its next $j$ entries
dominates the entry in the preceding row on the right. This
also handles zero offsets and a partial last row.

Write $x<y$ for the starts and $H\ge J$ for the heights.
Equality of two direct slots would give $u-v=y-x\in(0,d)$.
Equality of two reflected slots would give
$u-v=(H-J)+(y-x)\in(0,d)$ as well. Both are excluded. A direct
and a reflected slot are on opposite sides of half the smallest
height, proving the assertion.
\end{proof}

For example, sorting $8,8,11,14,19$ into two columns gives
lists $(8,11,19)$ and $(8,14)$. Their offsets are
$(0,8,19,38)$ and $(0,8,22)$. Two offsets may coincide.
The strict displacement of the starts removes those ties.
The jump of at least eight in the other direction prevents
the displacement from creating a collision.

\subsection{Allocating carrier pairs and intervals}

Set $b_g$ as in Lemma~\ref{lem:few} and put
\[
        h_g=10^5 b_g,\qquad
        r_g=\min\{R_g,\floor{w_g/h_g}\}.
\]
Use only grades with $w_g>0$, for which $R_g\ge1$.
We will use $r_g$ columns at grade $g$ if $r_g>0$. All
grades with $r_g=0$ will share a single additional column.
Reserve $a_1$ for this last column even if it ends up empty.
There are enough pairs, because
\begin{equation}\label{eq:quota}
 \sum_g r_g
 \le\sum_g\floor{K/(10^5 b_g)}
 \le64\floor{K/10^5}<q .
\end{equation}
For the middle inequality sum over blocks of $32$ consecutive
grades and bound the floor in block $j$ by
$2^{-j}\floor{K/10^5}$. For the last use $K\le11q$ and
$64\cdot11<10^5$.

After reserving $a_1$, assign the pairs in order of the list
to grades in \emph{decreasing} order, skipping those with
$r_g=0$. Through grade $g$ the last assigned index is at most
\[
              1+\sum_{t\ge g}r_t\le1+64R_g
\]
by \eqref{eq:sumscales}. For each of the $r_g$ carriers at this
grade its height satisfies
\[
                  0\le H-H_0\le10^{18}(1+64R_g)\le d_g/8.
\]
This much smaller spread for grades with small $R_g$ is the
point of indexing promotions by first occurrence.

For $r_g>0$ write the $w_g$ parent labels in an array of $r_g$
columns as in Lemma~\ref{lem:array}. Put the chosen carriers
in nonincreasing order of height across this array. The number
of entries in each column is at most
\[
              2h_g+1+\floor{w_g/R_g}.
\]
When $r_g=R_g$ the ceiling of $w_g/R_g$ suffices. Otherwise
$r_g=\floor{w_g/h_g}\ge1$ and $w_g<h_g(r_g+1)\le2h_g r_g$.
It follows from \eqref{eq:lowband} that every column sum is bounded by
\begin{align}
 10^{38}R_g(2h_g+1+\floor{w_g/R_g})
 &\le 10^{38}(3h_gR_g+w_g)\notag\\
 &\le10^{39}(h_gR_g+w_g).\label{eq:columnmass}
\end{align}

Allocate disjoint consecutive half-open intervals $[B,B+E_g)$
starting at $10^{46}m$, with
\[
                 E_g=10^{40}(h_gR_g+w_g).
\]
Their last endpoint is at most
$10^{46}m+10^{40}(6\,400\,000m+m)\le10^{48}m$
by \eqref{eq:sumscales}. This is below $H_0/2$.
Use starts $B+d_g+4+8j$ for $0\le j<r_g$.
Their spread is at most $8R_g<d_g/4$.
The direct slots all lie in their allocated interval, since
\[
   d_g+4+8r_g+10^{39}(h_gR_g+w_g)<E_g .
\]
For a reflected slot $z=H-x-u$, the coordinate $H_0-z$
equals $x+u-(H-H_0)$, which is in the same interval because
$x\ge B+d_g$ and $0\le H-H_0\le d_g/8$. Distinct grades
therefore do not interfere. Lemma~\ref{lem:array} proves disjointness
within each grade.

It remains to pay for the grades with $r_g=0$. Their combined
sum of parent labels is at most
\[
  \sum_{g:r_g=0}10^{38}w_g R_g
       \le 10^{38}\sum_g h_g R_g \le10^{45}m ,
\]
since $w_g<h_g$ on these grades. Use one column with height $H_1$
and start $10^{42}m+10^{19}+4$. Its direct slots, and $H_0-z$ for
its reflected slots $z$, belong to $[10^{42}m,10^{46}m)$, by
$0\le H_1-H_0\le10^{18}$. This interval precedes all the others.

\subsection{Completing the seed}

The first interval starts at a multiple of eight and every
$E_g$ is a multiple of eight. So are $d_g$, the offsets, and
the carrier heights. Both kinds of column start are $4$ modulo
$8$, and taking the reflection preserves this residue. Thus
every slot used by the columns is $4$ modulo $8$. Every such slot lies
between $10^{20}m$ and $10^{106}m$ by the interval bounds.
The only remaining pairs have parent label $P\ge Y$, including
any unused carriers. When $K=0$ all pairs have this property,
and we start here. For each such pair consider
\[
    x=10^{20}m+4+8t,\qquad P-x,\qquad 0\le t\le2m .
\]
All $2m+1$ choices give disjoint pairs of slots since $x<P/2$.
The two slots of each are $4$ modulo $8$, at least $10^{20}m$
and at most $10^{106}m$. At most $2m$ slots have been used in
earlier pairs. No old multiple of $64$ is a candidate. Thus a
disjoint choice exists. Use the direct pair identity.

Assign the resulting labels to the actual pending children,
respecting the request counts at each parent. They extend the
seed since each column or direct pair uses the same slots as
labels and as lengths. Every member of $B$ now has no pending
child. For a newly labeled vertex $x$ the possible reserved
halves and quarters are integers. More precisely, its label is
$4$ modulo $8$, its half is $2$ modulo $4$ and its quarter is
odd. Neither can already have been used. Its pending height
is at most ten, and
\[
          4^{10}\,2000m\le10^{20}m,\qquad 2000m\ge400(m+4).
\]
Use Lemma~\ref{lem:short} on the remaining branches with lower
bound $2000m$ and upper bound $10^{106}m$. Vertices already
finished need no lower bound for this step, since the proof
uses a lower bound only at parents with pending children.
This proves Theorem~\ref{th:positive} and completes the case of
Corollary~\ref{cor:dominant}.
\qed
\pfref{\code{Linear.Chains.lifted}, \code{Boost.weave},
\code{Linear.box\_table}, \code{Linear.one\_grade},
\code{Linear.mixed}, \code{Linear.pay\_layer}, \code{Linear.realize},
\code{linear\_seed}, \code{linear\_zero}.}

\blockpart{Preparing the dispersed case}{part:prep}
\section{Turning dispersed demands into a smaller tree problem}\label{sec:selection}

We begin the proof of Theorem~\ref{th:dispersed}. The difficulty
is to use many medium-sized supplies when the number of sites is
itself small compared with the old tree. A construction spending
a fixed multiple of the old order at each of several sites is
then unavailable. We first select the sites. Only the subtree
connecting them will have to carry a particular pattern of labels,
and most of each long unbranched part of that subtree can be
removed temporarily. Compare the chain compression
in~\cite[Appendices L and P]{Large}. Here we also protect the
first two ancestor steps of each retained site and record
the parity contribution of every omitted vertex before labeling.

\subsection{Selecting by count and by weight}

A weight in this part is a number of single leaves. We no longer
use pairs as the unit of demand. Write $w(A)=\sum_{x\in A}w(x)$
when $w$ is a weight function. We use a selection lemma in which
the order of the quantifiers matters. The sites discarded during
selection are charged to the ordinary vertices to be labeled.

\begin{lemma}\label{lem:classes}
Let $F$ be colored with at most $r$ colors, let its weights be
nonnegative integers, and let $B_0\ge1$. If
\[
                     w(F)\ge(10^{321})^r B_0 ,
\]
there are sets $\varnothing\ne C\subseteq T\subseteq F$ such that
$C$ is monochromatic,
\[
  |T|\le r|C|,\qquad
  w(C)\ge10^{320}\bigl(B_0+w(F\setminus T)\bigr).
\]
\end{lemma}
\begin{proof}
Induct on $r$. When $r=0$ the hypothesis is impossible. Otherwise
$F$ is nonempty. Take a largest color class $A$ by cardinality.
If $w(A)\ge10^{320}B_0$, use $T=F$, $C=A$.
If not, set $b=w(A)$, $t=(10^{321})^{r-1}$. Then
$B_0+2b\le10^{321}B_0$, so
\[
   t(B_0+b)\le w(F)-tb\le w(F)-b=w(F\setminus A).
\]
Apply induction to $F\setminus A$ with $B_0+b$ and $r-1$ colors.
The returned $T$ satisfies $|T|\le(r-1)|C|\le r|C|$ and
$b+w((F\setminus A)\setminus T)=w(F\setminus T)$.
\end{proof}

\begin{lemma}[Prepared data]\label{lem:prep}
Under the hypotheses of Theorem~\ref{th:dispersed}, some of the
new leaves can be included in a rooted tree $U$ containing $H$.
The remaining weights $w(v)$ on $U$ and two sets of sites $S,C$
have the following properties. Put $B=|U|$ and $m=|C|$.
\begin{enumerate}[label=\textnormal{(\alph*)}]
\item The root is $o\in S$, $C\subseteq S\setminus\{o\}$ and
$|S|\le10m$. All weights are even, vanish off $S$, and
$B+w(U)=N+1$.
\item For $v\in C$ one has $10^{82}\le w(v)\le5000B$ and
$w(C)\ge10^{320} B$.
\item All vertices in $C$ have the same bipartite color.
No vertex of $C$ is the grandparent of another vertex of $C$.
\end{enumerate}
In particular $m\ge10^{70}$.
\end{lemma}
\begin{proof}
Root $H$ at $o$. Give each vertex of $H$ the color of its depth
modulo four. Equal colors give both properties in (c). First
include one leaf at every vertex with odd demand and call the
remaining weights $w_0$. Put
\[
  F=\{v\ne o:w_0(v)\ge10^{82}\},\qquad B_0=10^{83}n .
\]
The number of original vertices plus the number of leaves
already included and all leaves remaining at nonroot sites outside
$F$ is at most $(2+10^{82})n\le B_0$. Also
\[
 w_0(F)\ge 10^{1380}n-n-10^{82}n
       \ge 10^{1367}n=(10^{321})^4 B_0.
\]
Use Lemma~\ref{lem:classes} to get $C,T$. Keep only demands
on $S=T\cup\{o\}$ and include all other leaves in $U$.
Inclusion of a pendant vertex preserves the depths of all old
vertices. Now $B\le B_0+w_0(F\setminus T)$ and
$w(C)=w_0(C)\ge10^{320} B$. Since $C$ is nonempty,
$|S|\le4m+1\le10m$. The upper bound on each $w(v)$ in $C$
follows from $5000n\le5000B$. Finally
$5000mB\ge10^{320}B$, which gives the stated lower bound on $m$.
\end{proof}

The four-color step in the formalization is a bipartition for
the parent map and a second one for the grandparent map on the
edges where it is defined. Depth modulo four is a concrete choice
of the two bits. We write $\chi=1$ on the bipartite class of $C$.

\subsection{A compressed tree with controlled ends}\label{sec:skeleton}

Write $p$ for the parent map, with $p(o)=o$. For a rooted set
closed under $p$, count the root as its own child in the following
counting argument only. An actual path or edge never includes
this extra loop. Say that $x$ is \emph{protected relative to $S$}
if
\[
         x\in S,\quad p(x)\in S,\quad
         x\in p(S),\quad\text{or}\quad x\in p^2(S).
\]
Thus the protection is local, even if a site lies inside a long
path of the original tree.

\begin{lemma}[Compression]\label{lem:skeleton}
There is a rooted tree on $R$ with parent map $q$ such that
$S\subseteq R\subseteq U$ and $|R|\le360|S|$.
Each edge $q(v)v$ represents a downward path in $U$ with
$6k_v$ interior vertices, $k_v\ge0$. Distinct paths have disjoint
interiors outside $R$, and their union with $R$ is a rooted subtree
$J$ of $U$. In addition the following hold.
\begin{enumerate}[label=\textnormal{(\roman*)}]
\item The bipartition is preserved. At every $v\in S$ we have
$q(v)=p(v)$ and $q^2(v)=p^2(v)$.
\item The endpoints of every edge with $k_v>0$ are unprotected
relative to $S$ for the compressed tree.
\item At each vertex of $R$, the children outside $J$ are even
in number, or each of them has a descending path of length two
outside $J$ starting there.
\end{enumerate}
\end{lemma}
\begin{proof}
Let $H_0$ be the union of the paths from $o$ to $S$. Every
vertex in $H_0\setminus S$ has at least one child in $H_0$.
Let $c(x)$ count children in $H_0$, using the loop convention
for this paragraph. We have $\sum_{H_0} c(x)=|H_0|$.
Consequently
\[
 \sum_{c(x)>1}(c(x)-1)=|\{x:c(x)=0\}|\le|S|.
\]
There are at most $2|S|$ vertices with $c(x)\ne1$.
For any $A\subseteq H_0$ its child set has size
$\sum_{x\in A}c(x)\le|A|+|S|$.

Include in $P_0$ the sites, their parents and grandparents,
their children in $H_0$, and all vertices with $c(x)\ne1$.
Then $|P_0|\le(1+1+1+2+2)|S|=7|S|$.
Take $Z$ to be $P_0$ together with its parents and children
in $H_0$. The bound $3|P_0|+|S|$ alone would give $22|S|$.
We save a term by noting that the vertices with $c(x)=0$
already belong to $S$. Thus $|P_0|\le6|S|$ and
$|Z|\le19|S|\le20|S|$. The root, leaves and branch vertices
of $H_0$ are in $Z$. Every component between consecutive members
of $Z$ is a unary chain.

On a segment between consecutive vertices of $Z$ with $t$
interior vertices, keep the last $t\bmod6$ of its interior
vertices and omit the others. Join consecutive retained vertices.
Contracting each such segment to a single edge first would give
a tree on $Z$. There are $|Z|-1$ segments, so the retained
set $R_0$ has at most $|Z|+5(|Z|-1)\le6|Z|$ vertices.
Any edge with omitted interior has both endpoints outside $P_0$,
since all the neighbors of $P_0$ in $H_0$ are in $Z$.
All edges from a site to its parent, and from that parent to
its own parent, are unchanged. This also shows that an endpoint
outside $P_0$ cannot become a new child, parent or grandparent
of a site by compression. Indeed the edges to the old children
and the first two ascending edges at a site were left intact.
An edge spanning an even number of omitted vertices has odd
length in the original tree and preserves the bipartite colors.

Now consider the children outside $H_0$ at each vertex of $R_0$.
If their number is odd and one of them, say $x$, has height
at most one, add $x$ to the retained set and the subtree.
Every child of $x$ is then a leaf. If their number is odd, add
one such leaf as well. The first addition makes the external
count at the original vertex even, the second does so at $x$,
and an added leaf has count zero. These additions lie in disjoint
exterior branches. No change to a previously represented path is
needed. When an odd count is left at an original vertex, every
external child has height at least two. Call the resulting retained
set $R$ and the enlarged $H_0$ the subtree $J$. We have
$|R|\le3|R_0|\le360|S|$.
\end{proof}

For each $x\in U$ define its \emph{origin} $\omega(x)\in R$.
It is $x$ on $R$. Every omitted interior point of the edge
ending at $v$ has origin $v$, the lower endpoint in the rooted
order. A vertex outside $J$ inherits its parent's origin.
In particular, a whole branch off an omitted path is assigned to
the same origin as its attachment point. This convention is fixed
before any numbers are chosen.

We will label the tree on $R$, put back the omitted vertices using
$\omega$, and then solve the leaf matching problem. There is a
parity constraint even before we know how the omitted vertices
will be labeled. Define the coefficient
\begin{equation}\label{eq:coeff}
      \gamma(v)=1+\deg_R(v)+w(v)
          +|\{x\in U\setminus R:\omega(x)=v\}|
          \qquad(v\in R).
\end{equation}
Here the degree is the ordinary degree without the loop. Summing
the four terms yields
\begin{equation}\label{eq:gamma}
   \sum_{v\in R}\gamma(v)=|R|+2(|R|-1)+w(U)+B-|R|
                        =N+1+2(|R|-1).
\end{equation}
For a labeling $f$ of $R$, each edge difference is congruent
to the sum of its endpoint labels modulo two. Hence
$\sum\gamma(v)f(v)$ is congruent to the total of the labels
and edge differences on $R$, plus the sum of remaining parent
labels with multiplicity, plus one copy of the origin label
per omitted vertex. We will arrange that each omitted vertex
contributes exactly the parity of this copy. This is where the
origins enter the choice of the old labels.

\pfref{\code{Assembly.select\_class}, \code{Assembly.prepare\_supply},
\code{Decor.Hull.protect}, \code{Decor.skeleton},
\code{Assembly.augmented\_card}.}

\section{A map of the remaining proof}\label{sec:map}

We describe the interface between the tree problem and three
matching problems on intervals. This gives a short way of checking
exactly which properties of each construction are used. The rest
of the proof establishes the lemmas in this section.

\subsection{Units and coordinates}

Keep $B,m,w,R,q,\omega,\gamma$ from Section~\ref{sec:selection}.
We use $m$ as the unit for sizing the construction near zero.
We need $B$ as a second unit because $U\setminus R$ may be
arbitrarily large compared with $R$. The following choices of
scales will remain fixed for the dispersed case. They are far
from optimal. Here $a$ is a translation distance, distinct from
the input counts $a_v$.
\begin{align}
 a&=2\floor{m/(2\cdot10^{10})},&
 d&=10^{76},& \tau&=\floor{a/10^4},\nonumber\\
 u&=2^{32+\ell(10^{14}m)},&
 G&=2^{32}u,& W&=32G=2^h,\label{eq:units}\\
 h&=69+\ell(10^{14}m),&
 M&=1024G=32W,& \rho&=1000M.\nonumber
\end{align}
The translation $a$ and the power of two $W$ will be used for
different purposes. A group of consecutive requests can be paid
by parents at distance at most $\tau$ from a convenient center.
The width $W$ is used for permutation routing.
With $\epsilon=N\bmod 2$, put
\begin{align}
 k&=10a+\epsilon,& \sigma&=2+\epsilon,& P&=N-k=2c,\nonumber\\
 b&=P-a,& Q&=b-a,& I&=\rho-a,\label{eq:places}\\
 J_0&=I-1,& L&=10^{50}B,& E&=10^{130}L=10^{180}B.\nonumber
\end{align}
The labels will be folded about $c$, the differences about $c-a$.
The active distances from $a$ and $b$ in the two bands will be
$I,\ldots,I+E-1$.

\begin{lemma}[Scale checks]\label{lem:scale}
The following inequalities hold.
\begin{align*}
  10^9\le a,\quad 10^9a\le m\le10^{11}a,\qquad
  10^{23}m&\le u\le10^{24}m,\quad \rho\le10^{41}m,\\
  10^{24}a\le u,\quad ad\ge10^{36}u,\qquad
  d\tau&\ge10^{15}M,\quad 10^8 2^{\ceil{h/8}}\le a,\\
  100\rho\le P,\quad 0<10I\le L,\qquad
  10E&\le Q,\quad \rho+E+M\le c .
\end{align*}
\end{lemma}
\begin{proof}
Since $m\ge10^{70}$, $m/10^{10}-2<a\le m/10^{10}$ gives
the bounds involving only $a,m$. Using $t/2<2^{\ell(t)}\le t$
at $t=10^{14}m$ proves the bounds for $u$. They give
$\rho=1000\cdot2^{42}u\le10^{41}m$, $u\ge10^{24}a$ and
$ad\ge10^{65}m\ge10^{36}u$. Since $2\cdot10^4\tau\ge a$
and $M<10^{13}u$, we have $d\tau\ge10^{15}M$.
For the power of two use
\[
  (2^{\ceil{h/8}})^8\le 2^7 W\le10^{39}m
       \le (m/10^{19})^8\le(a/10^8)^8.
\]
Indeed $m^7\ge10^{490}>10^{191}$. Finally
$m\le B$ and $N+1=B+w(U)\ge B+10^{320}B$.
Subtracting $k\le11a$ and then $2a$ leaves more than
$10^{319}B$, which proves the last line.
\end{proof}
\pfref{\code{Placement.economy}, \code{Assembly.wide}.}

\subsection{Labels available for repeated use as parents}

All pairs and intervals in this section consist of integers.
For a center $z$ and a radius $r$ write $[z\pm r]=[z-r,z+r]$,
including when $r$ is rational. The notation $A-x$ or $x-A$
denotes elementwise subtraction. Put
\[
  \mathcal P_0=[6.34u,6.35u],\qquad
  \mathcal O=[6.33u,6.36u].
\]
A label in $\mathcal P_0$ is called plain. The slightly larger
interval $\mathcal O$ allows for translations when taking differences.

We reserve a set $\Rsv$ of labels to be put on selected sites
of $C$. The repetitions of a parent label for different leaves
come from the weight of its single site. The following list is
a definition. It is useful also as a reference in the matching
arguments.
\begin{enumerate}[label=\textnormal{(\arabic*)}]
\item The \emph{ground} consists of the multiples of $32$ in
$[0,a/100]$ and the entire interval $[a/2,7a]$.
\item The \emph{roof} consists of $[b\pm a/10]$, $[P\pm a/10]$,
and the labels
\[
     N-t,\qquad t=32j+\sigma+r\le a/100,\quad
     j\ge0,\quad r\in\{0,4,12\}.
\]
\item The \emph{gates} are the multiples of $1024$ in
$[2u,2u+\tau]$ and $[3u,3u+\tau]$.
\item The \emph{clusters} consist of all even labels in
\[
 [50u,50u+\tau],\qquad
 \begin{cases}
 [100ju-\tau,100ju] & (1\le j\le4),\\
 [100ju,100ju+\tau] & (5\le j\le6).
 \end{cases}
\]
\item The \emph{grid} and the \emph{upper intervals} are all
even labels in the respective intervals indexed by
$1\le j\le1024$, namely
\[
    [jG,jG+\tau],\qquad [M-10^4ju,M-10^4ju+\tau].
\]
\item A set $\mathcal F$ of at most $a$ even labels is chosen
by the permutation construction in Section~\ref{sec:router}.
Each $p\in\mathcal F$ satisfies
\begin{equation}\label{eq:geo}
\begin{gathered}
  W/2\le p\le M-u,\quad\text{and either}\\
  |p-jG|\le u/1000\ \text{for some integer }j,\quad\text{or}\\
  |p-2W-\delta|\le 10a,\qquad
  \delta\in\{0\}\cup\{\pm 2^i:1\le i<h\}.
\end{gathered}
\end{equation}
\end{enumerate}
Let $\mathcal D$ be the union of (4)--(6), called the distant
labels, and $\mathcal A$ the union of (3)--(6), called the
external labels. We take $\Rsv$ to be the union of (1)--(6).
The set of allowed locations is
\[
             \mathcal V=\Rsv\cup\{\sigma,N\}\cup\mathcal P_0 .
\]
In particular $0,P,N-\sigma\in\Rsv$. All of $\mathcal A$ is
even. We have $\mathcal D\subset[50u,M+\tau]$,
$\mathcal A\subset[2u,M+\tau]$, and the roof lies in
$[P-2a,N-2]$. These bounds follow by taking the extreme
indices in each list. The three pieces of $\mathcal V$ are
disjoint. With $0$ included, the allowed locations lie in
the boundary set below.

\begin{definition}[Spectrum]\label{def:spectrum}
For two sets $X,Y$ of old labels and differences, the spectrum
conditions are as follows.
\begin{enumerate}[label=\textnormal{(\roman*)}]
\item $\{0,P,N\}\subseteq X\subseteq\mathcal V$,
$\{N,N-\sigma\}\subseteq Y$ and $|X|=|Y|+1$.
\item Each $y\in Y$ is short or long in the following sense.
Short differences belong to
\[
  [1,u]\ \cup\ \mathcal O\ \cup\ \mathcal E\
                  \cup\ (\mathcal D-\mathcal P_0),
\]
where set subtraction in the last term means all pairwise
differences, and
\begin{align*}
 \mathcal E={}&\{y\in[4.33u,4.36u]:y\bmod1024\in\{10,11\}\}\\
 &{}\cup\{y\in[3.33u,3.36u]:y\bmod1024\in\{20,21\}\}.
\end{align*}
Long differences satisfy
\[
   N-y\in[0,20a]\quad\text{or}\quad
   P-y\in\mathcal O\quad\text{or}\quad N-y\in\mathcal A.
\]
\end{enumerate}
\end{definition}

Only the two intervals in $\mathcal E$ require residues of
differences. Their role is to avoid collisions at the gates.
The set $\mathcal F$ is fixed using only the scales. The placement
of $X,Y$ then uses $\mathcal F$, and the subsequent matching works
for any resulting spectrum. This order avoids any dependence of
the reserved parent labels on the particular permutation to route.
\pfref{\code{Network.Allocation}, \code{Network.Reserve}
(in the \leanmodule{Network.Bank}) and \code{Network.Spectrum}.}

\subsection{An exact partition of both slot sets}

Write $\mathcal B=[1,J_0]\cup[P-J_0,N]$ and
$\mathcal I=[I,\rho)$, so $|\mathcal I|=a$. Define
\begin{align*}
 \mathcal X_*&=\{a+r,b-r:I\le r<I+E\},&
 \mathcal Y_*&=\{r,Q-r:I\le r<I+E\},\\
 t&=c-\rho-E,&
 \mathcal M(z,t)&=[z-t,z+t].
\end{align*}
The rows of the next table partition each column into disjoint
sets. In particular this is an identity of multisets, even at
the endpoints.
\begin{center}
\begin{tabular}{lll}
\toprule
Region & Labels & Differences\\
\midrule
Boundary & $\{0\}\cup\mathcal B$ & $\mathcal B$ \\
Rim & $\mathcal I\cup(P-\mathcal I)$
    & $(P-\mathcal I)\cup(b-\mathcal I)$\\
Two bands & $\mathcal X_*$ & $\mathcal Y_*$\\
Middle & $\mathcal M(c,t)$ & $\mathcal M(c-a,t)$\\
\bottomrule
\end{tabular}
\end{center}
To check this, removing the boundary leaves $[I,P-I]$ in
both columns. The rim leaves $[\rho,P-\rho]$ for labels and
$[I,P-\rho-a]$ for differences. Indeed the two rim intervals
for differences are consecutive and both at the upper end.
The two bands remove $E$ entries from each end of the two
remaining intervals. Their centers are $c$ and $c-a$.
By Lemma~\ref{lem:scale}, $t\ge M$.

If $X'\subseteq\mathcal X_*$ and $Y'\subseteq\mathcal Y_*$,
we say they \emph{agree after small swaps} if there is an
involution $\pi$ of $\mathcal X_*$ with $|\pi(x)-x|\le15$
such that
\begin{equation}\label{eq:pattern}
 \bigl\{\!\bigl\{\min(\pi(x)-a,b-\pi(x)):x\in X'\bigr\}\!\bigr\}
 =
 \bigl\{\!\bigl\{\min(y,Q-y):y\in Y'\bigr\}\!\bigr\}.
\end{equation}
Double braces denote multisets. These minima are the two
\emph{folded indices}. Each possible index in $[I,I+E)$
occurs twice in each full column. Thus an equality for the
occupied slots also gives an equality for the unused slots.

We need extra requests at parents close to $a,b$. The
following description defines exactly how many will suffice.
A \emph{sequence of rings} consists of integer radii $r_i$ and
capacities $d_i$ for $1\le i\le s$, $s\ge1$, with
\begin{equation}\label{eq:rings}
 r_1\ge100,\quad r_{i+1}\ge10^{60}r_i,\quad
 d_i\ge10^{30}d_{i+1},\quad d_s\ge1.
\end{equation}
Put $l_1=0$ and $l_{i+1}=10^{20}r_i$.
With $A_i$ the union of the four intervals
\[
    z\pm[l_i,r_i]+[-15,15],\qquad z\in\{a,b\},
\]
define
\begin{equation}\label{eq:charge}
  e(p)=\sum_{i:p\in A_i}d_i,\qquad
  H_*=\sum_{i=1}^s r_i d_i .
\end{equation}
The plus sign between intervals means all pairwise sums.
The margin $15$ is exactly the one in \eqref{eq:pattern}.
When $10^{20}r_s\le a$, every $A_i$ lies in $\Rsv$.
The inner hole at later stages separates the old and new parent
locations and will be essential for placing the sites on a tree.

\subsection{The four tasks}\label{sec:tasks}

Write $\Sigma D$ for the sum of the entries of a finite multiset
and $D(p)$ for a multiplicity. A cost at most $g(p)$ on $\Rsv$
means a multiset $D$ supported on $\Rsv$ with $D(p)\le g(p)$.
A payment for two slot sets with this cost means $\Pay(D;X,Y)$
as in Lemma~\ref{lem:pay} for such a $D$.

\begin{lemma}[Boundary and rim]\label{lem:boundary}
There exists $\mathcal F$ as in \eqref{eq:geo}, of size at
most $a$, such that for every spectrum $X,Y$ the following hold.
\begin{enumerate}[label=\textnormal{(\roman*)}]
\item The unused boundary sets
$(\{0\}\cup\mathcal B)\setminus X$ and $\mathcal B\setminus Y$
admit a payment of cost at most $9300d$ on $\Rsv$.
\item The full rim sets admit a payment of cost at most $2d$
on $\Rsv$.
\end{enumerate}
\end{lemma}

\begin{lemma}[Placement]\label{lem:place}
For any such $\mathcal F$ satisfying the stated size and location
bounds, the tree $R$ admits an injective labeling $f$ whose edge
differences are distinct and whose two occupied sets $X,Y$
satisfy Definition~\ref{def:spectrum}. There is a sequence of
rings with $10^{20}r_s\le a$ and $H_*\ge E$ such that
\begin{enumerate}[label=\textnormal{(\roman*)}]
\item each $p\in\Rsv$ occurs at a vertex $v\in C$ with
$w(v)\ge10^4 e(p)$,
\item every vertex unprotected relative to $S$ has a plain
label congruent to $20+\epsilon\bmod 1024$,
\item $\sum_{v\in R}\gamma(v)f(v)$ is even.
\end{enumerate}
\end{lemma}

\begin{lemma}[Restoration and payment for the bands]\label{lem:restore}
Under the conclusions of Lemma~\ref{lem:place}, the labeling
extends to $U$ so that the old differences in $Y$ are still
attained, and the additional labels and differences occupy
sets $X',Y'$ in the two bands agreeing after small swaps.
Each set has size $B-|R|$, and
\begin{equation}\label{eq:origin}
       \Sigma X'+\Sigma Y'
          \equiv \sum_{x\in U\setminus R} f(\omega(x))\pmod 2 .
\end{equation}
The free band slots $\mathcal X_*\setminus X'$ and
$\mathcal Y_*\setminus Y'$ admit a payment of cost at most
$248 e(p)$ on $\Rsv$.
\end{lemma}

\begin{lemma}[Middle]\label{lem:middle}
Let $M\le t\le c-a$. Suppose a multiset $V$ supported on
$\mathcal V$ has $2t+1$ entries and
$\Sigma V-a|V|$ is even. Suppose also $V(p)\ge100d$ at
every $p\in\Rsv$ and $V(p)$ is even off $\Rsv$. Then
\[
             \Pay\bigl(V;\mathcal M(c,t),\mathcal M(c-a,t)\bigr).
\]
\end{lemma}

\lead{Why the hypotheses fit.}
The first and third lemmas specify upper bounds on the cost of
solving particular slot problems. The middle lemma must use
\emph{every occurrence} left in the request multiset. The
difference matters because we cannot choose to add or remove
even one leaf of the target tree. This is also why the parity in
the placement lemma includes the as yet unlabeled vertices.

\begin{proof}[Deduction of Theorem~\ref{th:dispersed} from the four lemmas]
Prepare $U$ and compress it as in Lemmas~\ref{lem:prep}
and \ref{lem:skeleton}. Choose $\mathcal F$ by
Lemma~\ref{lem:boundary} and apply Lemma~\ref{lem:place}.
Let $D$ be the multiset with $w(v)$ copies of $f(v)$ at each
$v\in S$. The set $S$ lies in $R$, so extending $f$ by
Lemma~\ref{lem:restore} leaves $D$ unchanged.
It is supported on $\mathcal V$ and all its counts are even.
At a reserved $p$, the inequalities $D(p)\ge10^{82}$ and
$D(p)\ge10^4e(p)$ imply
\[
   10^4d+248e(p)
      \le \bigl(10^{-2}+248/10^4\bigr)D(p)\le D(p).
\]
Add the payments for the boundary, rim and bands. Denote their
combined parent multiset by $D_0$ and their two slot multisets
by $X_0,Y_0$. We have
$D_0(p)\le9302d+248e(p)$ on $\Rsv$ and zero outside.
Thus $D=D_0+V$ where $V(p)\ge100d$ on $\Rsv$ and all
multiplicities outside $\Rsv$ are still even.

For the cardinality, $\abs X+\abs{X'}=B$ and
$B+|D|=N+1$. By the table and Lemma~\ref{lem:pay}(i),
\[
     |V|=|D|-|D_0|=N+1-B-|X_0|=2t+1
     \qquad(t=c-\rho-E).
\]
For parity, add the endpoint contributions of the old edges
as in \eqref{eq:coeff}, and use \eqref{eq:origin}. This gives
\[
       \Sigma X+\Sigma Y+\Sigma X'+\Sigma Y'+\Sigma D
            \equiv\sum_{v\in R}\gamma(v)f(v)\equiv0\pmod2.
\]
The sum $\Sigma X_0+\Sigma Y_0+\Sigma D_0$ is even.
So is $\Sigma[0,N]+\Sigma[1,N]=N(N+1)$.
Using the partition of the slots and $D=D_0+V$ we obtain
\[
   \Sigma V\equiv (2t+1)c+(2t+1)(c-a)
                 \equiv |V|a\pmod 2 .
\]
Now apply Lemma~\ref{lem:middle} and add its payment to the
earlier ones. Every vertex and difference slot is covered
once. Lemma~\ref{lem:pay}(iii) assigns the triples to the
specified leaves and gives the desired graceful labeling.
\end{proof}

\lead{An example of the fold.}
Take any index $r$ far enough inside $[I,I+E)$ to allow
shifts of three units. Before any positions are used, its
two labels are $a+r,b-r$, and its two differences are
$r,Q-r$. Either label can serve either difference. For
example $a+r$ gives $r$ at $a$ and $Q-r$ at $b$, whereas
$b-r$ gives $Q-r$ at $a$ and $r$ at $b$. Suppose the
involution exchanges $a+r$ with $a+r+3$. The slot
$x=a+r+3$ now has folded index $r$, since $\pi(x)=a+r$.
It can realize exactly the same alternatives by moving the
parent from $a$ to $a+3$ or from $b$ to $b+3$,
\[
        |x-(a+3)|=r,\qquad |x-(b+3)|=Q-r .
\]
The exchanged slot $a+r$ instead needs a shift of $-3$.
This explains why the proof reserves labels on \emph{both}
sides of each center. An equality of the two sums of folded
indices would be insufficient here. We need one partner of
the same index for each individual slot.

We prove the band lemma first, then the middle and boundary
lemmas, and finally the placement lemma. The reduction above
uses each lemma only in its stated form.
\pfref{\code{Decor.settle}, \code{Assembly.available},
\code{Assembly.paid}, \code{Assembly.solve} and
\code{Assembly.dispersed}.}

\blockpart{Restoration in the two bands}{part:restore}
\section{Restoring a compressed tree}\label{sec:restoring}

We prove the first assertion of Lemma~\ref{lem:restore}.
An edge on a long path has already contributed a difference to
the boundary spectrum. We must replace it by a path whose
differences include that exact integer. We also want the new
differences to have the same folded indices as the new labels,
up to the small correction in \eqref{eq:pattern}. The two
requirements suggest doing the arithmetic with signed integers
before deciding which side of the band to use.

\subsection{Signed substitutions far from zero}

Here $L_0,W_0$ denote local bounds with $L_0\ge1$. We use
the separation of Section~\ref{sec:seed}. Recall that signs
do not matter for separation. A pair $U_0,V_0$ is admissible
for this step if both are nonzero multiples of four, they are
distinct, and
\[
  |U_0|,|V_0|\le W_0,\qquad |U_0-V_0|\le W_0/2 .
\]
\begin{lemma}[Substitution in a signed interval]\label{lem:far}
Let $Z$ be a finite forbidden set, let $n_0\ge0$ be a multiple of six,
and suppose
\[
           10^5(|Z|+n_0+L_0+1)\le W_0 .
\]
Between admissible endpoints one can insert $n_0$ labels $g$,
all multiples of four, with $4L_0<|g|\le W_0$. They are separated
from each other and from $Z$. The list of path differences is
the multiset of their absolute values together with
$|U_0-V_0|$.
\end{lemma}
\begin{proof}
The empty insertion is allowed. For one insertion of six, use
\eqref{eq:seven} with $x=4j$, $y=24j$. Take $j$ of the same
weak sign as $U_0$ and $|j|\le W_0/56$. The six forms are
\[
  4j,\quad V_0-24j,\quad V_0-28j,\quad U_0-28j,\quad
  U_0-4j,\quad24j .
\]
If $U_0>0$, then $V_0\ge-W_0/2$, and subtracting any of
$4j,24j,28j$ decreases a value by at most $W_0/2$.
All forms therefore lie in $[-W_0,W_0]$. Negating the data
proves the other sign case.

Test separation against $Z\cup[0,4L_0]$ and among the six
forms. Each comparison costs at most ten trials. Indeed each
equation from Section~\ref{sec:seed} has at most one solution
unless it is an identity. The absolute slopes $4,24,28$ have
no quotient $2$ or $4$, and at equal absolute slope an
identity would require $U_0=0$, $V_0=0$ or $U_0=V_0$.
Thus at most $60(|Z|+4L_0+1+6)$ trials are excluded.
This is less than $\floor{W_0/56}+1$ under the hypothesis.
The test against the initial interval ensures $|g|>4L_0$.

Taking absolute values of the consecutive differences gives
\[
 |U_0-x|,\ |V_0-y-x|,\ |x|,\ |U_0-V_0|,\ |y|,\
 |U_0-x-y|,\ |V_0-y|.
\]
The middle pair $V_0-28j,U_0-28j$ is again admissible. Its
distance is the original one. Add the six labels to $Z$ and
insert $n_0-6$ labels recursively between that pair. The sum of
the forbidden count and the remaining number to insert has not
increased. Recursion keeps the middle difference and adds
exactly the required new absolute values.
\end{proof}

We will use the same bounds on a forest of branches attached at
specified vertices. Some parents are fixed in advance, and their
signed coordinates need not be far from zero. No forced step is
permitted at such a parent.

\begin{lemma}[Completion from fixed parents]\label{lem:farforest}
Fix a collection of disjoint path interiors, each of size a
multiple of six, with admissible endpoints. In addition allow
rooted branches at the interiors or at fixed vertices whose
labels are multiples of four of absolute value at most $W_0$.
At any fixed vertex with nonzero coordinate the number of
branch children is even, or every such child starts a descending
path of length two in its branch. If $b_0$ is the number of
interior and branch vertices together and
$10^5(b_0+L_0+1)\le W_0$, the following choices are possible.
\begin{enumerate}[label=\textnormal{(\roman*)}]
\item All $b_0$ new absolute values are distinct and lie
in $[L_0,W_0]$.
\item Each path has the multiset of differences in
Lemma~\ref{lem:far}. The branch edges, including the edges
attaching the branches, have precisely the multiset of absolute
values of the branch vertices.
\end{enumerate}
\end{lemma}
\begin{proof}
Install the paths one by one using Lemma~\ref{lem:far},
forbidding all previously installed interior values. They are
multiples of four of absolute value greater than $4L_0$.
Keep the two reservations of Lemma~\ref{lem:guards} on all new
vertices, comparing against the new absolute values only.
Require in addition a magnitude of at least $2L_0$ if a
pending child remains, and at least $4L_0$ if a pending
grandchild remains. All conditions hold at initialization.

For the branches use the same free operations as in
Section~\ref{sec:seed}. With $P_0$ the coordinate of the parent,
choose $y=4j$ from $|P_0-8j|\le W_0$. Forbid the values already assigned to new
vertices and the interval $[0,4L_0]$. There are at most
$30(b_0+4L_0+1)+90$ bad trials and at least
$\floor{W_0/4}$ candidates. Hence all freely assigned values
can be taken with magnitude greater than $4L_0$.
The parent is divisible by four whenever a new vertex in
the operation has a pending child. For a fixed parent this is
assumed. For an installed parent it follows from the
grandchild reservation before the step.

At a fixed vertex of coordinate zero, take one child freely.
At a nonzero fixed vertex take sibling pairs as long as
possible. An unpaired last child must be able to start a path
of length two below itself, by the condition on branch children.
The length-three operation from the parent then suffices.
This uses only that the unassigned branches are still intact,
which holds by taking the first vertices before their descendants.

At an installed parent the only remaining case is a single
pending child which has no pending grandchild of its own.
Give it the half as in Lemma~\ref{lem:guards}. The size
reservation at the parent ensures magnitude at least $L_0$.
If the child still needs a half, the parent's quarter
reservation gives magnitude at least $2L_0$ and reserves that
half. The child needs no quarter. Thus both the size and
the distinctness conditions continue to hold. Each step adds
the correct multiset of differences by the local identities,
and the finite procedure ends because every step installs a
vertex.
\end{proof}
\pfref{\code{Decor.screen}, \code{Decor.far\_six},
\code{Decor.far\_bridge}, \code{Decor.Frame.halve},
\code{Decor.Frame.extend} and \code{Decor.signed\_forest}.}

\subsection{Residues and rescaling}

For $v\in R$, let $z=f(v)$, and let $s(z)=a$ if $2z\le a+b$
and $s(z)=b$ otherwise. Put $Z=z-s(z)$. All allowed locations
satisfy
\begin{equation}\label{eq:smallroot}
                  100|Z|\le L.
\end{equation}
Indeed the low locations are at most $M+\tau$, the high
locations lie in $[P-2a,N]$, and $\rho\le10^{41}B$.
We split $Z$ into a residue $j$ and a signed integer $g$ with
a multiplier $\lambda_j$ as follows.
\begin{center}
\begin{tabular}{llll}
\toprule
Condition & $j$ & $\lambda_j$ & $g$\\
\midrule
$4\mid Z$ & $0$ & $1$ & $Z$\\
$Z$ odd & $Z\bmod8$ & $2$ & $(Z-j)/2$\\
$Z\equiv2\bmod4$ & $Z\bmod16$ & $4$ & $(Z-j)/4$\\
\bottomrule
\end{tabular}
\end{center}
Here each residue is nonnegative, even for a negative $Z$.
We have $0\le j<16$, $4\mid g$ and
\begin{equation}\label{eq:coord}
   z=s(z)+j+\lambda_j g,\qquad
   |\lambda_jg|\le L/100+15,\qquad
   \lambda_j\mid j\ \Longrightarrow\ j=0.
\end{equation}
The divisibility in the last implication is why we use three
choices of multiplier. It prevents a displaced label from
landing on another undisplaced label.

Give each $x\in U\setminus R$ the residue $j$ of its origin.
An omitted path has just one residue and both endpoints have
that same residue. In fact its endpoints are unprotected by
Lemma~\ref{lem:skeleton}(ii), so are both in $\mathcal P_0$
with identical residue modulo $1024$ by Lemma~\ref{lem:place}(ii).
Both have $s(z)=a$ and $z>a+20$. Their two coordinates $g$
are positive and distinct. Every branch outside $J$ and its
attachment vertex likewise have a common residue by inheritance
of the origin.

For each residue separately use
\[
              L_j=10^{8j}L,\qquad W_j=10^6 L_j .
\]
Apply Lemma~\ref{lem:farforest} at these bounds. The endpoints
are admissible by \eqref{eq:coord} and the strict inequalities
just proved. At each fixed vertex all its exterior branches
belong to the same group, so Lemma~\ref{lem:skeleton}(iii)
applies. The numerical requirement follows from
$10^5(B+L_j+1)\le10^6L_j$. We obtain signed coordinates $g_x$
for new vertices $x$, with the path and branch difference
identities. Define for each such $x$
\[
    r_x=|\lambda_jg_x|,\qquad
    x^0=\begin{cases}a+r_x&g_x>0,\\ b-r_x&g_x<0,\end{cases}
       \qquad f(x)=x^0+j .
\]
The notation $x^0$ denotes the position before the small
displacement. The folded indices satisfy
\begin{equation}\label{eq:ranks}
       L_j\le r_x\le4\cdot10^6 L_j\le E/1000 .
\end{equation}
For the last inequality use $j\le15$ and
$4\cdot10^{126}L\le10^{127}L$. Within a group the $r_x$ are
distinct by Lemma~\ref{lem:farforest}. In increasing order of
groups the index intervals are separated by more than $100$
because $10^8 L_j-4\cdot10^6 L_j>100$.

\subsection{Reading the labels and the differences}

First, both $x^0$ and $f(x)$ belong to $\mathcal X_*$.
Indeed $I\le L/10$, so moving by at most $15$ in
\eqref{eq:ranks} stays in $[I,I+E)$ on the same side.
The positions $x^0$ are distinct. So are the $f(x)$, since
different groups are far apart and within a group we add the
same integer. If $x^0=f(y)$, the groups must coincide and
the sides must agree. Subtracting the same center yields
$\lambda_j(g_x-g_y)=j$. By \eqref{eq:coord}, $j=0$ and
then $x=y$. Thus the swaps $x^0\leftrightarrow f(x)$ are
disjoint, with the convention that an equal pair is fixed.
Extend them by the identity to give the involution $\pi$
in \eqref{eq:pattern}. Let $X'$ be the set of new $f(x)$.

Next consider an actual edge with at least one new endpoint.
Its ends have a common residue $j$ and physical labels of
the form $s+j+\lambda_j g$, $s\in\{a,b\}$. Let
$R_e=\lambda_j|g_1-g_2|$. If the centers agree, the physical
difference is $R_e$. If the centers differ, the coordinate
at center $a$ is greater than the one at center $b$. For
two new endpoints this follows from their signs. For just one
new endpoint it follows from \eqref{eq:coord} and
\eqref{eq:ranks}, since the new coordinate has scaled magnitude
at least $L$. In both cases $R_e<Q$ by the same bounds.
Consequently the difference for unlike centers is $Q-R_e$,
and in that case $R_e>L/4$.

For each old edge without omitted interior, its difference
persists unchanged. For every replaced edge the signed path
identity supplies an edge with $R_e$ equal to the original
difference, since both old ends used center $a$ and a common
residue. That original difference is at most $2L/100$ by
\eqref{eq:smallroot}. Hence the physical difference on the
witnessing edge is $R_e$ itself. This last check is essential.
Keeping the folded index of a boundary difference would
not suffice.

For each added vertex $x$, the path or branch identity also
supplies a witnessing edge with $R_e=r_x$. In the physical
tree its difference $y_x$ is either $r_x$ or $Q-r_x$.
These are in $\mathcal Y_*$ and have folded index $r_x$.
Distinct $x$ give distinct $y_x$. Let $Y'$ be the set of these
differences. The old differences lie in $\mathcal B$ and the
new ones outside it. The count
\[
               |Y|+|Y'|=(|R|-1)+(B-|R|)=B-1
\]
shows that all edge slots of $U$ have been accounted for.
Taking folded indices after $\pi$ proves \eqref{eq:pattern}.

Finally $Q$ is even, so $a\equiv b\pmod2$ and
$y_x\equiv\lambda_jg_x\pmod2$. Hence
\[
     f(x)+y_x\equiv a+j\equiv f(\omega(x))\pmod 2.
\]
The second congruence uses the multiple of four at the fixed
origin in \eqref{eq:coord}. Summing gives \eqref{eq:origin}.
This proves all but the payment assertion of
Lemma~\ref{lem:restore}.
\pfref{\code{Decor.coord} (in the \leanmodule{Decor.Scales}), \code{Decor.Landscape.read},
\code{Decor.Atlas.old\_edge}, \code{Decor.Atlas.extra},
\code{Decor.Atlas.motion} and \code{Decor.Skeleton.restore}.}

\section{Sharing a matching among many parent labels}\label{sec:share}

Two elementary operations will also be used later in the
boundary and middle constructions. For a set of labels $T$
and any integer $z$, the \emph{reference payment at $z$}
has label set $T$ and difference multiset
$\{\!\{|x-z|:x\in T\}\!\}$. One way to make it is to charge
$|T|$ requests to $z$. The following operation can greatly
reduce that number.

\begin{lemma}[Extreme pairs]\label{lem:shuffle}
Let $T$ have diameter at most $w_0$. Its reference payment at
$z$ can be made using each parent in $[z\pm w_0]$ at most once.
For $T$ contained in a union of $j$ intervals, each of diameter
at most $w_0$, the bound is $j$ per parent.
\end{lemma}
\begin{proof}
If $x<y$ are the smallest and largest elements, put
$\Delta=y-x$. Use the two triples
\[
     (z-\Delta,x,|y-z|),\qquad
     (z+\Delta,y,|x-z|).
\]
They are valid since $x-(z-\Delta)=y-z$ and
$y-(z+\Delta)=x-z$. Remove the two extremes. The next positive
distance is strictly smaller, so the two new parents cannot repeat
a previous one. A final singleton uses $z$. For a union of
intervals assign each point to just one containing interval,
apply the first assertion separately, and add the payments.
\end{proof}

Here and below we use this lemma for arbitrary subsets of short
intervals. The subsets need not be consecutive. The same two
triples give a version with a hole in the allowed parent interval.
Suppose $\ell_0\ge1$ and the parent labels at distances
$\ell_0,\ldots,w_0$ from $z$ are allowed. While the diameter is
at least $\ell_0$, remove the extreme pair. The residue lies
in an interval of $\ell_0$ consecutive integers. Thus we need
only solve a smaller reference payment, with the same center.

\subsection{The cost over separated rings}

For a nonnegative function $g$ on the integers let
$\mathsf W_z(n,g)$ mean that the reference payment at $z$ can
be made at cost at most $g(p)$ at each $p$, for \emph{any}
subset of \emph{any} interval of $n$ consecutive integers.
Splitting the interval after the first $n_1$ places gives
\begin{equation}\label{eq:window}
 \mathsf W_z(n_1,g_1),\ \mathsf W_z(n_2,g_2)
 \ \Longrightarrow\ \mathsf W_z(n_1+n_2,g_1+g_2).
\end{equation}
In particular one may multiply both arguments by any
nonnegative integer.

\begin{lemma}\label{lem:share}
For any sequence of rings \eqref{eq:rings} and $z$ within $15$
of $a$ or $b$, one has $\mathsf W_z(H_*,2e)$.
\end{lemma}
\begin{proof}
Write $e_i$ and $H_i$ for the partial sums in
\eqref{eq:charge}. Inductively we keep two functions $u_i,v_i$
satisfying
\begin{equation}\label{eq:service}
 \mathsf W_z(r_i,u_i),\qquad \mathsf W_z(H_i,v_i),\qquad
 v_i+d_i u_i\le 2e_i
\end{equation}
pointwise. For $i=1$, take $u_1=\mathbf1_{A_1}$.
Lemma~\ref{lem:shuffle} applies because
$[z\pm r_1]\subseteq A_1$. Take $v_1=d_1u_1$
by \eqref{eq:window}. This gives equality in the last bound.

For the next ring apply the extreme-pair operation with hole
$l_{i+1}=10^{20}r_i$ to a set in $r_{i+1}$ consecutive positions.
The outer pairs use each parent in $A_{i+1}$ at most once.
The remaining set needs $10^{20}$ applications at width $r_i$.
Thus we may take
\[
 u_{i+1}=10^{20}u_i+\mathbf1_{A_{i+1}},\qquad
 v_{i+1}=v_i+d_{i+1}u_{i+1}.
\]
For the second identity use $H_{i+1}=H_i+d_{i+1}r_{i+1}$
and \eqref{eq:window}. Now
\begin{align*}
 v_{i+1}+d_{i+1}u_{i+1}
 & =v_i+2\cdot10^{20}d_{i+1}u_i+
                         2d_{i+1}\mathbf1_{A_{i+1}}\\
 &\le v_i+d_i u_i+2d_{i+1}\mathbf1_{A_{i+1}}
 \le 2e_{i+1}.
\end{align*}
We used $d_i\ge10^{30}d_{i+1}$. At the last stage, dropping the
extra nonnegative term in \eqref{eq:service} proves the lemma.
\end{proof}

\begin{proof}[Completion of the proof of Lemma~\ref{lem:restore}]
Both full band columns have two copies of each folded index.
The involution $\pi$ permutes the full label column.
Subtract \eqref{eq:pattern} to see that the two unused sets
can be put in bijection $x\mapsto y(x)$ with the folded index
of $\pi(x)$ equal to that of $y(x)$. More explicitly, partition
each set by index and choose a bijection within each equal-sized
pair of classes. If $v=\pi(x)$, the two possibilities for $y(x)$
are $v-a$ and $b-v$. Consequently
\[
             y(x)=|x-z|,\qquad
             z=a+x-v\quad\text{or}\quad z=b+x-v .
\]
Each $z$ is within $15$ of one of the two centers. Group the
unused labels by a choice of $z$, and within that choice split
them according to which band they belong to. Each group fits
in $E\le H_*$ consecutive positions. Lemma~\ref{lem:share}
gives its reference payment at cost at most $2e(p)$.
There are at most $2\cdot31$ choices of $z$ and two bands.
The combined cost is at most $62\cdot2\cdot2e(p)=248e(p)$.
Its support lies in $\Rsv$ by the bound on $r_s$.
The individual assignment of differences may have changed, but
the multiset for every group is still precisely the one coming
from $y(x)$, as required.
\end{proof}

The rim in Lemma~\ref{lem:boundary}(ii) is now easy to verify.
On $\mathcal I$ use the reference payment at $P$, giving
$P-\mathcal I$. On $P-\mathcal I$ use the reference payment
at $a$, giving $b-\mathcal I$. Each set has $a$ consecutive
positions, and $a\le d\tau$ by Lemma~\ref{lem:scale}.
Split each into at most $d$ intervals of width $\tau$ and use
Lemma~\ref{lem:shuffle}. Both $[P\pm\tau]$ and $[a\pm\tau]$
are reserved. Adding gives the asserted bound $2d$.
\pfref{\code{Cyclic.local\_shuffle}, \code{Cyclic.covered\_interval},
\code{Decor.peel\_ring}, \code{Decor.Rings.service},
\code{Decor.Pattern.remainder} and \code{Network.rim\_pay}.}

\subsection{Where the ring capacities come from}\label{sec:collect}

We record the numerical lemma underlying the choice of rings
in Lemma~\ref{lem:place}. It will be used only on the portion
of $C$ set aside for that purpose. Suppose $F$ is a set of
sites and $w$ is a function on $F$. Call $(r,D)$ feasible if
\[
        \abs{\{v\in F:w(v)\ge10^4D\}}\ge10^{60}r .
\]
The many extra sites in this definition will allow us to choose
vertices of a tree without creating coincidences of differences.

\begin{lemma}[Accumulation]\label{lem:collect}
If $|F|\ge10^{62}$ and $10^4\le w(v)\le w_{\max}$ on $F$,
there is a sequence \eqref{eq:rings} with every $(r_i,d_i)$
feasible and
\begin{equation}\label{eq:account}
           w(F)\le10^{62}w_{\max}+10^{126}H_* .
\end{equation}
\end{lemma}
\begin{proof}
Test the radii $r=100,10^{60}\cdot100,\ldots$ for as long
as $10^{60}r\le|F|$. At each such radius take the largest feasible
integer $D$. It exists, is at least one, and cannot increase
with $r$. Start with the first pair. Suppose we just kept
$(r,D)$ and the next test yields $(r',D')$, where
$r'=10^{60}r$. If $D\ge10^{30}D'$, append the new pair.
Otherwise replace the last pair by the new one. This keeps
\eqref{eq:rings}, since the pair before the deleted one has
even smaller radius and its capacity is at least $10^{30}D$.
In the replacement case
$rD<10^{30}rD'=10^{-30}r'D'$. Thus the change in the sum
of the products obeys
\[
                 H_{\rm new}-H_{\rm old}\ge r'D'/2 .
\]
The first test satisfies the same increase starting from zero.

After testing $r$, claim \eqref{eq:account} with $F$ on the
left replaced by any $T\subseteq F$ of size at most $10^{120}r$,
using the current sum of products on the right. Just before the
test the corresponding bound holds for subsets of size at most
$10^{60}r$. For the first test this follows from the elementary
bound $10^{62}w_{\max}$, and for later tests from the preceding
claim. Split off
\[
                A=\{v\in T:w(v)\ge10^4(D+1)\}.
\]
By maximality of $D$, $|A|<10^{60}r$, so the preceding bound
applies to $A$. Each other term is at most $2\cdot10^4D$.
Their sum is at most
\[
       2\cdot10^4D\cdot10^{120}r
          \le10^{126}(rD/2)
          \le10^{126}(H_{\rm new}-H_{\rm old}).
\]
Adding proves the claim. At the last tested radius,
$|F|<10^{120}r$, so it applies to $F$ itself.
\end{proof}

In particular, for $F\subseteq C$ with $w(F)\ge10^{319}B$ we
may take $w_{\max}=5000B$, and $|F|\ge10^{62}$ follows by
division. Then $H_*\ge E$, since
$10^{62}\cdot5000B+10^{126}E<10^{319}B$.
Also $10^{60}r_s\le m\le10^{11}a$, so $10^{20}r_s\le a$.
The proof uses the sum of the products over the retained
levels. Replacing that sum by the best single product could
lose a factor growing with the number of levels, as in the
example in Section~\ref{sec:intro}.
\pfref{\code{Decor.Rings.extend}, \code{Decor.account\_step},
\code{Decor.accumulate}, \code{Decor.collect} and
\code{Placement.Economy.small}.}

\blockpart{Using every remaining request in the middle}{part:middle}
\section{Cyclic placements in the middle}\label{sec:cyclic}

In this part we prove Lemma~\ref{lem:middle}. The remaining
intervals have no holes. They must absorb all the remaining
requests, which may have very different multiplicities.
First we show that an arbitrarily long list of \emph{pairs}
of requests can be handled in one operation at a cost controlled
only by the maximum displacement. Next we make the distant
multiplicities even by short cycles. Iterating these reductions
would charge the same sites on many scales. We avoid this by
moving the two reference sites together.

\subsection{Cells, bases and the center}

We will change centers during the proof. For this reason we
start with parameters $\xi,\alpha$, and write
\[
             \eta=\xi-\alpha,\qquad \beta=2\xi-\alpha .
\]
Initially $\xi=c$, $\alpha=a$, $\eta=c-a$, $\beta=b$.
The positive integer $\eta$ stays fixed. The \emph{bases} are
$\alpha,\beta$. The offset of a parent $p$ is
$\delta(p)=\min(|p-\alpha|,|p-\beta|)$.
Write $\mathcal N(w)=\{p:\delta(p)\le w\}$.
These sets always refer to the current bases.

For $1\le z\le\eta$, the cell of index $z$ consists of the
labels $\xi\pm z$ and the differences $\eta\pm z$.
A single cell can be paid by two copies of either base.
Indeed the lower base preserves the signs and the upper one
reverses them. A center consists of the single label $\xi$
and difference $\eta$, payable by either base.

We shall solve the following more general problem. Given
$l\ge1$, $n_0\ge0$ with $l+n_0\le\eta+1$, and a multiset $D$
such that
\begin{equation}\label{eq:center}
        |D|=2n_0+1,\qquad \Sigma D\equiv\alpha|D|\pmod2 ,
\end{equation}
pay for the cells $[l,l+n_0)$ and the center using exactly $D$.
We refer to \eqref{eq:center} and the bounds on $l,n_0$ as
the center conditions. If the first $j$ whole cells are paid
using a submultiset of $D$, then the residual problem has the
same conditions with $l+j,n_0-j$. Indeed both projections
of that payment sum to even numbers, $2j\xi$ and $2j\eta$,
so its parent sum is even by Lemma~\ref{lem:pay}. It has
$2j$ parents. In the case that all requests are at bases,
one multiplicity is odd and the other even. Pay the center
by one occurrence of the odd one, then use pairs for the cells.

\subsection{Partial permutations with prescribed displacements}

We give the two-hole proof of the form of Marshall Hall's
theorem~\cite{Hall} that is needed here. Distinguish occurrences
of equal requests.
\begin{lemma}[Marshall Hall]\label{lem:marshall}
For any $k$ elements $e_i$ of a finite abelian group $A$,
$k<|A|$, one can choose distinct $x_i\in A$ such that
the $x_i+e_i$ are distinct.
\end{lemma}
\begin{proof}
Call the $x_i$ the columns and their sums the targets. We
insert one element $e$ into an already placed list. There
are two distinct missing targets $u,v$ since before the
last insertion at most $|A|-2$ targets were used.
With $C,T$ the old sets of columns and targets, put
$K=u+v-e$. We show by induction on the size of the old
list that the insertion can be made using only
\begin{equation}\label{eq:eject}
  C\cup\{u-e\}\cup(K-T)\quad\text{as columns},\qquad
  T\cup\{u,v\}\quad\text{as targets}.
\end{equation}
This stronger claim controls the columns available in the
recursive call.

If $x=u-e$ is free, use it to reach $u$. Otherwise remove
the element $e'$ occupying $x$, with target $y=x+e'$.
Retain $x$ for $e$ and $u$ as its target. In the shortened
list insert $e'$ with holes $v,y$ in this order. The constant
is unchanged since
\[
                v+y-e'=v+x=u+v-e=K .
\]
The possible new columns in the recursive step are
$v-e'=K-y$ and $K-(T\setminus\{y\})$, in addition to
$C\setminus\{x\}$. None equals $x=K-v$ since $v\notin T$.
The possible targets are in $T\cup\{v\}$, which omits $u$.
We may therefore put back the reserved placement $x\mapsto u$.
This proves \eqref{eq:eject}. Starting from the empty list
and inserting successively proves the result.
\end{proof}

\begin{lemma}[Lifting to an interval]\label{lem:lift}
Let $k$ prescribed integer displacements $e_i$ have
$|e_i|\le w$. Put $q=k+1$. There are distinct $x_i\in[0,q)$
such that the integers $y_i=x_i+e_i$ are distinct in
$[-w,q+w)$. At most one integer of $[w,q-w)$ is missing
from the $y_i$, and exactly one of $[0,q)$ from the $x_i$.
\end{lemma}
\begin{proof}
Apply Lemma~\ref{lem:marshall} modulo $q$ and take the standard
representatives of the columns. The lifted targets stay in
the indicated interval. If $w\le y<q-w$ has a represented
residue, then the corresponding target differs from $y$ by
a multiple of $q$ of absolute value strictly less than $q$.
Thus it is $y$. Only one target residue was omitted.
The column assertion is immediate from the cardinality.
This also covers $q=1$ and an empty inner interval.
\end{proof}

\subsection{Paying for pairs with bounded displacement}

\begin{lemma}[Two blocks of cells]\label{lem:twocells}
Let $D_1$ be a multiset supported on $\mathcal N(w)$.
Assume $[l,l+|D_1|+4w+2)$ consists of valid cell indices.
For $z_0\ge1$ and $2w\le K z_0$, these cells admit a payment
with parents
\[
             D_1+D_1+U,\qquad
  \supp U\subseteq\mathcal N(z_0),\qquad U(p)\le8K+4 .
\]
Alternatively $U$ can consist of bases alone, with
$|U|=8w+4$.
\end{lemma}
\begin{proof}
Split $D_1$ according to a nearest base, resolving ties
arbitrarily. For each part choose as reference $z$ the
\emph{other} base. Thus
\[
                  |p+z-2\xi|\le w
\]
for every parent $p$ in the part. Allocate $q+2w$ consecutive
cells to this part, where $q$ is its size plus one. The sum
of the two allocations is the required number of cells.
Even an empty part gets a block.

The labels of a block consist of two intervals reversed by
reflection in $\xi$. Write them as $A$ and $2\xi-A$,
where $A=[s,s+q+2w)$ is strictly below $\xi$.
Take $e_i=p_i+z-2\xi$ and apply Lemma~\ref{lem:lift}.
For occurrence $i$ use
\[
       x_i'=s+w+y_i,\qquad x_i''=2\xi-(s+w+x_i).
\]
The first labels lie in $A$, the second in $2\xi-A$.
Both lists are injective and their intervals are disjoint.
Since $x_i'+x_i''=p_i+z$,
\[
   |x_i'-p_i|=|x_i''-z|,\qquad
   |x_i''-p_i|=|x_i'-z|.
\]
The pair of requests at $p_i$ therefore produces the reference
payment at $z$ on these two labels.

On either interval the uncovered positions are confined to
the first and last $2w$ positions and at most one other
position. For the first interval this follows by translating
$[w,q-w)$ by $s+w$. For the second, reflect the column
statement of Lemma~\ref{lem:lift}. If the two end intervals
overlap, assign each unused label to just one of them.
Split each end interval into at most $K$ parts of length
at most $z_0$ and use Lemma~\ref{lem:shuffle} on the remaining
labels. On the whole block there are four ends and two possible
singletons, hence cost at most $4K+2$ at any parent within
$z_0$ of $z$. The result for the whole block agrees with the
reference payment at $z$, which gives the required differences
on its cells. Adding the two blocks proves the first bound.
For the alternative, simply use $z$ on every unoccupied
label. The two blocks together have $2(|D_1|+4w+2)$ labels,
of which $2|D_1|$ were already used.
\end{proof}

The gain in this lemma comes from the localization of the
missing positions in the lift. A bound on just their number
would not allow us to split the cost among nearby parents by
the extreme-pair operation.
\pfref{\code{Cyclic.eject}, \code{Cyclic.hall\_partial},
\code{Cyclic.inner\_gap}, \code{Cyclic.window\_exists},
\code{Cyclic.lay}, \code{Cyclic.cyclic\_block},
\code{Cyclic.two\_blocks} and \code{Network.cyc\_fees}.}

\section{Odd requests and reduction of the offsets}\label{sec:peel}

\subsection{Short cycles of cell indices}

Write a signed cell index $x$ for the cell $|x|$, allowing
$1\le|x|\le\eta$. A parent at distance $|e|$ from either base permits a step
$x\longrightarrow y=x+e$ between valid signed indices.
The following table gives one label and one difference
realizing each step. The sign of $e$ can be chosen freely.
\begin{center}
\begin{tabular}{ccc}
\toprule
Parent & Label & Difference\\
\midrule
$\alpha+e$ & $\xi-x$ & $\eta-y$\\
$\alpha-e$ & $\xi+x$ & $\eta+y$\\
$\beta+e$  & $\xi-x$ & $\eta+y$\\
$\beta-e$  & $\xi+x$ & $\eta-y$\\
\bottomrule
\end{tabular}
\end{center}
Each identity follows by subtraction and $|y|\le\eta$.
On a cycle of distinct absolute indices, including a final
return to either sign of the initial index, we use one label
and one difference in every cell. The other label and other
difference can always be paired by a base, choosing the lower
one for matching signs and the upper one for opposite signs.
This applies to a one-step cycle $x\longrightarrow-x$ as well.

Suppose disjoint cycles use cells in a block of $j$ consecutive
indices. Complete all other cells of the block by bases.
If $j\le K z_0$ and $z_0\ge1$, all the auxiliary base requests
can be replaced, simultaneously, at a cost of at most $4K$
at each parent of $\mathcal N(z_0)$. In fact collect just the
labels charged to each base in the auxiliary payments.
For each of the two bases these labels lie in two intervals
of length $j$. Apply Lemma~\ref{lem:shuffle} in at most $K$
parts per interval. The new triples preserve their difference
multiset and do not change any prescribed step.
\pfref{\code{Cyclic.step\_leg}, \code{Cyclic.Route.join},
\code{Cyclic.Route.close}, \code{Network.pay\_bases}
and \code{Network.cycle\_pay}.}

\subsection{One reduction}

For $w\ge1$ define
\begin{equation}\label{eq:keep}
 h_w=\ceil{w/2},\qquad z_w=\floor{w/256}+1,\qquad
 K_w=\mathcal N(z_w)\cup[\alpha,\alpha+h_w].
\end{equation}
Thus $1\le z_w\le h_w$ and $K_w\subseteq\mathcal N(h_w)$.
These sets are nested as $w$ increases for fixed bases.
A supply of $j$ on a set means that the multiplicity at each
of its members is at least $j$.

\begin{lemma}[Radius reduction]\label{lem:round}
Suppose the center conditions hold, $w\ge2$ and
$2w_0\le K z_w$. Suppose $D$ is supported on
$\mathcal N(w_0)$, even in multiplicity outside
$\mathcal N(w)$, and has supply $200005+8K$ on $K_w$.
One can pay a prefix of the cells, leaving the center and
a suffix satisfying the center conditions, with all remaining
requests in $\mathcal N(h_w)$. Within $\mathcal N(h_w)$
the count has decreased by at most $200000+8K+4$ at each
site and has not decreased at all off $K_w$.
\end{lemma}
\begin{proof}
First pay one occurrence at every site $p$ outside
$\mathcal N(h_w)$ having odd count. Denote this set by $F$.
It is contained in $\mathcal N(w)$, so $|F|\le4w+2$.
For each $p\in F$ let $e=\delta(p)$, so $2\le e\le w$.
Use the three-step cycle
\begin{equation}\label{eq:halfcycle}
     x\ \longrightarrow\ x+e\
       \longrightarrow\ x+\ceil{e/2}\ \longrightarrow\ x .
\end{equation}
The first parent is $p$, and the other two are
$\alpha+\floor{e/2}$ and $\alpha+\ceil{e/2}$. Both belong
to $K_w$. For either of the last two roles separately, fixing
the charged site determines the value of $e$ up to three
possibilities since $|e-2(p_{\rm charged}-\alpha)|\le1$.
Each $e$ has at most four original sites
$\alpha\pm e,\beta\pm e$, and we chose only one request
per original site. The two roles thus cost at most $24$
per parent.

Use the first $100w$ cells. They are available, since
$K_w$ has at least $h_w$ elements and
$2n_0+1\ge(200005+8K)h_w>200w$.
If $T$ is the set of previously used indices, each of the
three vertices in \eqref{eq:halfcycle} excludes at most $|T|$
starting values. Thus some $x$ in $[l,l+4|T|]$ is usable.
The largest index is at most
\[
    l+12|F|+w\le l+49w+24<l+100w .
\]
The three indices are distinct. After installing the cycles
use the auxiliary replacement above with $z_0=z_w$ and
$K'=40000$, valid since $100w\le40000z_w$. The cost including
the two auxiliary steps per cycle is at most
$24+4\cdot40000\le200000$ per parent on $K_w$.
Even if $F$ is empty this pays the entire prefix of $100w$
cells. All multiplicities outside $\mathcal N(h_w)$ are now even.

Write the remaining request multiset as $D_1+D_1+D_2$,
taking the pairs outside $\mathcal N(h_w)$ and leaving all
the requests inside it in $D_2$. There are at least $8K+4$
copies at every member of $K_w$ in $D_2$. Consequently
\[
       |D_2|\ge(8K+4)h_w\ge8w_0+4 ,
\]
since $K h_w\ge2w_0$. The odd integer $|D_2|$ is therefore
at least $8w_0+5$. Counting the remaining cells shows that
at least $|D_1|+4w_0+2$ are available.
Apply Lemma~\ref{lem:twocells} with $w_0,z_w,K$ to those
next cells. Its extra requests are in $K_w$, with cost at
most $8K+4$ per site. The remaining multiset has the desired
support and the claimed losses. Paying whole cells preserves
the center conditions as observed after \eqref{eq:center}.
\end{proof}

\subsection{The end at radius one}

\begin{lemma}\label{lem:unit}
Under the center conditions, if $D$ is supported on
$\mathcal N(1)$ with supply $40$ on $K_1$, then all cells
and the center can be paid.
\end{lemma}
\begin{proof}
For each nonbase site $p$ of odd count take one occurrence.
There are at most six such sites by the size bound on
$\mathcal N(1)$. Use the cycle $x\to x+1\to x$ with
parents $p,\alpha+1$, giving each cycle its own next two
consecutive cells. The extra labels and differences in these
cells are covered by the two bases. There is room because
$2n_0+1\ge40$, and at most twelve cells are used.
There are at most $24$ auxiliary requests in all and their
parents belong to $K_1$. At least $12$ copies of each base
remain.

The only nonbase whose remaining count could be odd is
$\alpha+1$. Since $\beta\equiv\alpha\pmod2$, each nonbase
at offset one makes an odd contribution to $\Sigma D-\alpha|D|$,
whereas each base contributes an even number. The remaining
multiset is balanced by \eqref{eq:center}. Hence the count
at $\alpha+1$ is even as well. Take all nonbase pairs using
the alternative of Lemma~\ref{lem:twocells} with $w=1$.
It needs twelve auxiliary base occurrences. Both bases still
have at least twelve, and the residual odd size before using
them leaves room for these six additional cells. Finish the
remaining base requests by the center and pairs.
\end{proof}

For $1\le w\le16$, supply $10^7$ on $K_w$ suffices whenever
$D$ is supported on $\mathcal N(w)$. In fact at most four
rounds of Lemma~\ref{lem:round} with $w_0=w$, $K=512$
reduce $w$ to one. The hypothesis on $K$ follows from
$512z_w\ge2w$, and $K_{h_w}\subseteq K_w$.
The loss in a round is at most $204100$, leaving more than
enough for each application and Lemma~\ref{lem:unit}.
\pfref{\code{Network.half\_cycle}, \code{Network.fee\_bound},
\code{Network.odd\_peel}, \code{Network.expense\_round},
\code{Network.unit\_end} and \code{Network.multiscale}.}

\section{Moving the reference sites}\label{sec:slide}

For general $w$ it is tempting to run the reduction of
Lemma~\ref{lem:round} until the radius becomes one. This
leaves a problem with the estimate. A fixed base belongs to
every $K_w$, so adding the cost bounds could require a supply
proportional to $\log w$ at that base. We shall change the
bases after each reduction. The interval on which supply is
required shrinks, keeping its left endpoint fixed. The decrease
in the required supply at the points being charged will pay
for the next reduction.

\subsection{Removing a temporary center}

We first justify the use of an extra center in a recursive call.
\begin{lemma}\label{lem:centerout}
Let $n_0\ge1$, $0\le w<l$ and $l+n_0\le\eta+1$.
Suppose $D$ is supported on $\mathcal N(w)$ and the number
of its occurrences strictly above $\xi$ is even.
If $D+\{\alpha\}$ pays the cells $[l,l+n_0)$ and the
center, then $D$ alone pays those cells without the center.
\end{lemma}
\begin{proof}
An entry of $\mathcal N(w)$ paired with the label $\xi$ gives
a difference within $w$ of $\eta$. No cell difference is
that close. Thus the center label and center difference are
paired, with parent either $\alpha$ or $\beta$.
It remains to determine which one.

For each noncentral triple $(p,x,y)$,
\begin{equation}\label{eq:wingsign}
     \mathbf1_{p>\xi}+\mathbf1_{x>\xi}+\mathbf1_{y>\eta}
                      \equiv0\pmod2 .
\end{equation}
To see this for $|p-\alpha|\le w$, an upper label
$x\ge\xi+l$ gives $x-p\ge\eta+l-w>\eta$.
For $\alpha\le x\le\xi-l$ we have $x-p\le\eta-l+w<\eta$
and $p-x\le w<\eta$. The reflected case at $\beta$ follows
by replacing $p,x$ with $2\xi-p,2\xi-x$. There is one
upper label and one upper difference per cell. Summing
\eqref{eq:wingsign} shows that the noncentral triples use an
even number of parents above $\xi$. The total is even, so
the center uses the lower base $\alpha$. Delete this triple.
\end{proof}

\subsection{The four intervals removed in a shift}

Let $j\ge1$ and write the current number of cells as $m_0+2j$.
We move $\xi,\alpha,\beta$ to $\xi-j,\alpha-j,\beta-j$.
This preserves $\eta$. The desired new cells have indices
$[l+j,l+j+m_0)$. The four strips removed by this change are
given in the table. In each row $0\le i<j$.
\begin{center}
\begin{tabular}{lll}
\toprule
Label & Difference & Reference parent\\
\midrule
$\xi+l+m_0+j+i$ & $\eta-l-m_0-j-i$ & $\beta$\\
$\xi+l+m_0+i$   & $\eta+l+m_0+j+i$ & $\alpha-j$\\
$\xi-l-i$       & $\eta-l-i$       & $\alpha$\\
$\xi-l-j-i$     & $\eta+l+i$       & $\beta-j$\\
\bottomrule
\end{tabular}
\end{center}
All differences are nonnegative by $l+m_0+2j\le\eta+1$.
Subtracting the reference parent and taking absolute value
verifies each row. The upper labels removed are the last
$2j$ on their side and the lower labels removed are the first
$2j$ measured from $\xi$. The remaining upper labels start
at $\xi+l=(\xi-j)+(l+j)$, the remaining lower labels at
$\xi-l-2j=(\xi-j)-(l+j)$. In the difference column one
removes the first and last $j$ positions on each side.
This verifies both set decompositions.

Apply Lemma~\ref{lem:shuffle} to each row, using cost at most
four in all at each parent of
\begin{equation}\label{eq:slidecost}
      [\alpha-2j,\alpha+j]\cup[\beta-2j,\beta+j].
\end{equation}
The sum of the parents used is even. Indeed, the original
noncentral label sum $2(m_0+2j)\xi$ and the new one
$2m_0(\xi-j)$ are even, as are both noncentral difference
sums. Subtraction and Lemma~\ref{lem:pay} give the claim.

Suppose both old bases are still available, and
$\alpha<\xi-j<\beta$. Choose an old base $p$ for the
old center so the remaining $V$ contains an even number of
entries above $\xi-j$. Choose $\alpha$ if that count before
removal is even and $\beta$ otherwise. We have removed $4j$
requests of even sum and one with parity $\alpha$. By
\eqref{eq:center}, $|V|=2m_0$ and $\Sigma V$ is even.
So $V+\{\alpha-j\}$ satisfies \eqref{eq:center} for the new
parameters. Provided $m_0\ge1$ and the new offsets of $V$
are smaller than $l+j$, a solution of that new problem
gives a payment for its noncentral cells using $V$ alone
by Lemma~\ref{lem:centerout}. Add the four rows and the old
center triple $(p,\xi,\eta)$. This proves the validity of
the shift, including removal of the temporary request.

\lead{Checking a shift by hand.}
To illustrate only the interval calculation, take $\xi=30$,
$\alpha=10$, so $\eta=20$ and $\beta=50$. Take $l=5$,
$m_0=3$ and $j=2$. The seven original cells have indices
$5,\ldots,11$. The three retained cells have indices
$7,8,9$ with the new label center $28$. Before changing
the centers, the four rows above remove the following
positions, in order of increasing $i$.
\begin{center}
\begin{tabular}{ccc}
\toprule
Labels & Differences & Parent\\
\midrule
$40,41$ & $10,9$ & $50$\\
$38,39$ & $30,31$ & $8$\\
$25,24$ & $15,14$ & $10$\\
$23,22$ & $25,26$ & $48$\\
\bottomrule
\end{tabular}
\end{center}
Among noncentral positions this leaves labels $19,20,21$
and $35,36,37$ and differences $11,12,13$ and $27,28,29$.
Each list is indeed a pair of intervals with offsets $7,8,9$.
The old center used label $30$, whereas the temporary center
would use $28$. They have the same difference $20$. Deleting
the temporary triple is therefore essential to the count.
\pfref{\code{Network.wing\_parity}, \code{Network.center\_out},
\code{Network.labels\_cut}, \code{Network.lengths\_cut},
\code{Network.bill\_cut}, \code{Network.recentered}
and \code{Network.pay\_shift}.}

\subsection{The supply invariant}

For an integer $r\ge1$ we require both bases $z\in\{\alpha,\beta\}$
to satisfy the inequalities
\begin{equation}\label{eq:credit}
   D(z-r+x)\ \ge\ 30\,000\,000-10\,000\,000\,\frac{x}{r}
                      \qquad(0\le x\le2r).
\end{equation}
This is an inequality at every integer $x$. In particular
there are at least $10^7$ requests at every member of
$\mathcal N(r)$.

\begin{lemma}[Sliding intervals]\label{lem:sliding}
If the center conditions hold, $l\ge10r$, $D$ is supported
on $\mathcal N(2r)$, and \eqref{eq:credit} holds, all cells
and the center can be paid.
\end{lemma}
\begin{proof}
Induct on the positive integer $r$. If $r<8$, use the
small-radius case at the end of Section~\ref{sec:peel}
with $w=2r$. Its supply condition holds because
$K_{2r}\subseteq\mathcal N(r)$.

For $r\ge8$ apply Lemma~\ref{lem:round} with
$w=w_0=2r$ and $K=512$. All remaining requests have offset
at most $r$. Within $\mathcal N(r)$ the loss is at most
$204100$ and occurs only on $K_{2r}$. Denote the new start
and length by $l_1,n_1$. We have $l_1\ge l$ and at least
$9\cdot10^6$ remaining requests per site on $\mathcal N(r)$.
The $r$ sites $\alpha,\ldots,\alpha+r-1$ alone give
$2n_1+1\ge9\cdot10^6 r$.

Set $j=\floor{r/4}$, so $r/8\le j\le r/4$.
Then $n_1=m_0+2j$ with $m_0\ge1$ and $\eta\ge l_1\ge10r$.
Use the shift just proved at $l_1$. Both intervals in
\eqref{eq:slidecost} lie in $\mathcal N(r)$, so the cost is
available and both old bases still have positive count.
The center choice is valid since $\eta>j$.
Put $r'=r-j$. Remaining requests have new offset at most
$r+j\le2r'$, and $l_1+j\ge10r'>2r'$. The temporary request
has offset zero.

We verify \eqref{eq:credit} at the shifted bases, which
is the key estimate. The left endpoint $z-r$ of each old
interval is also $(z-j)-r'$, so the parameter $x$ for a
retained site has not changed. Its total loss in the
reduction, the four strips and the center choice is at most
$204100+4+1<300000$.
For $2x<r$ there is no loss at all. Indeed the site lies
strictly to the left of $z-r/2$. The radius $z_{2r}$
in \eqref{eq:keep} is at most $r/2$, the extra interval
$[\alpha,\alpha+r]$ is to the right of its base, and the
strips reach left by at most $2j\le r/2$. The other base
is $2\eta\ge20r$ away. Neither base itself is in this
left portion.
For $2x\ge r$ the required count decreases by
\[
      10^7 x\left(\frac1{r-j}-\frac1r\right)
          =\frac{10^7 xj}{r(r-j)}
          \ge\frac{10^7}{16}>300000 .
\]
Thus the shifted multiset, including the temporary request,
satisfies the invariant. Apply induction at $r'<r$. The
shift argument removes the temporary center and restores
the old one, and the prefix already paid in the reduction
completes the solution.
\end{proof}

\subsection{Entering the sliding intervals}

\begin{proof}[Proof of Lemma~\ref{lem:middle}]
We start with $\xi=c,\alpha=a$, the cells $[1,t+1)$ and
the multiset $V$ in that lemma. It satisfies the center
conditions. Every allowed location has offset at most $2M$.
To see this, the ground, plain and external locations lie
between zero and $M+\tau$, and the high ones are between
$P-2a$ and $P+k$. Also $\sigma\le3$.

First make the multiplicities at external labels even.
Take one occurrence of each external $p$ of odd multiplicity.
Since $p\ge2u$ and both $p$ and $a$ are even, the indices
$x=(p-a)/2$ are distinct integers between $1$ and $M$.
The one-step cycle $x\to-x$ can be realized by
$p=a+2x$. Use these cycles in the first $M$ cells, and the
auxiliary replacement of Section~\ref{sec:peel} with
$z_0=\tau,K=d$, valid since $M\le d\tau$. Its cost is at
most $4d$ per parent in $\mathcal N(\tau)\subseteq\Rsv$.
These auxiliary parents are not external. The new start
is $l=M+1$. The loss on $\Rsv$ is at most $4d+1$, so
a supply of $20d$ remains. Counts outside the reserve were even
initially and have not changed.

For the next reductions we need supply only on
\[
    K_w^+= K_w\ \cup\
           \bigl(\mathcal N(w)\cap\mathcal N(\floor{a/10})\bigr).
\]
Take $w=12a$. Every reserved nonexternal label is in
$\mathcal N(w)$ by the definitions of ground and roof.
Thus all multiplicities off $\mathcal N(w)$ are even.
Also $K_w^+\subseteq\Rsv$. Indeed $z_w\le a/10$,
$[\alpha,\alpha+h_w]=[a,7a]$, and both regions of
radius $a/10$ are reserved.
Apply Lemma~\ref{lem:round} with $w_0=2M$ and $K=d$.
The required $4M\le d z_w$ follows from
$z_w\ge a/256$ and $ad\ge10^{36}u$, with $M=2^{42}u$.
This leaves all requests within radius $6a$.

Replace $w$ by $6a$. While $w>\floor{a/10}$ apply
Lemma~\ref{lem:round} with $w_0=w,K=512$ and then
replace $w$ by $h_w$. At most seven more rounds suffice since
$6a\le2^7\floor{a/10}$ for $a\ge10^9$.
In each round the next required set $K_{h_w}^+$ lies
in $K_w^+\cap\mathcal N(h_w)$, so the loss estimates on
the retained sites apply. Their supply is at least
\[
       20d-(200000+8d+4)-7\cdot204100 > 30\,000\,000 .
\]
This bound also ensures availability before each round.
For the final $r=w\le\floor{a/10}$, $K_r^+$ contains
$\mathcal N(r)$, giving \eqref{eq:credit}. The current
start is at least $M+1>120a$, hence at least $10r$.
Invoke Lemma~\ref{lem:sliding} and add the payments of the
removed prefixes. This uses exactly $V$.
\end{proof}
\pfref{\code{Network.credit\_shift}, \code{Network.Sliding.advance},
\code{Network.after\_shrink}, \code{Network.slide\_solver},
\code{Network.start\_slide}, \code{Network.first\_round}
and \code{Network.middle\_pay}.}

\blockpart{Matching near the boundary}{part:boundary}
\section{Reducing the boundary to two sets of indices}\label{sec:bound}

We turn to Lemma~\ref{lem:boundary}(i). Put
$\mathcal J=[1,J_0]$ and write $\overline x=P-x$.
In this part a label and its \emph{reference difference} are
$x$ and $\overline x$ whenever $0\le x\le P$.
A pair of these slots can be used later for routing as long
as both are free. Having many such pairs lets us resolve the
places where just one slot of the pair is available.

We first make every difference from $N-20a$ to $N$ occupied.
Then we make occupancy of label $x$ and of difference
$\overline x$ agree for $x\in\mathcal J$. We use $X,Y$
for the current sets of occupied labels and differences,
updating them after each step. All payments in this part are
supported on $\Rsv$. Costs are per parent. Each added triple
increases both cardinalities by one.

\subsection{The largest differences}

Suppose $X,Y$ initially satisfy the spectrum conditions.
We will pay every missing $N-t$ for $0\le t\le20a$ at cost
at most $6000d$. The cases $t=0,\sigma$ never occur since
the corresponding differences are already present. For all
other $t$ we give a pair (parent, label), and use just those
pairs for which the difference is missing. We use that
$10^6\floor{x/d}\le a$ for $0\le x\le20a$,
which follows from $d\ge10^9$.

\lead{First range, $1\le t<a/2$.}
Writing $t=32v+i$, $0\le i<32$, put
\[
       j=\floor{v/d},\qquad t'=t-32j,\qquad
       S_\sigma=\{\sigma,\sigma+4,\sigma+12\}.
\]
For $v$ not a positive multiple of $d$ use
\begin{equation}\label{eq:topfirst}
 \begin{cases}
  (32j,N-t') & i\notin S_\sigma,\\
  (N-32j-h_i,t'-h_i)& i\in S_\sigma,
 \end{cases}
 \qquad
 h_i=\begin{cases}\sigma+4&i=\sigma,\\ \sigma&i\ne\sigma.\end{cases}
\end{equation}
These pairs give difference $N-t$. The first parent is on the
ground and the second on the roof, since $32j+1100\le a/100$.
A high label $N-t'$ has $0<t'<a/2$ and its depth $t'$ from
$N$ has residue outside $S_\sigma$. It avoids all allowed
locations. A low label has residue $28,4,12$, respectively,
in the three special cases. It is positive. In the first case
$v=0$ would force $t=\sigma$, which is excluded, and for
$v\ge1$ we have $v-j\ge1$. In the other two cases positivity
is immediate. Thus each low label lies strictly between $0$
and $a/2$, avoiding the ground and $\sigma$.

Here is the reason for excluding a row. The sequence
$v-\floor{v/d}$ is nondecreasing with a repeat precisely when
the later index is a positive multiple of $d$. Off these
indices it is strictly increasing. Hence the high labels
are distinct. For the low ones the residue first determines
the special case, then the value determines $v-j$ and $v$.

For the omitted rows $v=jd>0$, put $r=(i-\sigma)\bmod32$ and
\[
 h'_i=\begin{cases}
      \sigma+12 & r=0,4,\\
      \sigma+4 & r=2,3,12,28,\\
      \sigma   & \text{otherwise}.
       \end{cases}
\]
Use instead
\begin{equation}\label{eq:topskip}
   \bigl(N-32j-32(i+1)-h'_i,\quad t'-32(i+1)-h'_i\bigr).
\end{equation}
The first coordinate is a reserved roof label of depth at
most $32j+1100$. The second is positive since
$t'\ge32(d-1)>50000$. It is below $a/2$. Its residue
$i-h'_i$ avoids $0,2,3,4,12,28$ modulo $32$. Indeed in the
first branch the possible residues are $20,24$, in the
second they are $30,31,8,24$, and in the third we excluded
the six residues. Thus it avoids both the old labels and
the other low labels. Within a row this new label equals
$32j(d-1)-31i-32-h'_i$, which decreases strictly with $i$
because the changes of $h'_i$ are at most $12$. Different
omitted rows have starting values separated by $32(d-1)$,
greater than the spread $31\cdot31+12$ within a row.
This proves injectivity in the first range.

A fixed ground parent in this range determines $j$.
A fixed roof parent determines $32j$ up to an interval
of length $1100$, hence allows at most $36$ values of $j$.
For each $j$ at most $32d$ values of $t$ occur. Thus no
parent is charged more than $2000d$ times.

\lead{Second range, $a/2\le t<8a$.}
Set $p=32\floor{(8a-t)/(1024d)}$ and use
$(p,N-(t-p))$. The parent belongs to the ground.
Since $0\le p\le a/100$, the depth satisfies
$a/3\le t-p<8a$. This avoids all roof locations, whose
depths are at most $a/100$ or at least $k-a/10$, and also
avoids $N$. The depth increases strictly because $p$ does
not increase. It exceeds every high-label depth from the first
range. In fact if $t_0<a/2$ is in that range and $t_0<a/3$,
this is immediate. Otherwise
$(8a-t)/1024\le t_0/32$, so $p\le32\floor{t_0/(32d)}$
and $t-p>t_0-32\floor{t_0/(32d)}$.
The multiplicity at a parent is at most $1024d$.

\lead{Third range, $8a\le t\le20a$.}
Set $v=\sigma+32\floor{(20a-t)/d}$ and use
$(N-v,t-v)$. This is a roof parent and
$7a<t-v\le20a$, disjoint from the allowed locations and
the preceding low labels. The label increases strictly and
each parent is used at most $d$ times.
All three ranges combined cost at most $6000d$ per parent.

Denote the resulting occupied sets again by $X,Y$.
The newly used labels belong to $[1,20a]$ or $(P,N]$.
Consequently if $x\in\mathcal J$ then
\begin{equation}\label{eq:aftertop}
\begin{aligned}
 x\in X      &\ \Longrightarrow\ x\in[1,20a]\cup\mathcal O\cup\mathcal A,\\
 \overline x\in X &\ \Longrightarrow\ x\le2a,\\
 x\in Y      &\ \Longrightarrow\ x\text{ is short},\\
 \overline x\in Y &\ \Longrightarrow\
     x+k\le20a\ \text{or}\ x\in\mathcal O\ \text{or}\ x+k\in\mathcal A .
\end{aligned}
\end{equation}
The converse in the last line holds for the first alternative.
The implications follow by Definition~\ref{def:spectrum},
the ranges for the roof and the fact that the two ends of the
boundary are disjoint. In particular $[P,N]\subseteq Y$.
\pfref{\code{Network.spare\_spec} (in the \leanmodule{Network.Rows}), \code{Network.first\_inj},
\code{Network.ceil\_inj}, \code{Network.ceil\_cost},
\code{Network.top\_matching} and \code{Network.Spectrum.raise}.}

\subsection{Two geometric exclusions}

Here are two useful facts about the distant labels.
\begin{lemma}\label{lem:separated}
For $p,q\in\mathcal D$ one cannot have
$4.31u\le p-q\le4.39u$. Moreover, every distant label
within $10u$ of $50u$ or of $100ju$ for $1\le j\le6$
is in the corresponding cluster.
\end{lemma}
\begin{proof}
All cluster, grid and upper labels are within $u/1000$
of an integral multiple of $u$. So are the labels of
$\mathcal F$ from the first alternative of \eqref{eq:geo}.
In its second alternative both $2W$ and $u$ are powers of
two with $u\mid 2W$. If $|\delta|\ge u$ then $u\mid\delta$,
and the tolerance $10a$ is at most $u/1000$. Otherwise
$|\delta|=u/2$ or $|\delta|\le u/4$. These exceptional
labels lie within $u$ of $2W$. They are within $0.005u$
of a half-integral multiple of $u$, or within $0.26u$
of an integral multiple. Two exceptional labels differ
by at most $2u$. If at least one of two labels is within
$0.001u$ of an integral multiple, the difference is within
$0.006u$ of a half-integral multiple or within $0.261u$
of an integral multiple. Neither permits the indicated range.
For the second assertion, all other types of distant labels
are above $1000u$ and consecutive cluster centers are at
least $50u$ apart.
\end{proof}

\subsection{Balancing low labels against long differences}

For $x\in\mathcal J$ there are two discrepancies to correct.
If $x\notin X$ and $\overline x\in Y$, use the free label
$x$ and produce a new short-side difference $y$. If
$x\in X$ and $\overline x\notin Y$, use the high label
$\overline y$ to produce $\overline x$. We give a common
choice of a reserved site $p$ and the coordinate $y$.

Put
\[
          B(x)=1024\floor{(2M-x)/d}.
\]
In the following table use the first applicable row. The
third and fourth rows are the remaining cases with $x\le10u$.
All congruences in the table are modulo $1024$.
\begin{center}
\begin{tabular}{clll}
\toprule
Row & Condition & $p-B(x)$ & $y$\\
\midrule
0 & $x+k\le20a$ & $50u$ & $p-x$\\
1 & $x<5u$ & $a$ & $x-p$\\
2 & $x\le10u$, residue outside $\{10,11\}$ & $2u$ & $x-p$\\
3 & $x\le10u$, residue in $\{10,11\}$ & $3u$ & $x-p$\\
4 & otherwise & $2u$ & $x-p$\\
\bottomrule
\end{tabular}
\end{center}
By \eqref{eq:aftertop}, $1\le x\le M+\tau$.
Lemma~\ref{lem:scale} gives $0\le B(x)\le\tau$, so the
parents are reserved. Within any one row $y$ is strictly
monotone since $B(x)$ is nonincreasing, and a fixed parent
occurs for at most $d$ different arguments.

We give the range checks. Row 0 gives $y\in[49u,51u]$.
In row 1, $x$ is either at most $20a$ and greater than
$20a-k$, or within $11a+\tau$ of $2u$ or $3u$.
Hence $y\in[8a,20a]$ or
$y/u\in[1.95,2.05]\cup[2.95,3.05]$.
Rows 2 and 3 require $x\in\mathcal O$, and give respectively
\[
   4.32u\le y\le4.36u,\quad y\bmod1024\notin\{10,11\},
   \qquad
   3.32u\le y\le3.36u,\quad y\bmod1024\in\{10,11\}.
\]
In row 4 some $q\in\mathcal D$ has $x\le q\le x+11a$.
Thus $1.99u\le q-y\le2.01u$. If $q$ is in the cluster
at $50u$ then $47u\le y<49u$. Otherwise $y>51u$ by
Lemma~\ref{lem:separated} and the cluster list.
These ranges are disjoint across rows. In every row
$2a<y\le M-u$.

For the first discrepancy the triple is $(p,x,y)$.
We check $y\notin Y$. The small subcase $y\le20a$ in
row 1 cannot occur here, because $\overline x\in Y$ and
$x+k>20a$ require $x\in\mathcal O$ or $x+k\in\mathcal A$.
The other row 1 ranges are disjoint from all short differences.
Rows 2 and 3 avoid $\mathcal E$ by their residues and are
outside the other short ranges. Row 0 cannot have
$y=q'-z$ with $q'\in\mathcal D,z\in\mathcal P_0$, since
$q'$ would be within $10u$ of $50u$ but strictly above
that cluster. In row 4 such an equality would imply
\[
       q'-q=z-(q-y)\in[4.33u,4.36u],
\]
contrary to Lemma~\ref{lem:separated}. This also explains
why the extra sites in \eqref{eq:geo} were restricted.
By \eqref{eq:aftertop}, $y$ is free.

For the second discrepancy, row 0 is impossible since its
long difference is already filled. The triple is
$(p,\overline y,\overline x)$ because $y=x-p$.
Here $\overline y\notin X$ follows from $y>2a$ and
\eqref{eq:aftertop}. The two discrepancy types consume
disjoint labels and disjoint differences since the two
ends are separated. Each type costs at most $5d$ at any
parent. We have reached
\begin{equation}\label{eq:balanced}
         x\in X\ \Longleftrightarrow\ \overline x\in Y
                           \qquad(x\in\mathcal J)
\end{equation}
at a total cost so far of at most $6010d$.

Two further facts will be used to certify free positions.
For $x\in\mathcal J$ an occupied low label $x$ satisfies
either the first or last right-hand condition of
\eqref{eq:aftertop}. And if $\overline x\in X$ or $x\in Y$,
then $x$ belongs to the set $\mathcal R_0$ defined by
\begin{equation}\label{eq:rear}
 \mathcal R_0=[1,10u]\cup[49u,51u]\ \cup\
 \bigcup_{q\in\mathcal D}
 \bigl((q-[6.31u,6.39u])\cup(q-[1.96u,2.04u])\bigr).
\end{equation}
Indeed, the original high labels and short differences satisfy
this by \eqref{eq:aftertop}, and the ranges for $y$ above give
it for the new entries. In particular
$\mathcal R_0\subseteq[1,M-u]$.
\pfref{\code{Network.Distant.separate}, \code{Network.Task.hit},
\code{Network.land\_inj}, \code{Network.pay\_out},
\code{Network.pay\_in} and \code{Network.Spectrum.exchange}.}

\section{From unmatched slots to permutation routing}\label{sec:ports}

\subsection{The ends and their connections}

Use $X,Y$ as they stand after \eqref{eq:balanced}. Define
\begin{align*}
 A_+&=\{x\in[-k,J_0]:\overline x\notin X,\
                       (x\le0\ \text{or}\ x\in Y)\},\\
 A_-&=\{x\in\mathcal J:\overline x\in X,\ x\notin Y\},\\
 T&=\{z\in\mathcal J\cup\overline{\mathcal J}:
                          z\notin X,\ \overline z\notin Y\}.
\end{align*}
Here $\overline S=\{P-x:x\in S\}$. Think of $A_+$ as
unmatched high labels expressed by their depths, and of
$A_-$ as unmatched low differences. The remaining labels and
differences are respectively
\begin{equation}\label{eq:endsets}
         \overline{A_+}\ \dot\cup\ T,\qquad
          A_-\ \dot\cup\ \overline T .
\end{equation}
Indeed a free low label has its complementary high difference
free by \eqref{eq:balanced}. For a high label
$\overline x$ with $x\in\mathcal J$ the four possibilities
for occupancy of $\overline x,x$ give a member of $A_+$,
a member of $A_-$, a free pair, or no free slot.
For $-k\le x\le0$ there is no low difference and the high
label, if free, is counted in $\overline{A_+}$.
All differences in $[P,N]$ were filled at the start.
Since $|X|=|Y|+1$, \eqref{eq:endsets} gives
$|A_+|=|A_-|$. Moreover $A_+\cap A_-=\varnothing$,
neither $-k$ nor $0$ belongs to $A_+$, and every positive
index in $A_+\cup A_-$ belongs to $\mathcal R_0$.

We describe a device using only the triples of
Lemma~\ref{lem:pay}. Put $A=A_+\cup A_-$.
An \emph{address} $f$ is an injection of $A$ into the integers.
A connection at $f$ uses additional sets of low and high
depths $S_l,S_h$. Its payment has projections equal to the
multiset sums
\begin{equation}\label{eq:tie}
\begin{array}{ll}
 \text{labels}     & \overline{f(A_+)} + S_l+\overline{S_h},\\
 \text{differences}& f(A_-)+\overline{S_l}+S_h .
\end{array}
\end{equation}
It will suffice to obtain a connection at the identity with
$S_l\cup\overline{S_h}\subseteq T$ and the low and high
locations disjoint. The unused part of $T$ then takes a
reference payment at $P$.

\begin{lemma}[One layer]\label{lem:layer}
Suppose a connection has been obtained at an address $g$.
One can prepend a change from $f$ to $g$ with intermediate
values $z_i$, $i\in A$, by charging
\begin{equation}\label{eq:coins}
                   z_i-f(i),\qquad z_i-g(i).
\end{equation}
Here $z_i\le P$, $g(i)\ge0$ on $A_+$ and $f(i)\ge0$ on
$A_-$. The required new low depths are the distinct $z_i$,
and new high depths the distinct $g(i)$. Each new set must
be disjoint from the previous set of its own kind. The same
rule holds for changing only some indices, leaving the others
unchanged and charging nothing for them.
\end{lemma}
\begin{proof}
For $i\in A_+$ add the triples
\begin{equation}\label{eq:run}
 (z_i-f(i),\ \overline{f(i)},\ \overline{z_i}),\qquad
 (z_i-g(i),\ z_i,\ g(i)).
\end{equation}
Both subtractions have nonnegative difference in the displayed
order of label minus parent. The old connection already
contains the label $\overline{g(i)}$, so the pair
$\overline{g(i)},g(i)$ is now internal. For $i\in A_-$
interchange $f$ and $g$ in these two triples. The prior
connection contains $g(i)$ as a difference, giving the same
new internal pair. Adding the projections yields \eqref{eq:tie}
at $f$. An unchanged index can keep its old contribution.
\end{proof}

In particular, to terminate a sequence of layers, suppose
$f(A_-)=f(A_+)+v$ for a fixed $v$. Use \eqref{eq:run}
only on $A_+$ with $g(i)=f(i)+v$. This pays the terminal
differences $f(A_-)$ directly, adding the low depths $z_i$
and no high depths. We refer to this as the final connection.
\pfref{\code{Network.BalancedEdge.labels},
\code{Network.BalancedEdge.lengths}, \code{Network.Tie.layer},
\code{Network.Tie.some\_layer} and \code{Network.Tie.finish}.}

\subsection{Small indices}

For each $x\in A$ with $x\le15a$, make a preliminary change
from $x$ to a new positive address. Recall that $-k<x\ne0$.
The parameters $j_0,v$ depend on the sign and size of $x$
as follows.
\[
\begin{array}{c|ccc}
        & x>0 & x<0,\ 2x\le-k & x<0,\ 2x>-k\\ \hline
 j_0    & 1   & 3 &5\\
 v      & x   & x+k &-x
\end{array}
\]
Set $i=\floor{v/d}$, $j=j_0+(i\bmod2)$ and define
\begin{equation}\label{eq:entry}
\begin{aligned}
  t_x&=100ju+\begin{cases}-2i&j_0=1,3,\\2i&j_0=5,\end{cases}
   & z_x&=x+t_x,\\
  s_x&=3u+1024i,& g(x)&=z_x-s_x .
\end{aligned}
\end{equation}
Here $1\le v\le15a$, so $1024i\le\tau$ and $2i<v$.
The two charges are $t_x$ in a cluster and $s_x$ at a gate.
A given charge of either kind determines $i$ once $j$ is
fixed, and $v$ then varies over at most $d$ positions.
The total cost is at most $12d$ for the six choices of $j$
and the two kinds of charges.

We check the injections and the vacancy of all new pairs.
We have
\[
    |z_x-100ju|\le20a,\qquad
    |g(x)-(100j-3)u|\le20a .
\]
Thus equality within either list implies equal $j$, hence
the same $j_0$ and the same parity of $i$. For equal $i$ the
formulas are translations of $x$. For two different values
of $i$ with gap $s\ge2$, the two arguments differ by at
least $(s-1)d+1>1026s$, which exceeds the magnitude of
the change in the translation. Both lists are injective.

The low depth $z_x$ is between $90u$ and $610u$. Neither
$z_x$ nor $z_x+k$ is distant. To check this it suffices by
Lemma~\ref{lem:separated} to test the cluster at $100ju$.
In the first case both coordinates are strictly above that
cluster. In the second, $z_x$ is below the cluster by at
least $k/2$ measured from its center, while $z_x+k$
is strictly above the center. In the third, $z_x$ is
strictly below the center and $z_x+k$ exceeds it by at
least $k/2$. These statements use $2i<v$ and the indicated
side of each cluster. Thus $z_x$ fails both conditions for
an occupied low label following \eqref{eq:balanced}.
So $z_x\in T$.

Next $g(x)$ is outside $\mathcal R_0$. Indeed if it belonged
to either of the translated intervals in \eqref{eq:rear},
the corresponding $q$ would have to be in the cluster
at $100ju$. But $q-g(x)$ is within $\tau+20a$ of $3u$,
whereas the allowed distances are close to $2u$ or $6.35u$.
The two initial intervals of \eqref{eq:rear} are also disjoint
from this range. Hence $\overline{g(x)}\in T$.
Also $g(x)$ cannot coincide with any unchanged address.
We may use Lemma~\ref{lem:layer} on exactly the small indices.

\subsection{Packing the addresses}

After \eqref{eq:entry}, every address $x$ lies in $[15a,M-u]$
and is in one of the following regions. We list two translations
$T_j,H_j$ for each region.
\begin{center}
\begin{tabular}{clll}
\toprule
$j$ & Region condition & $T_j$ & $H_j$\\
\midrule
$0$ & $x\le700u$ & $0$ & $0$\\
$64$ & $62G-10u\le x\le66G+10u$ & $0$ & $59G$\\
$1024$ & $x\ge1022G-10u$ & $0$ & $1013G$\\
Other & $|x-jG|\le10u$ & $10^4ju$ & $(j-1)G$\\
\bottomrule
\end{tabular}
\end{center}
The last row uses $1\le j\le61$ or $67\le j\le1021$.
For the coverage, the preliminary addresses are in region
zero. Every other address is in \eqref{eq:rear}. The first
two intervals and the translates from clusters lie in
region zero. A translate from an upper interval belongs to
region $1024$ since $1024\cdot10^4u+8u<2G$.
The translates from the grid or from a point within $u/1000$
of a multiple of $G$ are within $10u$ of that multiple.
Finally, in the second case of \eqref{eq:geo} we have
$2W=64G$. Either $G\mid\delta$, giving the same conclusion,
or $|\delta|\le G/2$ and we are in region 64.
This exhausts the list.

Put $p(x)=x-T_j-H_j$. This is an injection into $[0,W)$.
The images in the first three rows are respectively contained
in $[0,700u]$, $[2G,8G]$ and $(8G,12G]$. Those in the last
row are within $10u$ of $G-10^4ju$, so are above $700u$,
below $2G$, and mutually disjoint. This uses $G=2^{32}u$.
The use of two translations allows the differences in each
layer to belong to the reserved set.

For $0\le x\le2M$ put $s(x)=32\floor{x/d}$.
Then $0\le s(x)\le\tau$, $s(x)$ is nondecreasing and
takes any fixed value at most $d$ times. Apply the following
three layers to every address, writing $p=p(x)$ and
$O_*=3M-a$. Each row gives the new address and the intermediate
low depth for Lemma~\ref{lem:layer}.
\begin{center}
\begin{tabular}{cll}
\toprule
Layer & New address & Low depth\\
\midrule
1 & $M-a+x$ & $M+x+s(x)$\\
2 & $2M-a+p$ & $2M-a+x-T_j+s(x)$\\
3 & $O_*+p$ & $O_*+p+s(p)$\\
\bottomrule
\end{tabular}
\end{center}
Subtracting the previous and new addresses from each low
depth gives respectively
\begin{align*}
      &M+s(x),\quad a+s(x),\\
      &M-T_j+s(x),\quad H_j+s(x),\\
      &M+s(p),\quad s(p).
\end{align*}
All are ground, grid or upper labels by their parity, the
multiples of $32$ and the table. Their costs are at most
$2d,2050d,2d$ per layer respectively. For the middle row,
fix each of at most $1025$ indices $j$ before using the
multiplicity bound on $s(x)$.

In the first and third layers, low-depth injectivity follows
by adding a nondecreasing function to the argument. In the
middle layer the same proof works within one region.
Different regions in increasing order of $j$ have a gap
of at least $G-710u>20\,000\,000u$ in their original
coordinates. This exceeds the possible change of $T_j$,
which lies between $0$ and $10\,240\,000u$.
All high depths are injective by the packing just proved.
The low and high depths of the three layers lie, row by row, in
\[
  [M+a,2M-a),\qquad [2M-a,3M-a),\qquad [O_*,O_*+2W).
\]
For example $x\le M-u$ and $s(x)\le\tau$ give the two
strict upper bounds in the first and second rows, while
$x-T_j=p+H_j\ge0$ gives the second lower bound.
Every depth in $[M+a,\rho-2a]$ gives a free pair of either
kind. It is in $\mathcal J$ and exceeds the low-label
bound $M+\tau$ and the bound $M-u$ for \eqref{eq:rear}.
Thus all these layers use free pairs, disjoint by row and
disjoint from the preliminary layer.
\pfref{\code{Network.SmallEnd.near\_low}, \code{Network.SmallEnd.inj},
\code{Network.Rear.end}, \code{Network.pack\_inj},
\code{Network.ramp\_one}, \code{Network.ramp\_two},
\code{Network.ramp\_three} and \code{Network.connect\_ports}.}

It remains to connect two equal-sized sets of addresses on
$O_*+[0,W)$, using auxiliary depths between $O_*+2W$
and $\rho-2a$. The cost at this stage must be bounded by
a constant times $d$, uniformly in $h=\log_2 W$.

\section{Routing at constant cost per reserved parent}\label{sec:router}

This section constructs the set $\mathcal F$ promised in
Section~\ref{sec:map}. We separate two questions. A permutation
network specifies which changes of address suffice for all
possible pairings. The arithmetic of one matching layer
determines how many parents and how many copies of each are
needed to realize those changes.

\subsection{The binary network}

Use the lanes $[0,W)$, where $W=2^h$. A switch at bit $i$
changes any individual lane by $0$ or $\pm2^i$, with the
whole new list of lanes still injective.
We use the following form of the Bene\v{s} construction
\cite{Benes}.
\begin{lemma}\label{lem:benes}
Any two injections of a finite set into $[0,2^h)$ can be
joined by a sequence of injections whose successive changes
are switches at bits
\begin{equation}\label{eq:benes}
     h-1,h-2,\ldots,1,0,\quad 0,1,\ldots,h-2,h-1.
\end{equation}
For $h=0$ the sequence of changes is empty.
\end{lemma}
\begin{proof}
Complete the injections to bijections by adding the same
number of dummy entries to both and matching the respective
unused lanes in any order. At the end restrict the whole
sequence to the original entries.

For full lists argue by induction on $h$. When there is
one lane there is nothing to do. For $2m=2^h$ lanes reduce
both the initial and final positions modulo $m$. Form a
bipartite multigraph between two copies of $[0,m)$, with
one edge per entry from its initial to its final reduced
position. Each vertex has degree two. Each component is
an even cycle, possibly two parallel edges. Alternately color
the cycle edges red and blue. Thus each color has exactly
one entry at each reduced position on each side.
Move the red entries to the lower half of their initial
columns and the blue entries to the upper half. Each move is
$0$ or $\pm m$. Do the corresponding operation on the final
columns. The two half-size problems can now be solved in
parallel by induction, translating upper-half lanes by $m$.
The initial operation and the inverse of the final operation
give the two outer switches in \eqref{eq:benes}.
\end{proof}

The formulation with a bipartite multigraph also explains
the use of an ordinary system of distinct representatives in
the formal proof. Any $j$ reduced input columns have $2j$
incident entries, and at most two can go to any one reduced
output column. Hence at least $j$ output columns are available.
A perfect matching gives the red entries and its complement
gives the blue entries.

Let $f:A\to[0,W)$ be the initial lane assignment from
Section~\ref{sec:ports}. Choose an injective final assignment
$g$ with
\[
   g(A_+)\subseteq[0,W/2),\qquad g(A_-)=g(A_+)+W/2 .
\]
This is possible since $2|A_+|=|A|\le W$.
A direct implementation of \eqref{eq:benes} has $2h$ layers.
The next construction groups many switches into one layer.
\pfref{\code{Network.match\_half}, \code{Network.split\_layout},
\code{Network.arrange}, \code{Network.partial\_run} and
\code{Network.paired\_layout}.}

\subsection{A single physical layer}

Use an origin $B_*$ and move to origin $B_*+16W$.
For each entry, let $x,y$ be its incoming and outgoing lanes,
so its actual addresses are $B_*+x$ and $B_*+16W+y$.
We seek distinct low depths $B_*+z$ with $16W\le z<32W$.
The high depths $B_*+16W+y$ are already distinct.
By \eqref{eq:coins} the two charges are
\begin{equation}\label{eq:device}
                  z-x,\qquad z-16W-y .
\end{equation}
Both depth sets are inside $B_*+[16W,32W)$.
The next layer uses the next disjoint interval of the
same length. Put
\[
          b_0=\floor{a/10^8}.
\]
By Lemma~\ref{lem:scale}, $b_0\ge2^{\ceil{h/8}}$.
Also $a\le2\cdot10^8 b_0$, so
$b_0d\ge10^{36}u/(2\cdot10^8)\ge10^{10}W$.
Consequently $s(x)=32\floor{x/d}\le b_0$ on $[0,W)$.

\lead{An individual bit.}
For a switch at bit $i$ let $v=a$ for $i=0$, and $v=2W$
otherwise. Take
\[
                        z=16W+v+s(x)+x .
\]
It is strictly increasing with $x$ and in $[16W,32W)$.
The two charges become
\[
                 16W+v+s(x),\qquad v+s(x)+x-y.
\]
For the first reserve all even points in
$[16W+v,16W+v+b_0]$. They are within $u/1000$ of a
multiple of $G$ and in $[W/2,M-u]$.
For $i=0$ the second charge lies in $[a/2,7a]$,
including when $x-y$ is odd. For $i>0$, reserve the even
points in $[2W+\delta,2W+\delta+b_0]$ for
$\delta=0,\pm2^i$. These satisfy \eqref{eq:geo}.
This uses at most $4(b_0+1)\le1000b_0$ additional sites.
The first charge has multiplicity at most $d$.
The second has multiplicity at most $3d$ by fixing $x-y$
and using the bound for $s(x)$. We allow $6d$ per parent
for the layer.

\subsection{Many consecutive bits in one layer}

Consider changes of the form
\begin{equation}\label{eq:digit}
  y-x=rt_0,\qquad |r|\le k_0,\qquad 1\le k_0\le b_0,\qquad
  2\mid t_0,\quad t_0\ge2,\quad 10^6 k_0t_0\le u .
\end{equation}
The input and output lane assignments are injections, and
$r$ may vary from one entry to the next. We want a common
small set of possible charges fixed in advance.

\begin{lemma}[Choice of a box]\label{lem:box}
There are integers $j_1\ge k_0$, $l_1\ge1$ with
\[
   2l_1\le t_0,\qquad b_0\le j_1l_1\le3b_0,\qquad
   j_1t_0\le2b_0+2k_0t_0 .
\]
\end{lemma}
\begin{proof}
Choose
\[
  l_1=\min(t_0/2,\floor{b_0/k_0}+1),\qquad
  j_1=k_0+\floor{b_0/l_1}.
\]
Then $l_1\le k_0l_1\le b_0+k_0\le2b_0$,
and $b_0-l_1<\floor{b_0/l_1}l_1\le b_0$,
proving both product bounds. If $t_0=2l_1$ then
$\floor{b_0/l_1}t_0\le2b_0$. Otherwise $b_0<k_0l_1$,
so $j_1\le2k_0$. These are the asserted bounds on $j_1t_0$.
\end{proof}

Let $b_1=j_1l_1$ and form the two sets
\begin{align*}
 C_0&=\{it_0+2v:0\le i<j_1,\ 0\le v<l_1\},\\
 C_1&=\{it_0+2v:-j_1\le i<2j_1,\ 0\le v<l_1\}.
\end{align*}
All values are even. The first set has exactly $b_1$
members by $2l_1\le t_0$, the second at most $3b_1$.
We have $C_0-rt_0\subseteq C_1$ for $|r|\le k_0$.
Also
\begin{equation}\label{eq:spread}
 |C_0-C_0|\le4b_1,\qquad
 C_1\subseteq[-u/1000,u/1000] .
\end{equation}
For the first inequality the coefficient differences range
over fewer than $2j_1$ and $2l_1$ choices. For the second,
the entries lie between $-j_1t_0$ and $2j_1t_0$.
Now use Lemma~\ref{lem:box}, $b_0\le a/10^8$,
$10^{24}a\le u$ and \eqref{eq:digit}.

Take seven translates and a corresponding enlarged set
\[
    Q_0=\bigcup_{i=1}^7 (2iW+C_0),\qquad
    Q_1=\bigcup_{i=1}^7 (2iW+C_1).
\]
Reserve $Q_1\cup(16W+Q_1)$. These are even points near
multiples of $G$, all between $W/2$ and $M-u=32W-u$.
Their number is at most $42b_1\le126 b_0$.
The seven translates in $Q_0$ are disjoint, and elements
of different translates are separated by more than $W$.
Thus
\begin{equation}\label{eq:scatter}
    |Q_0|=7b_1,\qquad
    q,q'\in Q_0,\quad |q-q'|<W\ \Longrightarrow\
                      q-q'\in C_0-C_0 .
\end{equation}

\begin{lemma}[Seven translates]\label{lem:scatter}
One can choose $q\in Q_0$ separately for each entry so that
$z=16W+x+q$ is injective, and each of the two charges in
\eqref{eq:device} has multiplicity at most $d$.
\end{lemma}
\begin{proof}
The two charges are $16W+q$ and $q-rt_0$, both reserved.
Also $W\le q<15W$, so $16W\le z<32W$.
Proceed through the entries in any order. For a collision
with an earlier choice at $x'$ one needs $q-q'=x'-x$,
of magnitude less than $W$. By \eqref{eq:scatter}, $x'-x$
must be one of at most $4b_1$ values. Since the $x'$ are
distinct, there are at most $4b_1$ such earlier entries and
each forbids at most one $q$.

For each charge separately, at most $W/d\le b_1$ values can
already have multiplicity $d$, since at most $W$ entries
are being processed. For the present entry each of the two
charge formulas is injective in $q$. Hence these two tests
together exclude at most $2b_1$ more choices.
There are still at least $7b_1-4b_1-2b_1=b_1>0$ choices.
\end{proof}

This proves the layer construction for \eqref{eq:digit}, again
using at most $1000b_0$ additional sites and at most $6d$
occurrences of each parent. The seven translates allow
many choices of intermediate depth while keeping the set of
possible \emph{short} differences between choices small.
The choice of the sets $C_0,C_1,Q_0,Q_1$ uses only the
parameters of the layer.
\pfref{\code{Network.switch\_device}, \code{Network.choose\_box},
\code{Network.seven\_scatter}, \code{Network.Scatter.middle}
and \code{Network.radix\_device}.}

\subsection{Counting layers and closing the boundary}

In each half of \eqref{eq:benes} leave the largest $64$ bits
and bit zero as individual layers. Divide the remaining
$h-65$ bits into at most eight consecutive blocks, each of
size at most $\ceil{h/8}$. A block of $n_1$ bits starting
at bit $i_0$ in increasing order, or its reversal, gives a
change of the form \eqref{eq:digit} with
\[
               t_0=2^{i_0},\qquad k_0=2^{n_1}.
\]
Indeed the net change is a signed sum with coefficients
$0,\pm1$ on those powers of two, hence is a multiple of $t_0$
of magnitude at most $(2^{n_1}-1)t_0$.
Here $i_0\ge1$, $k_0\le b_0$, and
\[
           k_0t_0\le2^{h-64}=u/2^{27}\le u/10^6.
\]
Use only the injections at the ends of the block.
Thus at most $64+8+2+8+64=146$ layers suffice.
The union $\mathcal F$ of the specified additional sets
satisfies \eqref{eq:geo} and has size at most
$146000b_0\le a$. The list of bits and their grouping depend
only on $h$, so this set can indeed be fixed before the
spectrum is known.

Starting at $O_*=3M-a$, advance $16W$ per layer. At the end
let $B_*$ be the final origin, so that
\[
        B_*\le O_*+146\cdot16W=O_*+73M .
\]
Use the final connection after Lemma~\ref{lem:layer} with
$v=W/2=16G$. For an entry in $A_+$ in final lane $x$, take
the low depth $B_*+18W+x+s(x)$. These are distinct and lie
between $B_*+16W$ and $B_*+20W$. The two charges are
$576G+s(x)$ and $560G+s(x)$, both grid labels, each with
multiplicity at most $d$. The final depths are beyond those
of the preceding layer and
$B_*+20W\le\rho-2a$ since $\rho=1000M$.
The first layer starts using depths at $O_*+16W$, strictly
above the three entrance intervals. Applying
Lemma~\ref{lem:layer} backwards from the final connection
therefore gives \eqref{eq:tie} on the required original
addresses. This part costs at most
$(146\cdot6+2)d=878d\le1000d$ per site.

\begin{proof}[Completion of the proof of Lemma~\ref{lem:boundary}]
All additional low and reflected high labels in the resulting
connection belong to $T$ by the vacancy checks of
Section~\ref{sec:ports}. All low depths are in $\mathcal J$,
as are all high depths before reflection. The two kinds of
labels are therefore disjoint. Remove them from $T$ and
pay the rest by the reference payment at $P$.
The remaining labels lie in the two intervals $\mathcal J$
and $\overline{\mathcal J}$, each of length at most
$\rho=1000M\le d\tau$. By Lemma~\ref{lem:shuffle} this
costs at most $2d$ per site within $\tau$ of $P$, all of
which are on the roof. Equations \eqref{eq:tie} and
\eqref{eq:endsets} now account for every remaining label
and difference. A ledger for these operations is
\[
\begin{array}{lr}
 \text{largest differences and balancing} & 6010d\\
 \text{small indices} & 12d\\
 \text{three translations} & (2+2050+2)d\\
 \text{permutation and final connection} & 1000d\\
 \text{unused complementary pairs} & 2d\\ \hline
 \text{sum} & 9078d .
\end{array}
\]
This is below $9300d$. In the formal proof a more general
bound $6d$ is used in the last line before summation, to allow
a longer routing interval for other parameters.
Part (ii) was proved in Section~\ref{sec:share}.
\end{proof}
\pfref{\code{Network.Broad.program}, \code{Network.Program.compile},
\code{Network.half\_join}, \code{Network.short\_run},
\code{Network.routing}, \code{Network.BalancedEdge.close}
and \code{Network.Spectrum.boundary}.}

\blockpart{Placing the sites on the tree}{part:placement}
\section{Selecting sites on the compressed tree}\label{sec:place}

We now prove Lemma~\ref{lem:place}. The set of extra labels
$\mathcal F$ is fixed, so all members of $\Rsv$ are known.
Our tree is $R$ with parent $q$ and root $o$, as in
Lemma~\ref{lem:skeleton}. We have $|R|\le3600m$,
$C\subseteq R\setminus\{o\}$, and all vertices of $C$
have color $\chi=1$. In the compressed tree no two are
grandparent and grandchild. For distinct $i,j\in C$ with
a common neighbor $y$, it follows that
\begin{equation}\label{eq:common}
                         q(i)=q(j)=y .
\end{equation}
Indeed they cannot both be the parent of $y$, and the case
where one is its parent and the other its child would violate
the grandparent condition. All discussions of children in this
part exclude the loop at the root.

We must put the reserved labels on vertices with enough
requests to support their use in the payments. Equally
important, we must not have two edges of the same difference
in $R$. To meet both conditions, choose the vertices for
a ring \emph{before} labeling their parents, then choose
the permutation of the ring labels \emph{after} labeling
those parents. A separation of the intervals used in different
rounds will keep this order of choices consistent.

\subsection{Three groups and three exceptional vertices}

Choose a vertex $v_*$ in $C$ with $\gamma(v_*)$ odd if one
exists, and any member of $C$ otherwise. It is reserved for
the final parity choice. Put $C'=C\setminus\{v_*\}$,
$j=\floor{m/20}$ and $w_{\max}=5000B$.
In particular $|C'|\ge10j$.

\begin{lemma}\label{lem:pockets}
There are disjoint subsets $C_A,C_B,C_L$ of $C'$,
a vertex $u_*\in C'$ and two vertices $w_*,z_*$ forming
a path $u_*w_*z_*$, with $w_*=q(u_*)$, such that
\begin{enumerate}[label=\textnormal{(\roman*)}]
\item Neither $u_*$ nor $z_*$ is in the three groups.
We have $|C_A|,|C_B|\ge j-2\ge10^6a$ and
$w(C_L)\ge10^{319}B$.
\item Two members of different groups can have a common
neighbor only at $w_*$.
\item Either $z_*\in C'$ with $q(z_*)=w_*$, or $q$ is
injective on $C'$ and $z_*=q(w_*)$ with $w_*\ne o$.
In either case $\chi(z_*)=1$, $\chi(w_*)=0$ and
$z_*,w_*$ differ from $v_*$.
\end{enumerate}
\end{lemma}
\begin{proof}
Partition $C'$ into sibling classes, namely the fibers of
$q$. Choose three disjoint subsets each of size at least
$j$ so that no sibling class is split between one of them
and its complement except possibly at a single parent.
If a class has at least $3j$ elements, take three subsets
of size $j$ from it. Otherwise collect whole classes until
reaching at least $j$ elements and repeat twice more.
Each set taken has size less than $4j$, so after the first
two there are still at least $2j$ elements. No class is
split in the latter construction.

Take the two lightest of the three subsets by weight as the
provisional $C_A,C_B$. Put all remaining vertices of $C'$
in the provisional $C_L$. Its weight is at least
$w(C')/3$ since it contains the heaviest of the three and
all unused vertices.

If there are siblings in $C'$, choose $u_*,z_*$ to be
siblings, at the exceptional parent if a class was split.
This gives the first case of (iii). If there are no siblings,
choose $u_*\in C'$ with $q(u_*)\ne o$, possible since
$|C'|\ge2$ and $q$ is injective there. Set $z_*=q^2(u_*)$.
This is distinct from $u_*$ by rootedness and outside $C$
by the grandparent condition. Thus $z_*\ne v_*$ also in
this case. The coloring follows from the path. Remove $u_*,z_*$
from all three provisional sets. By \eqref{eq:common} this
suffices for (ii). The size bounds follow from
$m\ge10^9a$, and the weight satisfies
\[
    w(C)\le w(C')+w_{\max}\le3w(C_L)+7w_{\max}.
\]
Use $w(C)\ge10^{320}B$ and $w_{\max}=5000B$ to obtain (i).
\end{proof}

Fix
\[
             f(u_*)=0,\qquad f(z_*)=\sigma,\qquad f(w_*)=N .
\]
The vertex $w_*$ will be left out of all partial graphs until
the last step, even though its value is already decided.
The other two vertices will be called marked. All later marked
vertices are chosen from the three groups, with a distinct
prescribed label in $\Rsv$. Vertices different from $w_*$
which receive plain labels will be called ordinary. All
marked vertices have color one.

Apply Lemma~\ref{lem:collect} to $C_L$, obtaining the rings
of \eqref{eq:rings} with the bounds following that lemma.
In particular $H_*\ge E$, $10^{20}r_s\le a$, and for
each $i$ there are at least $10^{60}r_i$ members of $C_L$
whose weights reach $10^4d_i$. The set $A_i$ of labels of
that ring has size at most $4(r_i+31)\le10r_i$.
The sets $A_i$ are disjoint from one another and from
$0,\sigma$. For consecutive rings we have
$l_{i+1}-15=10^{20}r_i-15>r_i+15$,
and the two centers are separated by $Q>2(r_s+15)$.
Consequently $e(p)=d_i$ on $A_i$ and $e(p)=0$ off their union.

The total number of distinct reserved labels is at most
$1000a$. Indeed, the ground and roof are contained in two
intervals of lengths $7a+1$ and $2a+k+1$.
The gates, clusters, grid and upper intervals are covered
by at most $2+7+1024+1024<2100$ intervals of length
$2\tau+1$. The extra set has size at most $a$.
This gives
\[
          |\Rsv|\le 7a+1+2a+k+1+2100(2\tau+1)+a\le1000a .
\]
Thus we can plan $s$ rounds of sizes $r_1,\ldots,r_s$
for the rings, followed by a single round of size $a$ for
all remaining reserved labels.
\pfref{\code{Placement.pockets}, \code{Placement.divide},
\code{Placement.make\_panel}, \code{Placement.supply}
and \code{Network.stores\_card}.}

\subsection{Selecting a round without a degree bound}

At a given time let $H_1$ be the assigned ordinary vertices
and $M_1$ the marked vertices. They are disjoint and omit $w_*$.
We maintain the following conditions.
\begin{enumerate}[label=\textnormal{(\alph*)}]
\item Each vertex outside $H_1\cup M_1$, other than $w_*$,
has at most $64$ children in that union.
\item In the sibling case of Lemma~\ref{lem:pockets}(iii),
$M_1\subseteq C'$ and the parent of each marked vertex
is in $H_1$ or is $w_*$. In the other case, $H_1$ is
empty until all the marks are installed.
\end{enumerate}
Initially $M_1=\{u_*,z_*\}$ and $H_1=\varnothing$.
Clearly both conditions hold.

\begin{lemma}[Bounded closure]\label{lem:closure}
For a round of size $r\ge1$, assume
$|H_1\cup M_1|\le100r$. Let $D_1,D_2\subseteq C'$
each have at least $10^6r$ vertices. They may coincide.
There is a set $Y\subseteq D_1\cup D_2$ of unassigned
candidates with $|Y\cap D_i|\ge1000r$ for $i=1,2$.
For every choice $T_1\subseteq Y$ of new marks we can
enlarge $H_1$ to $H_2$ such that
\begin{enumerate}[label=\textnormal{(\roman*)}]
\item $H_2,M_1\cup T_1$ satisfy the two conditions above,
are disjoint, and omit $w_*$,
\item $|H_2\cup M_1\cup T_1|\le10^7r$,
\item no member of $T_1$ has a child in $H_2$.
\end{enumerate}
\end{lemma}
\begin{proof}
Take $10^5r$ fresh vertices from each $D_i$, and let $Y_0$
be their union. This is possible by the bound on assigned
vertices. In the case with injective $q$ and $z_*$ outside
$C'$, take $Y=Y_0$ and $H_2=\varnothing$. Every vertex
can have at most one child in $C'$ and at most the one
extra child $z_*$. The count and all other conclusions
follow.

In the sibling case put
\[
             W_0=H_1\cup M_1\cup Y_0\cup q(Y_0).
\]
Then $|W_0|\le500000r$. Starting from $W_0$, add a vertex
whenever it is outside the current set and has more than
$64$ children inside. Let the final set be $F$. Each addition
introduces at least $65$ edges. A forest on $|F|$ vertices
has at most $|F|$ edges. Therefore
\[
       65|F\setminus W_0|\le |F|
       \quad\Longrightarrow\quad
       63|F\setminus W_0|\le |W_0|.
\]
We have weakened $64$ to $63$ here. Now remove from $Y_0$
all parents of vertices in $F\setminus W_0$ and all parents
of vertices in $H_1\cup M_1$. This removes at most
$500000r/63+100r<10000r$ vertices. Call the result $Y$.

No vertex of $Y$ has a child in $F$. Indeed the only
remaining possible children would be in $Y_0$ or $q(Y_0)$.
The first alternative is excluded by the color, the second
by the grandparent condition. This applies to actual children,
so it also covers the root convention. Now for any chosen
$T_1\subseteq Y$ take
\[
             H_2=(F\setminus\{w_*\})\setminus(M_1\cup T_1).
\]
It contains $H_1$. Every new mark has its parent in $F$,
and this parent has color zero, so is in $H_2$ unless it
is $w_*$. Any vertex outside the new union other than $w_*$
is outside $F$ and hence has at most $64$ children in the
union. The size bound follows from
$|F|\le(1+1/63)500000r$. This proves (i)--(iii).
\end{proof}

The formal proof of the closure estimate maximizes the number
of internal edges minus $64$ times the number of vertices over
supersets of $W_0$. The same inequality follows by comparison
with $W_0$, and adding a vertex with more than $64$ children
would contradict maximality. The iterative version above
exhibits the selection directly.
\pfref{\code{Placement.close64}, \code{Placement.Ready.dense}
and \code{Placement.Ready.offer}.}

\section{Assigning the reserved labels}\label{sec:label}

\subsection{Geometry of the ordinary labels}

The ordinary labels are chosen in
\[
   P_1=[6.34u,6.342u]\quad(\chi=1),\qquad
   P_0=[6.347u,6.35u]\quad(\chi=0).
\]
A marked label is in $\Rsv\cup\{\sigma\}$. By the description
of the reserve it belongs to one of
\begin{equation}\label{eq:markgroups}
 [0,7a],\qquad\text{the gates},\qquad
 \mathcal D\subseteq[50u,M+\tau],\qquad [P-2a,N-2].
\end{equation}
Every ordinary--ordinary edge has difference in $(20a,u]$
since its ends have opposite colors. A mixed edge, with a
mark of label $x$ and an ordinary neighbor of label $y$,
has $y\in P_0$. Its difference lies in
\begin{equation}\label{eq:mixrange}
            [3u,M]\ \cup\ [P-7u,N-6.347u).
\end{equation}
Indeed a small mark gives a difference near $6.35u$,
a gate gives one near $3.35u$ or $4.35u$, and a distant
mark gives one between $50u-6.35u$ and $M+\tau-6.347u$.
A roof mark gives the second range because it is between
$P-2a$ and $N-2$. In particular mixed differences never
equal ordinary--ordinary ones.

Classify a mark as type 1 at the $2u$ gate, type 2 at the
$3u$ gate, and type 0 elsewhere. The difference of a mixed
edge determines the type. It is in $[4u,5u)$ for type 1,
in $[3u,4u)$ for type 2, and outside those intervals for
type 0. Also $x\le y$ holds exactly when $|x-y|\le10u$.
Consequently two mixed edges with labels $(x,y),(x',y')$
in marked, ordinary order satisfy
\begin{equation}\label{eq:mixedsub}
    |x-y|=|x'-y'|\quad\Longrightarrow\quad
    \text{same type and }\ y-y'=x-x'.
\end{equation}
The identity follows by taking both absolute values with the
same sign. We use it several times.

Define the set of ordinary vertices adjacent to at least one
member of $C_A\cup C_B$ as the \emph{district} of those groups.
Membership of a vertex can be tested from the tree before
the groups are used. Require the residue of the label at an
ordinary vertex $y$ to be
\begin{equation}\label{eq:residue}
      f(y)\equiv
          \begin{cases}
          10+\epsilon & y\text{ has a neighbor in }C_A,\\
          20+\epsilon & \text{otherwise}
          \end{cases}\pmod{1024}.
\end{equation}
This fixes parity $\epsilon$ on all ordinary vertices at
first. We will change at most one of them at the end.
Put
\[
             b_1=\floor{6.341u},\qquad b_0=\floor{6.348u}.
\]
The interval $[b_i,b_i+u/10^4]$ and its translate by one
are contained in $P_i$ for $i=0,1$.

\begin{lemma}[Ordinary extension]\label{lem:ordinary}
Suppose the assigned vertices have distinct labels and distinct
differences on their induced edges. Add ordinary vertices, each
with at most $64$ children already in the original assigned
set. Suppose the enlarged set has at most $10^7r$ vertices
for some $r\ge1$. For each new vertex prescribe any interval of
$10^{14}r+1$ consecutive integers inside its color interval.
It can be given a label in this interval satisfying
\eqref{eq:residue} while preserving both distinctness conditions.
\end{lemma}
\begin{proof}
Proceed by increasing depth among the newly added vertices.
At each step the at most $64$ already assigned children
and possibly the parent are the only neighbors to consider.
Write $X,Y$ for the used labels and differences. For each
neighbor of label $z$ forbid $z\pm Y$ to avoid old
differences. To avoid equality of the new differences to two
distinct neighbors $z,z'$, forbid the integer midpoint
$(z+z')/2$ when it exists. Also forbid $X$ itself. Since
the assigned subgraph is a forest, $|Y|\le|X|$.
The total number forbidden is at most
\[
          |X|+65(2|Y|+|X|)\le196\cdot10^7r
                                  \le2\cdot10^9r .
\]
The number of trials of the prescribed residue is at least
$\floor{10^{14}r/1024}>2\cdot10^9r$. Thus every step succeeds.
\end{proof}

\subsection{How a round is performed}

At the beginning of a ring round set $r=r_i$, and let $r_0$
be the preceding radius or zero in the first round.
At the last, nonring round put $r=a$, $r_0=r_s$.
The induction maintains
\[
                 |H_1\cup M_1|\le10^7r_0+2 .
\]
This is at most $100r$, by \eqref{eq:rings} for consecutive
rings, by $r_1\ge100$ at the start, and by $10^{20}r_s\le a$
at the last step. We may therefore use Lemma~\ref{lem:closure}.

For a ring let both $D_1,D_2$ in that lemma be the set of
vertices of $C_L$ of weight at least $10^4d_i$. Feasibility
ensures the size hypothesis. Choose $|A_i|\le10r$ offered
vertices as $T_1$ for that ring. For the last round take
$D_1=C_A,D_2=C_B$. Count the labels of $\Rsv$ still missing,
at most $1000a$. Choose from the offered members of $C_B$
as many vertices as there are missing type 2 labels and
from the offered members of $C_A$ as many as there are other
missing labels. Their union is $T_1$.
This choice also works if no labels of a particular type
are needed. The lemma gives an enlargement $H_2$ in either
round, with
\[
                   |H_2\cup M_1\cup T_1|\le10^7r.
\]

\lead{First assign the new ordinary vertices.}
For each $y\in H_2\setminus H_1$, use an interval of
$10^{14}r+1$ consecutive integers. Choose its start from the
first applicable row in
\begin{equation}\label{eq:street}
 b_{\chi(y)}+
     \begin{cases}
       10^{16}a     &y\text{ is in the district},\\
       10^{14}r     &y\text{ has a neighbor in }M_1,\\
       3\cdot10^{14}r&\text{otherwise}.
     \end{cases}
\end{equation}
The displacement from the bank $b_{\chi(y)}$, including
the width, is at most $2\cdot10^{16}a\le u/10^4$, by
$r\le a$ and $10^{24}a\le u$. Condition (a) of
Section~\ref{sec:place} supplies the bound on assigned children.
Apply Lemma~\ref{lem:ordinary} to enlarge $H_1\cup M_1$ to
$H_2\cup M_1$. For a color-zero ordinary vertex, its displacement from $b_0$
then satisfies the bounds
\begin{equation}\label{eq:bank}
\begin{array}{c|c}
 \text{in the district}&[10^{16}a,2\cdot10^{16}a]\\
 \text{outside the district}&[0,4\cdot10^{14}r].
\end{array}
\end{equation}
They hold also for previously assigned vertices by induction,
since $r$ is nondecreasing.

\lead{Next permute the new marked labels.}
In the sibling case every newly marked vertex has at most
one assigned ordinary neighbor, its parent. Its children
are excluded by Lemma~\ref{lem:closure}(iii). Order the new
vertices by decreasing parent label, using any key for
vertices whose parent is $w_*$, and break ties arbitrarily.
Give out the proposed labels in increasing order. In the
last round do this separately for the labels destined for
$C_A$ and $C_B$. Thus within each type, if a new marked
label $x$ is smaller than another $x'$, the corresponding
ordinary parent labels satisfy $y\ge y'$ whenever both
parents are present. This excludes $y-y'=x-x'$ in
\eqref{eq:mixedsub}. There is no edge between two marks,
and \eqref{eq:mixrange} separates the mixed edges from all
ordinary--ordinary edges. In the case with no siblings
in $C'$, $H_2$ is empty at this point and any ordering
consistent with the types works.

The only remaining possible collisions in a round are between
a mixed edge at an earlier mark and one at a newly placed mark.
We check them next.
\pfref{\code{Network.Fixed.tag}, \code{Network.Ordered.merge},
\code{Placement.fill}, \code{Placement.order\_two},
\code{Placement.Ready.fill\_next} and \code{Placement.Expansion.paint}.}

\subsection{Comparing different rounds}

Assume that two such mixed edges have marked labels $x,x'$
and ordinary labels $y,y'$ respectively, with the older mark
first. The ordinary endpoints both have color zero.
The case with $H_2$ empty is vacuous, so we are in the
sibling case. Every ordinary endpoint adjacent to a vertex
in $C_L\cup\{u_*,z_*\}$ lies outside the district.
Indeed any common neighbor with a member of $C_A\cup C_B$
would be their common parent by \eqref{eq:common}.
For a member of $C_L$ that parent must be $w_*$ by
Lemma~\ref{lem:pockets}. For $u_*,z_*$ the parent is
$w_*$ by their choice. The vertex $w_*$ is excluded.

\lead{A new ring.}
Both endpoints are outside the district. If the ordinary
neighbor of a new mark is itself newly assigned, it cannot
also have an older marked neighbor. Otherwise the two
marks would have this common parent by \eqref{eq:common},
but all parents of earlier marks other than $w_*$ were
already assigned. Thus by \eqref{eq:street} and the previous
bound \eqref{eq:bank},
\begin{align*}
 y-b_0&\in [0,4\cdot10^{14}r_0]\ \cup\
                    [10^{14}r,2\cdot10^{14}r],\\
 y'-b_0&\in[0,4\cdot10^{14}r_0]\ \cup\
                    [3\cdot10^{14}r,4\cdot10^{14}r].
\end{align*}
Consequently $|y-y'|\le4\cdot10^{14}r$ and either
$|y-y'|\le4\cdot10^{14}r_0$ or $|y-y'|\ge10^{13}r$.
The latter lower bound uses $r\ge10^{60}r_0$.

If $x=0$ or $\sigma$, its distance to the new ring is
at least $a-r-18>4\cdot10^{14}r$, because $10^{20}r\le a$.
Marks at distinct ring centers have still greater separation.
If $x$ and $x'$ come from rings about the same center,
then $r_0\ge100$ and
\[
        10^{20}r_0-r_0-30\le |x-x'|\le r+r_0+30.
\]
The lower bound exceeds $4\cdot10^{14}r_0$ and the upper
bound is below $10^{13}r$. In each case \eqref{eq:mixedsub}
is impossible.

\lead{The last round.}
Here $y$ lies outside the district, while $y'$ belongs
to it. Therefore
\[
     10^{16}a-4\cdot10^{14}a\le |y-y'|\le2\cdot10^{16}a .
\]
The earlier mark is $0,\sigma$ or within $r_s+15$ of $a$
or $b$. By \eqref{eq:markgroups}, if the new mark is also
near the same end, in $[0,7a]$ or $[P-2a,N-2]$ respectively,
then $|x-x'|\le20a$. If it lies in the opposite end or at
an external label, then $|x-x'|\ge u$ by the lower bound
$2u$ on external labels and the separation from the roof.
Neither is in the displayed interval for $|y-y'|$.

This proves the preservation of distinct differences.
Distinctness of labels follows from the disjoint ring sets,
the use of missing labels in the last round and separation
from the plain interval. Conditions (a),(b) hold by
Lemma~\ref{lem:closure}. The bound on the number assigned
holds for the next round and \eqref{eq:bank} is preserved.
Starting with the two nonadjacent marks $u_*,z_*$ thus
completes the induction. Every reserved label is now on a
vertex of $C$ with $w(v)\ge10^4 e(f(v))$, including the label
zero since $e(0)=0$.
\pfref{\code{Placement.mixed\_sub}, \code{Placement.no\_cross},
\code{Placement.no\_final}, \code{Placement.Paint.step},
\code{Placement.Paint.finish}, \code{Placement.Round.prepare}
and \code{Placement.Round.finish}.}

\subsection{Finishing the ordinary vertices and prescribing parity}

Add every remaining vertex except $w_*$ as ordinary using
Lemma~\ref{lem:ordinary}. Take $r=|R|$ for this application
and start the intervals at $b_{\chi(y)}$.
We have $10^{18}|R|\le u$ by $|R|\le3600m$ and
$u\ge10^{23}m$. Thus the interval and its translate by one
are still in the correct color class. Condition (a) supplies
the bound on children. In particular $v_*$ is now ordinary.
The mixed edges to the gates obey the required residues.
Indeed every mark at the $2u$ gate was chosen from $C_A$
and every mark at the $3u$ gate from $C_B$. A neighbor
outside $w_*$ of the latter cannot also be adjacent to a
member of $C_A$ by Lemma~\ref{lem:pockets}(ii).
Hence \eqref{eq:residue} gives residues $10+\epsilon$
and $20+\epsilon$, respectively, for these ordinary
neighbors. The gate labels themselves are multiples of $1024$.

Compute $\sum_{v\in R}\gamma(v)f(v)$, including the fixed
value $f(w_*)=N$. If it is odd, then $\gamma(v_*)$ is odd.
In fact if all coefficients at members of $C$ were even,
every vertex with odd coefficient would have label congruent
to $N$ modulo two. This holds for all ordinary vertices,
for $w_*$ and for $z_*$, and every other mark belongs to
$C$. By \eqref{eq:gamma} we would have
\[
       \sum_{v\in R}\gamma(v)f(v)\equiv
            N\bigl(N+1+2(|R|-1)\bigr)\equiv0\pmod2.
\]
This proves the claim by the choice of $v_*$.
In the odd case increase $f(v_*)$ by one. This changes
the parity as required. The new plain label has parity
opposite to every other ordinary label and cannot equal
a mark. In the graph without $w_*$, all neighbors of $v_*$
are ordinary vertices of color zero, with strictly larger
labels. The incident differences each decrease by one and
remain mutually distinct. They are now odd, whereas all
other ordinary--ordinary differences are even. They stay
in $(20a,u]$, disjoint from \eqref{eq:mixrange}.
No mixed edge was changed.

If a vertex is unprotected relative to $S$, it is outside
$C$, is neither adjacent to a member of $C$ nor a grandparent
of one, and differs from the possibly changed $v_*$. It
cannot be any of $u_*,w_*,z_*$ by their construction.
It is ordinary with residue $20+\epsilon$ by \eqref{eq:residue}.
This verifies Lemma~\ref{lem:place}(ii) as well as (iii).
\pfref{\code{Placement.CompleteBoard.last},
\code{Placement.Board.flip}, \code{Placement.Board.parity}
and \code{Placement.Panel.remote}.}

\subsection{The last vertex and the spectrum}

Put $w_*$ back into the graph with label $N$. The label
is fresh. Differences incident to $w_*$ are distinct because
all neighbor labels are distinct and smaller than $N$.
None can collide with previous edge differences. To check
this, a neighbor is either marked or ordinary of color one.
For a roof neighbor the difference is in $[1,2a+k]$,
below $20a$. For any small mark, gate, or color-one ordinary
neighbor the label is at most $6.342u$, so the difference
is at least $N-6.342u$, strictly above the upper interval
of \eqref{eq:mixrange}. For a distant label the difference
is between $N-M-\tau$ and $N-50u$, strictly above $M$
and below $P-7u$. These inequalities use $P\ge100\rho$
and $k\le11a$.

We finish the check of Definition~\ref{def:spectrum}.
The old labels include $0,P,N$ and all are in $\mathcal V$.
The edges to $u_*,z_*$ give $N,N-\sigma$. The two
cardinalities differ by one since $R$ is a tree.
For completeness each of the difference forms can be
read as follows.
\begin{enumerate}[label=\textnormal{(\arabic*)}]
\item Two ordinary ends give a short difference in $[1,u]$.
\item A small mark and a plain neighbor give a short
difference in $\mathcal O$ by $7a\le0.01u$.
The gates give $\mathcal E$ by the residue check above
and the definitions of their intervals. A distant mark
gives a difference in $\mathcal D-\mathcal P_0$.
\item A roof mark $p$ and a plain neighbor $y$ give a
long difference $p-y$. Indeed $P-(p-y)=y+P-p$
belongs to $\mathcal O$ since $-k\le P-p\le2a$.
\item At $w_*$, a roof neighbor gives a short difference
in $[1,u]$. A small mark or an external neighbor $p$
gives a long difference $N-p$ because $p\le20a$ or
$p\in\mathcal A$. For a plain neighbor $y$ we have
$P-(N-y)=y-k\in\mathcal O$, as required.
\end{enumerate}
This proves Lemma~\ref{lem:place}.
\pfref{\code{Placement.Flat.peak}, \code{Placement.CompleteBoard.result},
\code{Placement.supply}, \code{Network.Placed.spectrum}
and \code{Assembly.system}.}

\begin{proof}[Conclusion of the main proof]
The restoration lemma was proved in
Sections~\ref{sec:restoring}--\ref{sec:share}, the middle
lemma in Sections~\ref{sec:cyclic}--\ref{sec:slide}, and
the boundary lemma in Sections~\ref{sec:bound}--\ref{sec:router}
and Section~\ref{sec:share}. The placement lemma just proved
is the last input in Section~\ref{sec:tasks}. Its deduction
now proves Theorem~\ref{th:dispersed}. Together with the
two-site and positive-span constructions in Parts~\ref{part:basic}
and \ref{part:positive}, this verifies all cases of
Theorem~\ref{th:linear} by the calculation in
Section~\ref{sec:intro}.
\end{proof}

\subsection*{Where the linear estimate comes from}

It is useful to read the proof in reverse, asking which
quantities can grow with the order of the input. At the
last matching step the cost of the boundary and rim at any
one parent is at most $9302d$. Here $d=10^{76}$ is fixed.
The middle needs a further $100d$, independent of the length
of the intervals. Two mechanisms make those bounds uniform.
The grouped switches in Section~\ref{sec:router} use at most
$146$ layers even when $h$ grows. In Section~\ref{sec:slide}
the supply at the left endpoint of each moving interval stays
unchanged, while farther right the fall in the required count
pays for the whole step. Thus neither a count of bits nor a
count of reductions multiplies the demand at a single site.

The bands have a different scale. Their length $E=10^{180}B$
can be large compared with $m$, the number of selected sites.
What pays for this length is the inequality
\[
  10^{319} B \le w(C_L)
    \le 10^{62}(5000B)+10^{126}\sum_i r_i d_i .
\]
The left inequality comes from the three groups, and the
right from Lemma~\ref{lem:collect}. Lemma~\ref{lem:share}
uses the sum of products on the right without charging a
factor equal to the number of rings. This is why a condition
on the total off one vertex suffices.

Finally the preparation requires four colors, with starting
allowance $10^{83}n$. Its bound is
$(10^{321})^4\,10^{83}n=10^{1367}n$, which fits inside
$10^{1380}n$ after setting aside the small and odd demands.
Below that threshold the positive construction needs less
than $2\cdot10^{1486}n$ available slots. This last calculation
explains the exponent $1500$ in Theorem~\ref{th:linear}.
It has ample slack. The estimate concerns the dependence on $n$
and makes no claim of an optimal coefficient.

\clearpage
\section{Formal statements and scope}\label{sec:lean}

The inputs are a finite tree $H$ and the vector $\mathbf a$.
The formalization uses Mathlib's \code{SimpleGraph.IsTree}. The vertex
type of the extension is
\[
  V(H)\ \sqcup\ \{(v,i):v\in V(H),\ 0\le i<a_v\}.
\]
The function \code{attach} retains the old adjacencies, joins each
$(v,i)$ to $v$, and makes no further adjacencies. The integer
\code{edgeCount} is $n-1+\sum_v a_v$.

The two main statements give actual bijections
\[
   f:V\longrightarrow\{0,\ldots,N\},\qquad
   d:E\longrightarrow\{0,\ldots,N-1\},\qquad
   |f(x)-f(y)|=d(\{x,y\})+1 .
\]
The subtraction is in $\Z$. Edges are unordered pairs in the edge
set, with no orientation or enumeration supplied by the user.
The internal-vertex theorem assumes at least three vertices, uses
the actual edge count and counts vertices of degree at least two.
For the positive-span theorem the edge bijection instead has
codomain $V(H)\setminus\{o\}$, and the difference on an edge
equals the label of its image.

The intermediate predicate \code{Labeling} uses injectivity, the
label bound and an equivalence for occurrence of each natural
difference. Here is the conversion used at the end. The vertex
bound makes the labeling a map to a set of $N+1$ elements, hence
a bijection by injectivity. Each edge gives a positive difference
at most $N$. Subtract one from every difference. The resulting map
from edges to $\{0,\ldots,N-1\}$ is surjective by occurrence.
A tree has $N$ edges. For the extension it also suffices to bound the
number of edges above by $N$, by counting the $n-1$ old edges and
at most one new edge for each new vertex. Surjectivity forces
the reverse bound and then bijectivity. This is proved in
\code{IsGraceful.bijections} and \code{attach\_edge\_bound}.

\subsection{Entry points}

After \verb|import Graceful|, use \verb|#check| with the prefix
\code{Graceful.} for the declarations below and in the proof notes.
Names marked as modules denote source files to import.
\begin{center}\small
\begin{tabular}{@{}ll@{}}
\toprule
Result & Lean entry point\\
\midrule
Theorem~\ref{th:linear} & \code{exact\_linear\_extension}\\
Corollary~\ref{cor:h} & \code{exact\_linear\_internal}, \code{linear\_obstruction}\\
Theorem~\ref{th:two} & \code{exact\_two\_anchors}\\
Theorem~\ref{th:positive} & \code{exact\_linear\_seed}\\
Corollary~\ref{cor:dominant} & \code{linear\_zero}\\
Theorem~\ref{th:dispersed} & \code{exact\_dispersed}\\
Theorem~\ref{th:quadratic} & \code{quadratic\_extension}\\
Theorem~\ref{th:near} & \code{prescribed\_zero}\\
Proposition~\ref{prop:exact} & \code{completion\_iff}\\
Theorems~\ref{th:band} and \ref{th:span} &
  \code{banded\_seed}, \code{logarithmic\_seed}\\
Theorem~\ref{th:growth} and Corollary~\ref{cor:lower} &
  \code{protected\_growth}, \code{logarithmic\_lower}\\
\bottomrule
\end{tabular}
\end{center}

\subsection{Proof files and independent checking}

The full Lean project accompanies the manuscript as ancillary files.
Extract the complete source archive for the chosen arXiv version.
With Git and elan installed, enter \verb|anc/graceful-lean/| and run
\verb|sh verify.sh --cache|. The project pins Lean 4.24.0 and
Mathlib v4.24.0 and locks dependency revisions in the Lake manifest.

The separate file \verb|anc/GracefulStandalone.lean| contains both main
theorems and their dependencies. It omits the three restatements in
\verb|Graceful/Article.lean|, namely \code{exact\_two\_anchors},
\code{exact\_linear\_seed} and \code{exact\_dispersed}.
Use the full project for these declarations, the audit and replay.

The individual commands are as follows. The optional first command
fetches the full Mathlib cache. The script fetches only the required subset.
\begin{verbatim}
lake exe cache get
lake build
lake env lean Verify.lean
lake env lean Audit.lean
lake env lean --run Replay.lean
\end{verbatim}
The local library is compiled from source.
\code{Verify.lean} checks explicit signatures, including one
stated entirely with Mathlib graph and finite-type primitives.
\code{Audit.lean} reports statements and axiom dependencies.
\code{Replay.lean} reads the compiled declarations as data,
loads an environment with only the external imports, and replays
the local logical declarations through the Lean kernel. The
allowed axioms are propositional extensionality, classical choice
and quotient soundness. No finite experiment is used to infer
any of the general results.

\subsection{Limits of the conclusion}

Theorem~\ref{th:linear} gives a sufficient condition at every
order. Its large constant limits its numerical use. For a given
core order one may use the smaller of $10^{1500}n$ and
$37\,000\,000n^2$. For two large demands, Wu gives the lower
threshold (Section~\ref{sec:related}). Prescribing zero requires
a separate argument here. The lower bound in
Section~\ref{sec:growth} concerns only labelings with a prescribed
gap. The unrestricted graceful tree conjecture remains outside
the scope of these results.

\paragraph{Use of generative AI.}
The author proposed the question and the focus on hypergraphs.
OpenAI Codex was used extensively in the literature search,
the development of the mathematical constructions and estimates,
the writing and checking of the Lean proofs, and the preparation
and revision of the manuscript. Formal checking applies to the Lean statements.
Priority and the correspondence between the mathematical text
and those statements remain matters for scholarly review.

\end{document}